\documentclass[pdflatex,sn-mathphys-num]{sn-jnl}% Math and Physical Sciences Numbered Reference Style 
\usepackage{amssymb}

\usepackage{mathtools}

\usepackage{color,xcolor,ucs}
\usepackage{mathtools}   \usepackage{tikz} 
\usepackage{ amssymb }
\usepackage{extarrows} 
\usepackage{pgf,tikz}
\usepackage{float}
\usetikzlibrary{positioning}
\usetikzlibrary{shapes.geometric}
\usetikzlibrary{shapes.misc}
\usetikzlibrary{arrows}
\usepackage{caption}
\usepackage{mathrsfs}
\usetikzlibrary{arrows,shapes,automata,backgrounds,petri,positioning}
\usetikzlibrary{decorations.pathmorphing}
\usetikzlibrary{decorations.shapes}
\usetikzlibrary{decorations.text}
\usetikzlibrary{decorations.fractals}
\usetikzlibrary{decorations.footprints}
\usetikzlibrary{shadows}
\usetikzlibrary{calc}
\usetikzlibrary{spy}
\usepackage{amsmath}
\usepackage{array}
\usepackage{ amssymb }
\usepackage{braket}
\usepackage{qcircuit}
\usepackage{soul}
\usepackage{braket} 
\usepackage{relsize}

\usepackage{amsmath}
\usepackage{ amssymb }
\usepackage{braket}
\usepackage{qcircuit}
\usepackage{soul}
\usepackage{braket}
\usepackage{amsmath}
\usepackage{graphicx}%
\usepackage{multirow}%
\usepackage{amsmath,amssymb,amsfonts}%
\usepackage{amsthm}%
\usepackage{mathrsfs}%
\usepackage[title]{appendix}%
\usepackage{xcolor}%
\usepackage{textcomp}%
\usepackage{manyfoot}%
\usepackage{booktabs}%
\usepackage{algorithm}%
\usepackage{algorithmicx}%
\usepackage{algpseudocode}%
\usepackage{listings}%
\theoremstyle{thmstyleone}%
\theoremstyle{thmstyletwo}%

\theoremstyle{thmstylethree}%

\begin{document}

\title[Article Title]{Existence and uniqueness of macroscopic clouds of vertices from the elliptic bootstrap percolation correlation length}


\author*{\fnm{Pete} \sur{Rigas}}\email{pbr43@cornell.edu}

\affil*{Newport Beach, CA, United States 92625}


\abstract{We examine a dynamical elliptic percolation model under the bootstrap which has recently been introduced by Alves, Amir, Baldasso and Teixeira that closely resembles Glauber dynamics of the Ising model. While separate work of the author (arXiv:2612.30500) recently formulated near-critical and critical behaviors of this dependent percolation model for the purposes of obtaining scaling relations from a generalization of a method due to Duminil-Copin and Manolescu (arXiv:2011.15090), other near-critical and critical behaviors of the model remain of interest to further explore. In particular, while a work due to Duminil-Copin, Garban and Pete (arXiv:1111.0144) intuitively demonstrated that macroscopic clouds of edges for the planar Random-Cluster model are related to the the derivative, at criticality, of the specific heat which exhibits self-organization behaviors it is of interest to examine a discrete analog to this phenomena in the bootstrap percolation setting. Such a counterpart to the macroscopic cloud of the planar Random-Cluster model is advantageous to further examine as it demonstrates how monotonicity and Markov type properties are related to assumptions underlying the existence and uniqueness of collections of edges which simultaneously become open, or closed, when approaching the critical point of the FK-Ising model. In the dynamical elliptic bootstrap percolation setting, at the cost of monotonicity, the lack of an object serving as a parallel to the parafermionic observable and several assumptions underlying the Markov process related to Grimmett's monotone coupling associated with the near-critical FK-Ising model we demonstrate, albeit the fact that macroscopic clouds of vertices can be formulated in the bootstrap percolation setting, such probabilistic objects lack favorable uniqueness properties which hold for the FK-Ising model. As a result, one consequence of the failure of such macroscopic clouds being unique, albeit satisfying an existence condition, can be leveraged for characterizing stochastic processes that are not necessarily Markovian.}




\maketitle

\tableofcontents 

\section{Introduction}

\subsection{Overview}

\noindent Critical, and near critical, phenomena have long been of interest within Statistical Physics. Whether one is interested in determining whether certain classes of observables exhibit sudden, abrupt, and even unexpected, behaviors when approaching a critical threshold of interest, [8], several properties of such phase transitions, along with novel choices of possible observables, continue to remain of interest to further explore. While numerous publications have devoted significant attention towards either, obtaining determinantal representations of partition functions, [6], and of the four-vertex model in the presence of an inhomogeneous external field, [4]; formulating connections between vertex models and combinatorics through domino tilings, [5]; characterizing behavior of fermionic observables away from criticality [2]; properties of limit shapes of height functions [3]; obtaining estimates on trace statistics [4]; or making use of crossing probabilities, [10,11,15,16,17,19,28,33], for obtaining Russo-Seymour-Welsh results, [36,37], or related aspects of percolation, [20,22], determining how microscopic behaviors of models, either through the covariance function or related objects, within common \textit{universality classes}, is also of great interest to further explore. 

In [11] the authors obtained a generalization of Kesten's scaling relations for Bernoulli percolation, [24], for the Random-Cluster model through the addition of a novel critical exponent for the influence of an edge. This novel exponent is crucial not only for being able to determine properties of the mixing rate, but also for discussing the continuity of the phase transition of the Random-Cluster model, [15]. Furthermore, central to the authors' approach is the use of Grimmett's monotone coupling for the Random-Cluster model. Intuitively, such a coupling being monotone implies that, with respect to the probability $p$ of an edge over $\textbf{Z}^2$ being open, the coupling monotonically increases. Additionally, the coupling is used for computing the derivatives of probabilities of crossing events, which themselves can be expressed in terms of the covariance between a crossing probability and the indicator function that some edge is open.

Several possible directions of research interest remain besides those that have been mentioned in [13]. Indeed, while aspects of the critical, and near critical, phases of the Random-Cluster model are unexplored, leveraging the authors' arguments on crossing probabilities, specifically through the choice of alternative functions to the covariance, is intriguing. In particular, such research directions relate to whether other observables, besides the covariance, which are not necessarily monotonic would still imply that the same collection of scaling relations from the Random-Cluster model would hold. Immediately, one model of interest that one could examine, which would be expected to have the same collection of scaling relations as the Random-Cluster model, is the Loop $O(n)$ model.

The Loop $O(n)$ model has been shown to satisfy a wide variety of behaviors, ranging from the fact that the critical points ${\tiny x_c \big( n \big) \equiv  \big\{ \sqrt{2-\sqrt{2-n}} \big\}^{-1}}$, for the number of loops ${\tiny 0\leq n < 2}$ is related to the connective constant of the honeycomb lattice, [14], to the existence of macroscopic loops [9]. Besides these properties of the loop model, it continues to remain of great interest to further investigate mathematical problems related to: continuity, or discontinuity, of the phase transition; coexistence of multiple probability measures taken under different boundary conditions; exponential convergence of crossing probabilities to their limiting value; dependence of scaling and hyperscaling relations to the critical point. To this end, arguments presented in [13] for obtaining scaling, and hyperscaling, relations of critical exponents to the planar Random-Cluster model which are related to an influence of an edge, and hence to the mixing rate, are of interest to characterize in other Statistical Physics models.

Out of the possible classes of models that one may consider, there is no directly analogous object to the covariance function analyzed in [13]. For the planar Random-Cluster model, being able to differentiate the increasing event of the covariance function with respect to parameters ${\tiny p > 0}$ allows Duminil-Copin and Manolescu to: (1) express connections between crossing probabilities and the covariance; (2) deduce that a generalization of scaling relations for Bernoulli percolation holds, with the addition of the influence exponent; (3) characterize properties of the free energy landscape which is intimately related to the order of a phase transition.

Given these observations, as a starting point the Loop $O(n)$ model is a model which could stand to benefit from rigorous analysis of scaling and hyperscaling relations. Specifically, while the loop model is expected to have identical scaling and hyperscaling relations as the planar Random-Cluster model, it does not possess an identical covariance structure which is used in a generalization that Duminil-Copin and Manolescu obtain for differentiating increasing events, ie of crossing probabilities. In comparison to the standard Russo formula that one encounters in Bernoulli percolation, which is expressed in terms of a summation over the probabilities that an edge is pivotal, the derivative formula for the Random-Cluster model is intriguing from several perspectives. For one, the expression, as a derivative with respect to the probability $p$ that an edge is open, satisfies: (1) Grimmett's monotone coupling, a condition stipulating that with respect to the probability of obtaining an open edge, which can be related to the covariance and also to the derivative of an increasing event; (2) generalizations for the monotone coupling for expressing the derivative of an increasing event in the planar Random-Cluster model through a summation over mixing rates of random variables for edges and crossing events; (3) implications for derivatives of increasing events for other models in Statistical Physics.

From the possible collection of such models one that emerges to be of great interest are the Loop $O(n)$ and Ashkin-Teller models. These models were previously analyzed by the author in previous work, [33], specifically through discussions related to: (1) encoding of boundary conditions over the square and triangular lattices; (2) monotonicity; (3) construction of generalized bond percolation measures, through a cluster representation of the Ashkin-Teller model, with the generalized Random-Cluster model; (4) crossing probabilities across symmetric domains; (5) marginalizations of crossing probabilities through restrictions of the Fortuin-Kestelyn-Ginibre lattice condition for odd, or even, faces as opposed to over the entire lattice. From the hyperscaling and scaling relations obtained by Duminil-Copin and Manolescu for the planar Random-Cluster model, [13], it is of interest to determine whether expressions for the derivative of the Ashkin-Teller model could be examined. Albeit the fact that there is a covariance that has previously been examined for the Ashkin-Teller model, [2], it differs from that of the Random-Cluster model (and hence for the derivative of an increasing event) in the following aspects: (1) given the fact that the Ashkin-Teller model is defined in terms of a coupling of two Ising models, is expressed in terms of a derivative with respect to the inverse temperature $\beta$; (2) dependency on the coupling constants $J$ and $U$, which respectively correspond to the coupling constant of the Ising models and to the strength of interaction between them; (3) the correspondence ${\tiny \big( J , U \big) \longleftrightarrow \big( J^{*}, U^{*} \big)}$ between the original and dual couplings, through the relation,

{\small \begin{align*}
      {\tiny \frac{\mathrm{exp} \big( - 2 J + 2 U \big) -1}{\mathrm{exp} \big( - 2 J^{*} + 2U^{*} \big)-1}  = \mathrm{exp} \big( 2 U \big) \mathrm{sinh} \big( 2 J \big) = 1 / \big\{ \mathrm{exp} \big( 2 U^{*} \big) \mathrm{sinh} \big( 2 J^{*} \big) \big\}  }   \text{, }  
\end{align*}}

\noindent which allows one to relate an original configuration in the Ashkin-Teller model to its dual configuration; (4) conditions related to discrete holomorphicity, which can be analyzed for parafermionic observables in the 8-vertex, Odd 8-vertex and Abelian Sandpile, models by extending results obtained for the Ising model, [32]; (5) implications regarding mixing and the emergence of macroscopic clouds of edges, which have been heuristically described in [10] as interactions with a 'self-organizing' mechanism which can be use to upper bound the correlation length from above and below. The specific compositions of the upper and lower bounds on the correlation length for the planar FK-Ising model are obtained in terms of a logarithmic function whose argument depends on the absolute value between $p$ and $p_c$.

As another model of interest in Statistical Physics, the Ashkin-Teller model exhibits striking differences to the phase diagram of the planar Random-Cluster model. This is primarily characterized by the fact that two coupling constants introduced in the Ashkin-Teller model introduce several additional possible degeneracies; a degeneracy in the phase diagram occurs when the coupling constants are assumed to be identical. Under the definition of the Hamiltonian through a coupling of two Ising models with ${\tiny J,U >0}$, whether ${\tiny J \geq U}$ or ${\tiny U < J}$ emerges to be of paramount importance on the covariance, [2]. Intuitively, while one would expect that the above duality relation between ${\tiny \big( J , U \big)}$ and ${\tiny \big( J^{*}, U^{*} \big)}$ would impact possible differential inequalities for the derivative of increasing events, additional nonlinear behaviors of the covariance are related to the ratios of various weights taken under two possible boundary conditions. Aoun, Dober and Glazman in [2] provided arguments which raises several fascinating implications regarding: (1) behaviors of the phase diagram in a neighborhood of the self-dual point, as opposed to a neighborhood of Lebesgue measure zero over the self-dual point; (2) correlation inequalities; (3) computations with respect to the total variation distance; (4) quantifying dependency on boundary conditions; (5) implications for the Random-Cluster representation of the Ashkin-Teller model, [33], which have previously been examined for the emergence of macroscopic clouds of edges that either are open or closed together in unison given a threshold dictated by the probability $p$ of obtaining an edge that is closed over $\textbf{Z}^2$. Emerging clouds of edges near the critical point of the planar Random-Cluster model for ${\tiny q \geq 2}$ are of great significance, not only for determining how expressions for the correlation length can be formulated, but also for deriving estimates on the influence of an edge exponent; such objects are related to the derivatives of nondecreasing events and covariance structure, as recently formulated by the author, [35].

With such a heuristic explanation of the emergence of macroscopic clouds, it is of great interest to further quantify critical, and near critical, phenomena related to whether: edges appearing in the monotone coupling for $q \geq 2$ continue to appear significantly faster than they do in percolation; the formulation of critical exponents from alternatives to the classical Russo's formula in Bernoulli percolation for other models; interactions between novel critical exponents and previously established scaling and hyperscaling relations; behavior of the covariance function between crossing events and pivotality of edges besides the planar Random-Cluster model; comparisons between Kesten's original formulation of scaling and hyperscaling relations for Bernoulli percolation about and near the critical point ${\tiny p = 1 \big/ 2}$, as demonstrated in [13] through the novel scaling exponent corresponding to the following, namely with the influence of an edge $e$ exponent ${\tiny i \big( q \big)}$,

{\small 

\begin{align*}
   \textit{Prob. of an edge $e$ being open} -     \textit{Prob. of an edge $e$ being closed}  =     n^{{\tiny -i \big( q \big) }}  , 
\end{align*}

}

\noindent for the number of edges ${\tiny n}$, with ${\tiny 0 < n \leq 2}$ and ${\tiny 0 < q \leq  4}$, for a configuration of the planar Random-Cluster model; relations from discrete holomorphicity; adaptations to the phase diagram of the Ashkin-Teller model, which has a line of critical points from a coupling of two Ising models, as well as a self-dual line. As a starting point, the phase diagram of the Ashkin-Teller model could be further understood through quantifying behaviors of the natural logarithm of a covariance function, and hence of the derivative of an increasing event, if such alternatives have already been identified in the literature.

In place of the covariance structure of the planar Random-Cluster model, the authors of [2] have previously identified an expression which shares similarities with the covariance function of percolation for the FK-Ising model, [13]. Despite the fact that the covariance function of FK percolation is taken between the random variable that an edge is open and a crossing event across a suitable domain, the fact that one can take the coupling constants ${\tiny J,U}$ of two Ising models as ${\tiny J \geq U}$, or ${\tiny U < J}$, impacts one parameter through the weight ${\tiny w_{\tau}}$ and ${\tiny w_{\tau\tau^{\prime}}}$ (introduced in the next section from [2]). Albeit the fact the weight parameter ${\tiny w_{\tau}}$ or ${\tiny w_{\tau\tau^{\prime}}}$ appears in the second argument of the covariance (which can be related to the derivative of an increasing event), depending on whether ${\tiny J \geq U}$ or ${\tiny U > J}$, further analysis of the Ashkin-Teller model along the self-dual line, and also with respect to other potential curves in the phase diagram, continues to remain of great value. Such developments would not only further our understanding of the model in near-critical, and critical, phases, but also would further eluciate possible differences in the scaling exponents associated with alternatives to the classical Russo's formula in Bernoulli percolation. Over the square lattice, while Bernoulli percolation and its scaling relations can be generalized to scaling relations of the planar Random-Cluster model with the exponent ${\tiny i \big( q \big)}$ described above, whether microscopic properties of other models belong to the same universality class as the scaling relations of Bernoulli percolation is of great related interest. We propose to further examine critical and near-critical behavior of other models in Statistical Physics from dynamics in two dimensions that have been rigorously characterized for Bernoulli percolation and the planar Random-Cluster model. 

Being able to quantitatively characterize, and further generalize, scaling relations from two-dimensional percolation to models in different settings is valuable for: establishing comparisons between up to constants bounds for the derivative of an increasing event, versus the derivative of the specific heat; determining how the emergence of macroscopic clouds, which constitutes an abrupt change of behavior near the critical point of the planar Random-Cluster model, relates to the number of edges in connected components of FK percolation; comparisons with critical exponents appearing in other two-dimensional models (potentially for the Statistical Physics model Liouville Quantum gravity) which has intrinsic distance exponents rooted in Conformal Field theory; comparisons to  lower bounds for the derivatives with respect to a probability measures, coupled with the OSSS inequality, for obtaining lower bounds on crossing estimates, [13]; how the quantification on the set of pivotal points, as expressed for FK percolation, is related to scaling relations for other models, as the two dependent percolation models analyzed  in [1]; difficulties associated with obtaining conditions on up to constants upper and lower bounds for the natural logarithm of other covariance structure, rather than the one already identified for the planar Random-Cluster model, [11]; hypothesizing on connections between integrability, and exact solvability with the scaling and hyperscaling exponents, completely separate from the infrastructure of the Quantum Inverse scattering method, as reflected through the computation of intertwining vectors and the transfer matrix by the author for a Solid-on-Solid model, [31]; contour systems, along with procedures for consolidating countably many contours under novel systems, besides those which have been examined for Peierls-type arguments, [34]; characterizations to whether the coupling constants for merging the interactions of two Ising models are equal (corresponding to ${\tiny U \equiv J}$ when ${\tiny J \geq U}$).

Given all of these considerations, we pursue directions of research for other models which are not explicitly stated, yet still possible through expected implications for other settings, [11]. The Loop $O \big( n \big)$ model, despite conjectured to have the same collection of scaling relations as does the planar Random-Cluster model, remains a valuable source for characterizing critical and near-critical behaviors of other models. The covariance structure, through up to constants bounds obtained in [11], can be related straightforwardly to expressions for the covariance of the Ashkin-Teller model discussed in [2]. However, this comparison between the covariance of the planar Random-Cluster and Ashkin-Teller models is limited, particularly from the fact that the underlying structure on the reference probability distribution can differ according to defects, or even to the artefacts from high-temperature expansions, as in the case for the loop $O \big( n \big)$ model which was alluded to in [16] (related to the discussions provided in [12,13,14,15,17,18]).

Whether similar contributions exist (akin to the influence of the ghost field $h$ in the planar Random-Cluster model analyzed in [13]), can be related to objects such as the spontaneous magnetization, or other order parameters, is of great value to explore for obtaining scaling and hyperscaling relations, as recently formulated in a separate work due to the author, [35].

\subsection{This paper's contributions}

\noindent This paper leverages previous work recently completed by the author, [35], for: (1) demonstrating how the bootstrap percolation correlation length can be put to other uses separate from obtaining scaling relations in the near-critical and critical regimes; (2) introducing a separate correlation length of interest corresponding to the length over which groups of vertices in a bootstrap percolation configuration can simultaneously switch to a '$+1$' label in a single instance of time; (3) clarifying the impact of a monotonicity assumption on couplings (specifically from the perspective that monotone couplings for the planar Random-Cluster model which are responsible for the so-called macroscopic clouds of edges account for edges appearing from the behavior of a self-organization mechanism when approaching criticality); (4) probabilistic objects underlying the emergence of sites predicted by couplings that are not necessarily monotone when approaching a critical parameter from subcriticality; (5) differences from dependencies in percolation configurations of the dynamical elliptic percolation model under the bootstrap, versus those encountered in the planar Random-Cluster model; (6) relationships between the coupling of vertices for the bootstrap percolation model and its update rule which stipulates that sites that are initially uninfected (ie, sites with a $'-1'$ label) can never flip back to a $'-1'$ label when updated with a $'+1'$ label; (7) points of comparison with the time-dependent dynamics associated with Glauber dynamics of the Ising model; (8) future implications regarding quasimultiplicativity of crossing probabilities and several closely related objects, whether suitably defined stability properties for other dependent percolation models of interest exist, and the similar research directions.

\section{Objects from Statistical Physics}

\subsection{Correlation lengths of other models in Statistical Physics}

\noindent We discuss the random-field Potts model (RFPM) related to previous work of the author, [29], which serves as motivation for connections between the characteristic and correlation lengths of the planar Random-Cluster model.

\bigskip

\noindent \textbf{Definition} \textit{1} (\textit{q-state, Random-field Potts model Hamiltonian}). Introduce, for nearest-neighbors ${\tiny u , v \in V \big(} \textbf{Z}^2 {\tiny \big)}$, 

{\small \begin{align*}
 \mathcal{H}^{\mathrm{RFPM}, \mathrm{w} \backslash \mathrm{f} } {\tiny \big( s , \Lambda_N ,      q  , h   \big) \equiv }   \mathcal{H}^{\mathrm{w}  \backslash \mathrm{f}} {\tiny \big(   s , \Lambda_N ,      q  ,h  \big)   \equiv  }     \beta  \underset{i ,j \in \Lambda_N}{\underset{i \sim j}
{\sum}}  \big\{   \delta_{s_i , s_j}     \big\}    +  \beta 
 \underset{i \in \Lambda_N , j \notin \Lambda_N}{\underset{i \sim j }{\sum}}  \big\{ 
 \overset{q-1}{\underset{\alpha=0}{\sum}}   \epsilon h^{\alpha}_i \delta_{s_i,\alpha}   \big\}      \text{, } 
\end{align*} }

\noindent corresponding to the Hamiltonian of the model under the spin space $\big\{ {\tiny  0 , \cdots , q-1 } \big\}^{\Lambda_N} $ with wired, or free, boundary conditions, for inverse temperature ${\tiny \beta > 0}$, ${\tiny q, \epsilon >0}$, and Kronecker delta, with,

{\small \begin{align*}
      \big\{ {\tiny \delta_{s_i , s_j} \equiv 1 }  \big\}  \Longleftrightarrow \big\{ {\tiny s_i \equiv s_j }   \big\}  \text{, }  \end{align*}

      \begin{align*} \big\{ {\tiny \delta_{s_i,\alpha} \equiv 1 } \big\}  \Longleftrightarrow  \big\{ {\tiny \big\{ s_i \equiv \alpha \big\} \in \big\{ 0 , \cdots , q-1 \big\} }    \big\}       \text{, } 
\end{align*} } 

\noindent for the quenched field,

{\small \begin{align*}
h_i \delta_{s_i,\alpha}  \equiv \underset{\alpha \in \{ 0 , \cdots , q-1 \}}{\bigcup}       h^{\alpha}_i \delta_{s_i,\alpha}   \text{, }  
\end{align*} }

\noindent given by the collection,

{\small \begin{align*}
  h \equiv \underset{i \in \Lambda_N}{\bigcup} h_i \equiv  \underset{\alpha \in \{ 0 , \cdots , q-1 \}}{\underset{i \in \Lambda_N}{\bigcup}}  
h^{\alpha}_i    \equiv \big\{ {\tiny \forall  i \in \Lambda_N  , \exists  \text{ } {0 \leq \alpha \leq q-1} \text{ }  : \text{ }      h^{\alpha}_i \sim } \textbf{N} {\tiny \big(     0 , \epsilon^{-2} \big)  }     \big\}  \text{, }
\end{align*} } 

\bigskip

\noindent \textbf{Definition} \textit{2} (\textit{Random-field Potts model probability measure, and expectation, from the Hamiltonian}). Introduce,

{\small \begin{align*}
    \textbf{P}^{\mathrm{w} \backslash \mathrm{f}}_{\beta, \Lambda_N, h} {\tiny \big[            s      \big]   \equiv}  \text{ } \textbf{P}^{\mathrm{w} \backslash \mathrm{f}}_{\Lambda_N} {\tiny \big[            s      \big] \equiv   } \text{ } \mathcal{Z}^{-1} \mathrm{exp} \big[ {\tiny - \beta  \cdot \mathcal{H}^{\mathrm{w}  \backslash \mathrm{f}} \big( s  , \Lambda_N , q      , h    \big)  }   \big]       \text{, }  
\end{align*} }

\noindent corresponding to the probability measure of sampling the spin configuration $s$ from the random-field Potts model, at inverse temperature ${\tiny \beta >0}$, with partition function ${\tiny \mathcal{Z}} $ so that $ \textbf{P}_{\Lambda_N} {\tiny \big[ \cdot \big]}$ is a probability measure. From this base probability measure, we denote the expectation of RFPM with, 

{\small \begin{align*}
    < \cdot >^{\mathrm{w}}   \equiv   < \cdot >_{\textbf{P}^{\mathrm{w}}_{\beta , \Lambda_N , h }}    \text{, }  
\end{align*} } 

\noindent corresponding to the wired boundary condition expectation, and,

{\small \begin{align*}
    < \cdot >^{\mathrm{f}}   \equiv   < \cdot >_{\textbf{P}^{\mathrm{f}}_{\beta , \Lambda_N , h }}   \text{, }   
\end{align*} }

\noindent corresponding to the free boundary condition expectation.

\bigskip 

\noindent \textbf{Definition} \textit{3} (\textit{probability measure and expectation for the quenched field}). From the quantity ${\tiny h}$ introduced above with \textbf{Definition} \textit{1}, denote the probability measure, and expectation, with respect to ${\tiny h}$ with $\mathscr{P}$ and $\mathscr{E}$, respectively.

\bigskip

\noindent \textbf{Definition} \textit{4} (\textit{spontaneous magnetization of the random-field Potts model}). Introduce,

{\small \begin{align*}
 \mathscr{M}_{\beta , \Lambda_N , h} \equiv   \mathscr{M} \equiv \frac{1}{2}   \mathscr{E} {\tiny \big[ }  <     s^{\mathrm{w}}_{0}    >^{\mathrm{w}} - <   s^{\mathrm{f}}_0    >^{\mathrm{f}}        {\tiny \big] }  \text{, }
\end{align*} }

\noindent corresponding to the RFPM spontaneous magnetization, for spins ${\tiny s_0}$ located at the origin.

\bigskip

\noindent \textbf{Definition} \textit{5} (\textit{correlation length}). Introduce, for some ${\tiny \mathscr{L} \in} \textbf{R}$,

{\small \begin{align*}
\mathscr{L} {\tiny \big(           \beta , N  , \mathcal{M} , h   \big) }  \equiv   \mathscr{L} \equiv     \underset{N > 0}{\mathrm{min}} \big\{ {\tiny \forall   N  , \exists \mathcal{M} \in \big( 0 ,1 \big) :   \mathscr{M}_{\beta , \Lambda_N , h}  \leq \mathcal{M}  }   \big\}      \text{, } 
\end{align*} }

\noindent corresponding to the RFPM \textit{correlation length}.

\subsection{Objects from the planar Random-Cluster model}

\subsubsection{Configurations and their boundary conditions over finite volume}

\noindent We provide a brief overview of properties of the Random-Cluster and Ising models from [13]. Fix ${\tiny G \equiv \big( V , E \big)}$. Over the support of this graph, denote the random cluster measure as,

{\small \begin{align*}
 {\tiny \phi^{\xi}_{p,q,G} \big( \omega \big) = \frac{p^{\mathrm{o}\big(\omega \big)} \big( 1 - p \big)^{\mathrm{c}(\omega)} q^{k \big( \omega \big)}}{Z^{\xi} \big( p , q , G \big)}   } \text{, } 
\end{align*}} 

\noindent in which the probability of sampling a \textit{random cluster configuration}, ${\tiny \omega}$, under ${\tiny \phi}$ with boundary conditions ${\tiny \xi}$ is dependent upon the product of the ${\tiny p}$, ${\tiny 1-p}$, and the number of clusters ${\tiny q}$.  under boundary conditions ${\tiny \xi}$, where,

{\small \begin{align*}
  {\tiny p^{o \big( \omega \big)} \equiv}  \textit{The probability $p$ raised to the number of open edges of $\omega$}  , \end{align*}

  \begin{align*} 1 -   {\tiny p^{c\big( \omega \big)} \equiv } \textit{The probability $1-p$ raised to the number of closed edges of $\omega$}  , \end{align*} }

{\small   \begin{align*}   {\tiny q^{k\big(\omega \big)} \equiv }\textit{the number of clusters contained within $\omega$} ,  
\end{align*} }

\noindent and normalizing constant ${\tiny Z^{\chi}_{\Lambda} \big( \omega \big)}$, the partition function, so that the probabilities distributed under the law ${\tiny \phi^{\xi}_{\Lambda} \big[ \cdot \big]}$ sum to ${\tiny 1}$. The boundary conditions, ${\tiny \xi \in \big\{0,1, 0/ 1 \big\}}$, are assigned to partitions of vertices on the boundary of some finite volume according to the following conventions,

{\small \[
\left\{\!\begin{array}{ll@{}>{{}}l}
  0 \equiv \textit{Boundary conditions for the Random-Cluster measure where edges of the boundary} \\ \textit{ of a finite volume of $\textbf{Z}^2$  are left open, ie unoccupied}  , \\ \\  1 \equiv \textit{Boundary conditions for the Random-Cluster measure where edges of the boundary } \\ \textit{of a finite  volume of $\textbf{Z}^2$ are left closed, ie occupied}   , \\ \\ 0 \backslash 1 \equiv \textit{Boundary conditions for the Random-Cluster measure where a partition of } \\ \textit{boundary of a finite volume of $\textbf{Z}^2$ are left closed, ie occupied}   , 
\end{array}\right.
\]}

 \noindent respectively denote the measures with free, wired and Dobrushin boundary conditions in which all vertices at the bottom of the strip are wired.

In the denominator of the probability measure above, the partition function ${\tiny Z}$ ensures that ${\tiny \phi^{\xi}_{p,q,G} \big[ \cdot \big]}$ is a probability measure. From the random cluster measure, there exists a bijection to Eulerian loop configurations, in which the probability measure, under such a transformation, instead takes the form, [7],

{\small \begin{align*}
    {\tiny \phi^{a,b}_{p,\sqrt{2},G} \big( \omega \big)    = \frac{\sqrt{2}^{|\mathrm{loops}|} x \cdot \big( p \big)^{|\mathrm{open \text{ } bonds }|}}{\widetilde{Z}^{a,b} \big( p , G \big) }  }  \text{, } 
\end{align*} }

\noindent which can be obtained by Euler's formula, for the normalizing constant ${\tiny \widetilde{Z}}$, and for,

\begin{tabular}{|l|l|l|} \hline
\parbox[t]{0.25\textwidth}{ 
  \begin{itemize} 
  \item \underline{Objects}

  \bigskip 
    \item[$\bullet$]  \textit{One arm event}

    \bigskip

    \item[$\bullet$] \textit{Four arm event}

       \bigskip 
    \item[$\bullet$] \textit{Susceptibility}

       \bigskip 
       
   \item[$\bullet$]  \textit{Correlation length}

       \bigskip 
    \item[$\bullet$]  \textit{Characteristic length}

       \bigskip  
    \item[$\bullet$] \textit{Mixing rate}

       \bigskip 
    \item[$\bullet$]  \textit{Mixing rate at the correlation length }

       \bigskip  
    \item[$\bullet$]  \textit{Mixing rate at the characteristic length }

    \bigskip

    \item[$\bullet$]  \textit{One arm exponent}

    \bigskip

    \item[$\bullet$]  \textit{Four arm exponent}

    \bigskip

    \item[$\bullet$] \textit{Influence of an edge exponent}

    \bigskip

   \item[$\bullet$]   \textit{Difference between the correlation and characteristic lengths}
  \end{itemize}
} &  
\parbox[t]{0.4\textwidth}{ 
  \begin{itemize} 
   \item \underline{Random-Cluster model}

  \bigskip 
   \item[$\bullet$]  $\pi^{\mathrm{RC}}_1 {\tiny \big( } p {\tiny \big)} $

    \bigskip

    \item[$\bullet$]  $\pi^{\mathrm{RC}}_4 {\tiny \big( } p {\tiny \big)}  $

       \bigskip 
    \item[$\bullet$]    $\chi^{\mathrm{RC}} {\tiny \big( } p {\tiny \big)} $           

       \bigskip 
       
    \item[$\bullet$]     $L^{\mathrm{RC}} {\tiny \big( } p {\tiny \big)} $  

       \bigskip 
   \item[$\bullet$]   $\xi^{\mathrm{RC}} {\tiny \big( } p {\tiny \big)} $  
    \bigskip   
       \bigskip  
  \item[$\bullet$]  $\Delta^{\mathrm{RC}} {\tiny \big( } p {\tiny \big)}  $
    \bigskip   
     
   \item[$\bullet$]  $\Delta^{\mathrm{RC}} {\tiny \big( } L^{\mathrm{RC}} {\tiny \big( }  p {\tiny \big)} {\tiny \big)}  $ 
  \bigskip  
      \bigskip  
       
    \item[$\bullet$]  $\Delta^{\mathrm{RC}} {\tiny \big( } \xi^{\mathrm{RC}} {\tiny \big( }  p {\tiny \big)} {\tiny \big)}  $  

        \bigskip 

 \bigskip 

  \bigskip  
   \item[$\bullet$]  $\xi^{\mathrm{RC}}_1 {\tiny \big(} p {\tiny \big)} $

    \bigskip

    \item[$\bullet$]  $\xi^{\mathrm{RC}}_4 {\tiny \big(} p {\tiny \big)} $

    \bigskip

    \item[$\bullet$] $i^{\mathrm{RC}}{\tiny \big(} p {\tiny \big)} $

    \bigskip

       \bigskip

   \item[$\bullet$]  $L^{\mathrm{RC}} {\tiny \big( } p {\tiny \big)} - \xi^{\mathrm{RC}} {\tiny \big( } p {\tiny \big)} \equiv \bigg( L^{\mathrm{RC}}  - \xi^{\mathrm{RC}} \bigg) {\tiny \big( } p {\tiny \big)} $

  \end{itemize}
} &  
\parbox[t]{0.4\textwidth}{ 
  \begin{itemize} 
    \item \underline{Elliptic bootstrap percolation}

  \bigskip 
    \item[$\bullet$]  $\pi^{\mathrm{BP}}_1 {\tiny \big( } t {\tiny \big)} $

    \bigskip

    \item[$\bullet$]  $\pi^{\mathrm{BP}}_4 {\tiny \big( } t {\tiny \big)}  $

       \bigskip 
    \item[$\bullet$]    $\chi^{\mathrm{BP}} {\tiny \big( } t {\tiny \big)} $           

       \bigskip 
       
    \item[$\bullet$]     $L^{\mathrm{BP}} {\tiny \big( } t {\tiny \big)} $  

       \bigskip 
    \item[$\bullet$]  $\xi^{\mathrm{BP}} {\tiny \big( } t {\tiny \big)} $  
    \bigskip   
       \bigskip  
   \item[$\bullet$] $\Delta^{\mathrm{BP}} {\tiny \big( } t {\tiny \big)}  $
    \bigskip   
     
    \item[$\bullet$]  $\Delta^{\mathrm{BP}} {\tiny \big( } L^{\mathrm{BP}} {\tiny \big( }  t {\tiny \big)} {\tiny \big)}  $ 
  \bigskip  
      \bigskip  
       
    \item[$\bullet$]  $\Delta^{\mathrm{BP}} {\tiny \big( } \xi^{\mathrm{BP}} {\tiny \big( }  t {\tiny \big)} {\tiny \big)}  $  

        \bigskip 

 \bigskip 

  \bigskip  
   \item[$\bullet$]  $\xi^{\mathrm{BP}}_1 {\tiny \big(} t {\tiny \big)} $

    \bigskip

   \item[$\bullet$] $\xi^{\mathrm{BP}}_4 {\tiny \big(} t {\tiny \big)} $

    \bigskip

   \item[$\bullet$] $i^{\mathrm{BP}}{\tiny \big(} t {\tiny \big)} $

    \bigskip

       \bigskip

    \item[$\bullet$]  $L^{\mathrm{BP}} {\tiny \big( } t {\tiny \big)} - \xi^{\mathrm{BP}} {\tiny \big( } t {\tiny \big)} \equiv \bigg( L^{\mathrm{BP}}  - \xi^{\mathrm{BP}} \bigg) {\tiny \big( } t {\tiny \big)} $

  \end{itemize}
} \\ \hline 
\end{tabular}

\bigskip 
\noindent \textit{Table 1}. An overview of the objects for other dependent percolation models rather than the planar Random-Cluster model previously examined by Duminil-Copin and Manolescu. Each object associated with the elliptic bootstrap percolation model presented in the rightmost side of the above table is defined in the next section after emphasizing differences compared with the mixing rate and related objects from the Ashkin-Teller model, another model of Statistical Physics whose scaling exponents have already been obtained from other methods independently of the framework proposed by Duminil-Copin and Manolescu.

{\small \begin{align*}
 {\tiny  x \big( p \big) \equiv \frac{p}{\sqrt{2} \big( 1 - p \big)} }   \text{. } 
\end{align*} }

\noindent Aside from introducing the Random-Cluster model and its probability measure, the Ising model is another celebrated model of statistical mechanics, which can be defined first with the Hamiltonian,

{\small \begin{align*}
      {\tiny \mathcal{H} \big( \sigma , \Lambda \big) \equiv \mathcal{H} \big( \sigma \big) \equiv } \underset{i,j\in \Lambda}{\underset{i \sim j}{\sum}}  \big\{  {\tiny J_{ij} \sigma_i \sigma_j  } \big\} + \underset{i \in \partial \Lambda}{\sum}  \big\{ {\tiny h_i \sigma_i }  \big\}   \text{, }  
\end{align*} }

\noindent with the corresponding probability measure,

{\small \begin{align*}
 \textbf{P}^{\chi}_{G}  {\tiny \big( \sigma \big) \equiv    \frac{\mathrm{exp} \big[ - \beta \mathcal{H} \big( \sigma \big) \big] }{Z^{\chi} \big( \sigma , G \big) }   }    \text{, }   
\end{align*}}

\noindent for boundary conditions $\chi$ at inverse temperature $\beta$, and partition function $Z$ so that the expression above is a probability measure. With respect to $ \textbf{P}^{\chi}_{G} {\tiny \big( \cdot \big)}$, there exists a relation between the probability measures of the Ising and Random-Cluster models, in which, [7],

{\small \begin{align*}
  \textbf{E}^{\mathrm{free}}_G \big[ {\tiny \sigma \big( 0 \big) \sigma \big( a \big) }  \big]  = \phi^0_{p,2,G} {\tiny  \big( 0 \longleftrightarrow a \big)  }   \text{, }  
\end{align*} }

\noindent under free boundary conditions, in which the spin-spin correlations at the origin and point $a$ under the expectation of the Ising model are equivalent to the probability of a connectivity event, ${\tiny \big\{ 0 \longleftrightarrow a \big\}}$, between the points ${\tiny 0}$ and ${\tiny a}$, occurring under free boundary conditions in the Random-Cluster model.

\bigskip

\noindent The notion of duality has played a significant role in several models of statistical physics. For the Random-Cluster model, the self-dual point, ${\tiny p_{\mathrm{sd}} \big( q \big)}$, takes the form,

{\small \begin{align*}
    {\tiny p_{\mathrm{sd}} \big( q \big) \equiv  \frac{\sqrt{q}}{\sqrt{q}+1} } \text{, } 
\end{align*} }

\noindent arises from the conditions,

{\small \begin{align*}
    {\tiny p^{*} \big( p , q \big) \equiv \frac{\big( 1 - p \big) q}{\big( 1 - p \big) q + p } }  \text{, } 
\end{align*} }

\noindent and,

{\small \begin{align*}
  {\tiny \frac{ p^{*} p }{\big(1 - p^{*} \big) \big( 1 - p \big) } = q  }   \text{, } 
\end{align*} }

\noindent being satisfied.  As ${ q \longrightarrow q_c}$, it is of interest to study the behavior of a sequence of self-dual points up to ${\tiny q_c}$, namely through,

{\small

\begin{align*}
  \big\{  {\tiny p_{\mathrm{sd}} \big( q \big) } \big\}_{q \leq q_c } \equiv  \bigg\{ {\tiny \frac{\sqrt{q}}{\sqrt{q}+1} }  \bigg\}_{q \leq q_c}   . 
\end{align*}

}

\noindent Under the assumption that $q \equiv 2$ in the Random-Cluster model, the fermionic observable takes the form, [7],

{\small \begin{align*}
  {\tiny F \big( e \big) \equiv }  \phi^{a,b}_{p,G} \big[ {\tiny \mathrm{exp} \big( {\tiny {i} \big/ {2} } \cdot  W_{\gamma} \big( e , e_b \big) \big) } \cdot \textbf{1}_{e \in \gamma}  \big] \text{, } 
\end{align*} } 

\noindent where the quantity ${\tiny W_{\gamma} \big( \cdot , \cdot \big)}$ in the exponential denotes the winding number of the path ${\tiny \gamma}$, namely the number of left and right turns of the exploration path, ie the total rotation of the path measured in radians between ${\tiny e}$ and ${\tiny e_b}$.

\noindent Observables of the form, and similar forms, above have many applications. In [6], it was shown that the correlation length diverges as $p \longrightarrow {\tiny p_c \big( q \big)}$ from above, which is given by the reciprocal of the infimum,

{\small \begin{align*}
{\tiny \xi_{\mathrm{RC}}  \big( p \big)^{-1} \equiv  - } \underset{n > 0 }{\mathrm{inf}}   \bigg\{ {\tiny \frac{1}{n}} \cdot   {\tiny \mathrm{log} }  \text{ }      \phi^0_{\textbf{Z}^2,p,q} \big[ 0 \longleftrightarrow {\tiny \big( n , 0 \big) }  \big]   \bigg\}      \longrightarrow 0  \text{. } 
\end{align*} }

\noindent On the other hand, in the Ising model, an observable can be defined, which shares connections with massive, and massless s-holomorphicity, [13], which is a function of the form, [7],

{\small \begin{align*}
     {\tiny f \big( a, z \big) \equiv }  {\tiny \frac{1}{Z^{\chi}} } \cdot  \bigg\{ \underset{\gamma : a \longrightarrow z}{\sum} \big\{  \mathrm{exp} \big[   {\tiny - 2 \beta } \cdot  \big|  \mathrm{edges} {\tiny \big( \gamma \big) }        \big| - {\tiny {i} \big/ {2} } \cdot   {\tiny W_{\gamma} \big( a , z \big)   }    \big] \big\}  \bigg\}   \text{, } 
\end{align*} }

\noindent over a discrete domain $\Omega$, the union of faces of $\textbf{Z}^2$, for the midpoints of edges $a$ and $z$. In addition to the observables ${\tiny F \big( e \big)}$ and ${\tiny f \big( a , z \big)}$ introduced above, it continues to remain of interest to determine properties of observables for other models [6]. Next, we describe connections between a few properties that are satisfied by the Random-Cluster model, as well as several other models.

\subsubsection{Spatial Markov Property, Comparison between Boundary Conditions, and the Fortuin-Kestelyn-Ginibre lattice condition}

\noindent There are a variety of mixing properties for several models in Statistical Physics, such as those previously analyzed by the author for the 20-vertex model, [31], which share similarities with the following properties of the Random-Cluster model. The probability measure for the Random-Cluster model, given the restriction of the number of clusters ${\tiny q}$ such that ${\tiny 1 \leq q \leq 4}$, satisfies the following collection of relations, [13],

{\small \[
\left\{\!\begin{array}{ll@{}>{{}}l} 
       \boxed{R1}:  \eta = 2 \xi_1   ,  \\    \\  \boxed{R2}:  \chi = {\tiny \frac{\xi_1}{2 - \xi_1 }  }  ,  \\  \\            \boxed{R3}: \delta = \frac{2 - \xi_1}{\xi_1 }  , \\  \\  \boxed{R4}:    \beta = \nu \xi_1      , \\ \\ \boxed{R5}:    \gamma = {\tiny \big( 2 - 2 \xi_1 \big)}  \nu      , \\ \\ \boxed{R6}:    2 - 2 \nu      , \\  \\ \boxed{R7}: \nu {\tiny \big( 2 - i \big)}  = 1  , \\ 
\end{array}\right.
\] }

\bigskip

\noindent It remains an area of great research interest as to whether the closed form expression for $\alpha$ can be obtained through assumptions relating to integrability, as mentioned in [11].

\bigskip

\noindent Under the assumption that one has planar, locally-finite doubly periodic connected graph $\mathscr{G}$ that is invariant under reflections with respect to the line $\big\{ {\tiny  (0,y) , y \in} \textbf{R} \big\}$, \textbf{Theorem} \textit{1.1} of {[34]} asserts the existence of a critical point ${\tiny p_c \equiv p_c \big(\mathscr{G}\big)}$ for which:

{\small \begin{itemize}
    \item[$\bullet$] Given ${\tiny p < p_c}$, there exists ${\tiny c \equiv c \big( p , \mathscr{G}\big)}$ such that a path of open edges exists between ${\tiny x,y \in \mathscr{G}}$, in which, \begin{align*}
    \phi \big[ {\tiny x \longleftrightarrow y } \big] \leq \mathrm{exp} \big[ {\tiny  - c \big| x- y \big| }\big]   \text{. } 
\end{align*}

\item[$\bullet$] Given ${\tiny p > p_c}$, there exists a.s. an infinite open cluster under ${\tiny \phi \big( \cdot \big)}$, in which, \begin{align*}
    \phi \big[ {\tiny | C \big( x,y \big)| = + \infty }  \big] > 0    \text{, } 
\end{align*}

\noindent where ${\tiny C \big( x,y \big)}$ denotes the cluster between ${\tiny x,y \in \mathscr{G}}$.
\end{itemize} }

\noindent To demonstrate that such a sharp phase transition exists for this ${\tiny p_c}$, additional properties of ${\tiny \phi}$ are used, including,

\begin{itemize}
    \item[$\bullet$] \textit{FKG inequality}: Given two increasing events $A,B$, and boundary conditions $\xi$, \begin{align*}
    \phi^{\xi} \big[ {\tiny A \cap B } \big] \geq \phi^{\xi} \big[ {\tiny A }  \big] \phi^{\xi} \big[ {\tiny B } \big]     \text{, } 
\end{align*}

\item[$\bullet$] \textit{Domain Markov Property (DMP)}: Given boundary conditions ${\tiny \xi}$, one has the equality, \begin{align*}
  \phi \big[ {\tiny  \omega|_{G} = \cdot \big| \chi \big( \omega\big)    \equiv \xi}  \big] \equiv \phi^{\xi} {\tiny \big[  \cdot  \big] }  \text{, } 
\end{align*}

\noindent for a \textit{Random-Cluster configuration} ${\tiny \chi \big( \omega \big)}$.

\bigskip 

\item[$\bullet$] \textit{Comparison between boundary conditions (CBC)}: Given two pairs of boundary conditions ${\tiny \xi_1}$ and ${\tiny \xi_2}$, with ${\tiny \xi_1 \leq \xi_2}$, ${\tiny q \geq 1}$, and ${\tiny p}$, for an increasing event ${\tiny A}$, ${\tiny \phi^{\xi_1} \big( A \big)  \leq \phi^{\xi_2} \big( A  \big)}$.

\bigskip 

\item[$\bullet$] \textit{Comparison between edge parameters}: Given two edge parameters ${\tiny p_1}$ and ${\tiny p_2}$, with ${\tiny p_1 \leq p_2}$, for boundary conditions ${\tiny \xi}$ and ${\tiny q \geq 1}$, and an increasing event ${\tiny A}$, ${\tiny\phi_{p_1, q} \big( A \big) \equiv \phi_{p_1} \big( A \big) \leq \phi_{p_2} \big( A \big) \equiv \phi_{p_2 , q} \big( A \big)}$.
\end{itemize}

\bigskip

\noindent With the FKG, SMP, CBC, and comparison between edge parameters properties, explicitly the threshold $p_c$ for which the statement of \textbf{Theorem} \textit{1.1} holds is given by the probability of obtaining an infinite \textit{open} path, with,

\begin{align*}
  p_c \equiv \mathrm{inf} \big\{   {\tiny  p \in \big( 0 ,1 \big) } :        \phi^0 {\tiny \big[ x \longleftrightarrow + \infty \big]}  > 0         \big\}  \text{, } 
\end{align*}

\noindent while another closely related threshold is explicitly given by the probability of obtaining an open path to the boundary of the box of size length ${\tiny n}$, ${\tiny \partial \Lambda_n}$, with,

{\small \begin{align*}
 \widetilde{p_c} \equiv   \mathrm{sup} \big\{    {\tiny p \in \big( 0 ,1 \big) } :  \underset{n \longrightarrow + \infty}{\mathrm{lim}}  - \frac{1}{n} \cdot  \mathrm{log} \text{ }      \phi^0        {\tiny \big( 0 \longleftrightarrow \partial \Lambda_n \big)      }   \big\}     \text{. } 
\end{align*}}

\subsection{Objects from the Loop $O( n ) $ model}

\noindent The Gibbs measure on a random configuration ${\tiny \sigma}$ in the loop $O(n)$ model is of the form,

{\small \begin{align*}
    {\textbf{P}}_{\Lambda,x,n}^{\xi} {\tiny \big(\sigma \big) = \frac{x^{e \big(\sigma \big)} n^{l \big(\sigma \big)}}{Z_{\Lambda, x,n}^{\xi}} } \tag{Loop measure} \text{ , }
\end{align*}}

\noindent where ${\tiny e \big(\sigma \big)}$ denotes the number of edges, ${\tiny l \big( \sigma \big)}$ the number of loops, given by,

{\small \begin{align*}
  {\tiny  l \big( \sigma \big) } =    \# \big\{ \textit{loops: loops belong to $\sigma$} \big\}              , 
\end{align*}}

\noindent ${\tiny \Lambda \subsetneq } \textbf{H}$, ${\tiny \xi \in \big\{0,1, 0 / 1 \big\}}$ corresponding to the collection of possible boundary conditions,

{\small \[
\left\{\!\begin{array}{ll@{}>{{}}l} 
 0 \equiv \textit{Boundary conditions for the high-temperature spin measure where the face of a } \\ \textit{hexagon incident  to the boundary is not colored black}   , \\ \\  1 \equiv \textit{Boundary conditions for the high-temperature spin measure where the face of a } \\ \textit{hexagon incident to the boundary is  colored black} ,   \\ \\ 0 \backslash 1 \equiv  \textit{Boundary conditions for the high-temperature spin measure where a fixed } \\ \textit{proportion of faces of hexagons are not colored black, while the remaining proportion } \\ \textit{of faces of hexagons are colored black}           , 
\end{array}\right.
\] }

\noindent and ${\tiny Z_{\Lambda, x,n}^{\xi}}$ is the partition function which normalizes $\textbf{P}_{\Lambda, x,n}^{\xi} {\tiny \big[ \cdot \big]}$ so that it is a probability measure. Equivalently, the loop configurations distributed according to the above law can also be thought of as \textit{loop} configurations, namely subgraphs of even degree. To this end, we denote $G$ as a finite subgraph of $\textbf{H}$, and would like to study the behavior of the Spin Measure below as ${\tiny G } \longrightarrow \textbf{H}$. The notion by which ${\tiny G}$ will be said to converge to that of $\textbf{H}$ is obtained through the weak limit procedure '$\longrightarrow$'. In particular, we restrict the parameter regime of ${\tiny x} $ to that of {[8]}, in which the loop $O(n)$ model satisfies the strong FKG lattice condition and monotonicity through a spin representation measure albeit ${\textbf{P}}_{\Lambda,x,n}^{\xi}  {\tiny \big[ \cdot \big]}$ not being monotonic.

By construction, ${\textbf{P}}_{\Lambda,x,n}^{\xi}$ is invariant under ${\tiny {2 \pi} \big/ {3}}$ rotations. For the high-temperature expansion below, we take the number of loops $n$ to satisfy $n \geq 2$. This serves the role of considering the supercritical behavior of the loop $O(n)$ model. Through this extension for ${\tiny n \geq 2}$ of the spin representation of $\textbf{P}_{\Lambda,e(\sigma),l(\sigma)}^{\xi} {\tiny \big[ \cdot \big]}$, the measure on spin configurations ${\tiny \sigma^{\prime} \in \Sigma \big(G, \tau \big)}$, for configurations,

{\small \begin{align*}
    \sigma^{\prime} =  \big\{  \textit{Spin configuration of the high-temperature expansion obtained from $\sigma \sim \textbf{P}^{\xi}_{\Lambda,x,n} {\tiny \big[ \cdot \big]}$}  \big\}  \\ \in \big\{ \pm 1 \big\}^{F ( \textbf{H}^* ) }  , 
\end{align*} }

\noindent with,

{\small \begin{align*}
    \big\{ \pm 1 \big\}^{F ( \textbf{H}^* ) } \equiv \big\{ F \big( \textbf{H}^{*} \big) :  \big\{  F \big( \textbf{H}^{*} \big) =  +1 \Longleftrightarrow \textit{three vertices of the face of $\textbf{H}^{*}$ are col-} \\ \\ \textit{ored black, or white} \big\}  , \\  \\ \big\{ F \big( \textbf{H}^{*} \big) =  - 1  \Longleftrightarrow \textit{three vertices of the face of $\textbf{H}^{*}$ are not all colored black, or white} \big\}  \big\} , \\ 
\end{align*}     }

\noindent whose length, and number of connected components, are defined as,

{\small \begin{align*}
 {\tiny l \big( \sigma^{\prime} \big) = }  \textit{length of $\sigma^{\prime}$}  , \end{align*}

 \begin{align*} {\tiny k \big( \sigma^{\prime} \big) = }   \textit{number of connected components of $\sigma^{\prime}$}  =      \# \big\{ \textit{faces} \in F \big( \textbf{H}^{*} \big) :  \textit{faces}  \\ \\ = \big\{ + 1 \big\}^{F(\textbf{H}^{*} )}   \big\}                   , 
\end{align*} }

\noindent supported over, 

 {\small \begin{align*}
 G {\tiny \big(} \textbf{T}^{*} {\tiny \big) }   \equiv  G {\tiny \big( }\textbf{H} {\tiny \big) }  =   \big( {\tiny V \big(}  \textbf{H} {\tiny \big) , E \big(}  \textbf{H} {\tiny \big) }  \big)      ,  
\end{align*} }

\noindent is of the form,

 {\small \begin{align*}
     \mu_{G, x , n}^{\tau}(\sigma^{\prime}) = \frac{ {\LARGE n^{k(\sigma^{\prime})} x^{e(\sigma^{\prime})} \text{ } \mathrm{exp} \big[   h r(\sigma^{\prime}) + \frac{h^{\prime}}{2} r^{\prime}(\sigma^{\prime})  \big]  } }{Z_{G,x,n}^{\tau} \big( \sigma^{\prime} , r , r^{\prime} \big)}  \equiv  \frac{ {\LARGE n^{k(\sigma^{\prime})} x^{e(\sigma^{\prime})} \text{ } \mathrm{exp} \big[   h r(\sigma^{\prime}) + \frac{h^{\prime}}{2} r^{\prime}(\sigma^{\prime})  \big]  } }{Z_{G,x,n}^{\tau} }     \tag{Spin Measure} \text{, } \\ 
\end{align*} }

\noindent where $\tau \in \{-1,+1 \}^{\textbf{T}}$, ${\tiny \Sigma \big(G,\tau \big)}$ is the set of spin configurations coinciding with $\tau$ outside of ${\tiny G} $, ${\tiny r \big(\sigma^{\prime} \big) = \sum_{u \in G} \sigma^{\prime}_u}$ is the summation of spins inside ${\tiny G}$, ${\tiny r^{\prime} \big(\sigma^{\prime} \big) = \sum_{\{u,v,w\} \in G} \sigma^{\prime}_u} \textbf{1}_{\{ \sigma^{\prime}_u = \sigma^{\prime}_v = \sigma^{\prime}_w \} }$ is the difference between the spins of monochromatic triangles, and ${\tiny Z_{G,n,x}^{\tau}}$ is the partition function which makes $\mu_{G , x, n }^{\tau} {\tiny  \big[ \cdot \big]}$ a probability measure.

\subsection{Objects from the 6-vertex  model}

\noindent Recall that given a six-vertex configuration $\omega$ on $\textbf{T}_N = {\tiny \big(V \big(}\textbf{T}_N{\tiny \big) , E \big(}\textbf{T}_N {\tiny \big) \big)}$, for $N$ even, is weighed according to the following product over each possible vertex type,

\begin{align*}
 {\tiny  w_{6V} \big(\omega \big) \equiv w \big(\omega \big) =       {\tiny a_1^{n_1} a_2^{n_2} b_1^{n_3} b_2^{n_4} c_1^{n_5} c_2^{n_6}  } \underset{ \{ c_1 \equiv c_2 \equiv c \} }{\underset{\{ b_1 \equiv b_2 \equiv b\} }{\underset{\{ a_1 \equiv a_2 \equiv a\} }{\overset{\mathrm{Isotropic}}{\Longleftrightarrow}} }}      {\tiny    a^{n_1+n_2}  b^{n_3+n_4}  c^{n_5+n_6}  }    \text{, }  }  
\end{align*}

\noindent for ${\tiny a_1,a_2,b_1,b_2,c_1,c_2 \geq 0}$, and each $n_i$ indicates the number of vertices of type ${\tiny i}$, from which the corresponding probability measure takes the form,

 {\small \begin{align*}
 \textbf{P}_{\textbf{T}_N} {\tiny \big[      \omega         \big]   \equiv}  \textbf{P} {\tiny \big[   \omega     \big] }     =  {\tiny \frac{w \big(\omega \big)}{Z_{\textbf{T}_N}} }  \text{, }    
\end{align*}}

\noindent satisfying the following properties,

 {\small \begin{align*}
\textbf{P}^{\xi}  \big[ {\tiny  F \big(h \big) \text{ } G \big(h \big) } \big] \text{ } \geq  \textbf{P}^{\xi} \big[ {\tiny F\big(h \big) } \big] \text{ } \textbf{P}^{\xi} \big[ {\tiny G \big(h \big) } \big]   \Longleftrightarrow  \textbf{E}^{\xi}\big[ {\tiny F\big(h \big) \text{ } G \big(h \big) }  \big] \text{ } \geq  \textbf{E}^{\xi} \big[ {\tiny F \big(h \big) } \big] \\ \times  \textbf{E}^{\xi} \big[  {\tiny G \big(h \big) }  \big] , \\  \\ \tag{$\mathrm{FKG}$} \end{align*}

\begin{align*} 
\textbf{P}^{\xi^{\prime}}\big[ {\tiny F \big(h \big) }  \big]    \geq \textbf{P}^{\xi} \big[ {\tiny F \big(h \big) } \big]   \Longleftrightarrow  \textbf{E}^{\xi^{\prime}}\big[ {\tiny F \big(h \big) } \big]    \geq \textbf{E}^{\xi} \big[ {\tiny F \big(h \big)}  \big] ,  \\ \\ \tag{$\mathrm{CBC}$} \end{align*}

\begin{align*}    \textbf{P}^{\xi} \big[ {\tiny  F \big( \big|h \big| \big)}\text{ } {\tiny G \big( \big|h \big| \big) } \big] \text{ } \geq  \textbf{P}^{\xi} \big[ {\tiny F\big( \big|h \big| \big) } \big] \text{ } \textbf{P}^{\xi} \big[ {\tiny G \big( \big|h \big| \big)}  \big]   \Longleftrightarrow  \textbf{E}^{\xi} \big[ {\tiny F\big( \big|h \big| \big) \text{ } G \big( \big|h \big| \big)}  \big] \text{ } \geq  \textbf{E}^{\xi}\big[ {\tiny F\big( \big|h \big| \big)}  \big] \\ \times \textbf{E}^{\xi} \big[ {\tiny G \big( \big|h \big| \big) } \big] ,  \\ \\ \tag{$\mathrm{FKG-|h|}$} \end{align*}

\begin{align*} 
\textbf{P}^{\xi^{\prime}}\big[ {\tiny F \big( \big|h \big| \big)  } \big]    \geq \textbf{P}^{\xi} \big[ {\tiny F \big( \big|h \big| \big) }  \big]   \Longleftrightarrow  \textbf{E}^{\xi^{\prime}}\big[ {\tiny F \big( \big|h \big| \big) } \big]    \geq \textbf{E}^{\xi} \big[ {\tiny F \big( \big|h \big| \big)} \big] , \\ \\  \tag{$\mathrm{CBC-|h|}$}     \\
    \end{align*} }

    \noindent for increasing functions ${\tiny F,G}$ defined over the set of all admissible height functions ${\tiny h}$, as well as over the absolute value of the height function ${\tiny \big| h \big|}$ under boundary conditions ${\tiny \xi}$. Whether the boundary conditions for the 6-vertex model are sufficiently flat, as opposed to having a rational slope, is of great interest pertaining to crossing estimates of the height function first obtained in [19]. For ${\tiny A,B} \nearrow$ (ie, the two increasing events ${\tiny A,B}$),

    {\small  \begin{align*}
\textbf{P}^{\xi} {\tiny \big[  A \cap B \big] \geq }     \textbf{P}^{\xi} {\tiny \big[   A \big] }  \textbf{P}^{\xi} {\tiny \big[   B \big]} \text{, } \\  \tag{$\mathrm{FKG}$}  \\  \textbf{P}^{\xi}  \big[   \cdot  | \text{ }   {\tiny h = \xi}  \text{ } \mathrm{ on } \text{ }  {\tiny D^c \cup \partial D }      \big] =     \textbf{P}^{\xi_{\partial D}} {\tiny \big[  \cdot     \big]     }                           \text{, }  \\  \tag{$\mathrm{SMP}$}  
    \end{align*}}

\bigskip

\noindent which respectively correspond to the Fortuin-Kestelyn-Ginibre (FKG) lattice condition and the Spatial Markov Property (SMP). Introduce,

 {\small \begin{align*}
{\tiny \mathcal{H} \big( i , j , \tau(i ) , \tau(j) , \tau^{\prime}(i) , \tau^{\prime}(j) , J , U \big) \equiv \mathcal{H} \equiv  \underset{i \sim j}{\sum} } \big\{  {\tiny   J \big(      \tau \big(i \big) \tau \big(j \big) + \tau^{\prime} \big( i \big) \tau^{\prime} \big(j \big) \big) \text{ } + U \big(  \tau \big(i \big) \tau \big(j \big) }  \\ \times   {\tiny \tau^{\prime} \big( i \big) }    {\tiny \tau^{\prime} \big(j \big)      \big)  }  \big\}           \text{, }  
\end{align*} }

\noindent as the Ashkin-Teller Hamiltonian $\mathcal{H}$, consisting of one four-point interaction term multiplied by one Ising model coupling constant ${\tiny U}$, and two two-point interaction terms multiplied by the other Ising model coupling constant ${\tiny J}$. Additionally, given real coupling constants ${\tiny J< U}$ of two coupled Ising models, and,

{\small \begin{align*}
  {\tiny  \big( \tau , \tau^{\prime} \big) \text{ } \in \text{ }  \big\{ - 1 , 1 \big\}^{V(\Lambda)} \times \big\{ -1 , 1 \big\}^{V(\Lambda)}\text{. }  } 
\end{align*} }

\noindent Next, also introduce the probability measure for the Ashkin-Teller model, informally mentioned in the Introduction from the previous section. While the 6-vertex model possesses several closed form representations for correlation functions in higher dimensions, as identified by the author in the below result, counterparts of such objects and properties of the Ashkin-Teller model remain of interest to formulate.

\bigskip 

\noindent \textbf{Lemma} (\textit{contour integral representation for the restriction of the 20-vertex partition function to the Side sublattice of the triangular lattice}, [31]). The Side partition function of the 20-vertex model,

\begin{align*}
 {\tiny Z^{\mathrm{20V}}_n \bigg|_{\mathrm{Side}} \equiv Z^{\mathrm{Side},\mathrm{20V}} } \equiv {\tiny Z^{\mathrm{Side}} \big( r^{\prime}_1 , \cdots , r^{\prime}_{s^{\prime}} , r^{\prime\prime}_1 , \cdots , r^{\prime\prime}_{s^{\prime\prime}} \big)  } \equiv   Z^{\mathrm{Side}}_{r^{\prime}_1 , \cdots , r^{\prime}_{s^{\prime}} , r^{\prime\prime}_1 , \cdots , r^{\prime\prime}_{s^{\prime\prime}}}        \text{,}
\end{align*}

\noindent has the following contour integral representation,

{\small \begin{align*}
    Z^{\mathrm{Side}}_{r^{\prime}_1 , \cdots , r^{\prime}_{s^{\prime}} , r^{\prime\prime}_1 , \cdots , r^{\prime\prime}_{s^{\prime\prime}}}  =  \bigg\{  {\tiny         c^{s^{\prime}+s^{\prime\prime}} a^{( s^{\prime} + s^{\prime\prime} )  (2N-2)} }          \bigg[ {\tiny \underset{1 \leq j \leq s^{\prime}}{\prod}   t^{r^{\prime}_j}         }     \bigg] \bigg[ {\tiny \underset{1 \leq k \leq s^{\prime\prime}}{\prod}      \big( t^{\prime}\big)^{r^{\prime\prime}_k} }      \bigg]   \bigg\} \cdot  \bigg\{ \underset{\mathscr{S}^{\prime}_1}{\oint}  \times   \cdots \times     \underset{\mathscr{S}^{\prime}_{s^{\prime}+s^{\prime\prime}}}{\oint}       \\ \times      \bigg\{   \bigg[ {\tiny\underset{1\leq j \leq s^{\prime}}{\prod}     \frac{w^{r^{\prime}_j-1}}{\big( w_j - 1 \big)^s}               }  \bigg] 
   \bigg[ {\tiny \underset{1\leq k \leq s^{\prime\prime}}{\prod}               \frac{\big( w^{\prime}\big)^{r^{\prime\prime}_k-1}}{\big( w^{\prime\prime}_k - 1 \big)^{s^{\prime\prime}}}  }    \bigg]             \bigg[ {\tiny \underset{1 \leq j < k \leq s^{\prime}}{\prod}     \big[ \big( w_j - w_k \big) \big( t^2 w_j w_k}  \\ {\tiny - 2 \Delta t w_j +1 \big)  \big]       }         \bigg]   \bigg[ {\tiny \underset{1 \leq j^{\prime} < k^{\prime} \leq s^{\prime\prime}}{\prod}         \big[ \big( w^{\prime}_j - w^{\prime}_k \big)  \big( t^2 w^{\prime}_j w^{\prime}_k - 2 \Delta t w^{\prime}_j   +1 \big)  \big]        }      \bigg] \bigg\}  {\tiny \frac{d^{s^{\prime}} w}{\big( 2 \pi i \big)^s} } \\ \times   {\tiny \frac{d^{s^{\prime\prime}} w^{\prime} }{\big( 2 \pi i \big)^{s^{\prime}}} }  \bigg\}  \text{, }
\end{align*}}

\noindent for the collection of contours,

\begin{align*}
        \mathscr{S}_{s^{\prime}+s^{\prime\prime}} \equiv  \big\{ \text{surface } \mathcal{S} \text{ containing the residue at } {\tiny \big(s^{\prime}+s^{\prime\prime} , s^{\prime}+s^{\prime\prime} \big) }  \big\}   \text{, } \end{align*}

        \noindent for the probability measure of the 20-vertex model, with,

{\small

\begin{align*}
   \textbf{P}^{20V,\xi^{\prime}}_{\textbf{T}} {\tiny \big[      \omega        \big]   \equiv } \textbf{P}^{20V,\xi^{\prime}} {\tiny \big[   \omega    \big]     =  \frac{w_{20V}\big(\omega \big)}{Z^{20V}_{\textbf{T}}} \equiv \frac{1}{Z^{20V}_{\textbf{T}}}  \times } 
{\tiny \left\{\!\begin{array}{ll@{}>{{}}l}
        w_0 \equiv   a_1 a_2 a_3  \\ 
\\
    w_1 \equiv   b_1 a_2 b_3  \\ \\    w_2    \equiv   b_1 a_2 c_3    \\ \\ 
   w_3 \equiv       a_1 b_2 b_3 + c_1 c_2 c_3 \\  \\     w_4 \equiv    c_1 a_2 a_3  \\    \\               w_5 \equiv   b_1 c_2 a_3  \\  \\  w_6 \equiv  b_1 b_2 a_3          , 
\end{array}\right. }   , \\ 
\end{align*}

}

        \noindent from the fact that, 

{\small \begin{align*}
 \textbf{P}^{20V}_{\textbf{T}} {\tiny\big[      \omega         \big]   \equiv } \textbf{P}^{20V} {\tiny\big[   \omega     \big]     =  \frac{w_{20V} \big(\omega \big)}{Z^{20V}_{\textbf{T}}} \equiv \frac{w \big(\omega \big)}{Z_{\textbf{T}}}  } \text{, }
\end{align*} }

\noindent for some vertex configuration ${\tiny \omega \in \Omega^{20V}}$ where ${\tiny \Omega^{20V}}$ denotes the sample space of the 20-vertex model, and weights similar to those introduced in the weight function for the probability measure of the 6-vertex model,

{\small \begin{align*}
 { \left\{\!\begin{array}{ll@{}>{{}}l}
        w_0 \equiv   a_1 a_2 a_3  \\ 
\\
    w_1 \equiv   b_1 a_2 b_3  \\ \\    w_2    \equiv   b_1 a_2 c_3    \\ \\ 
   w_3 \equiv       a_1 b_2 b_3 + c_1 c_2 c_3 \\  \\     w_4 \equiv    c_1 a_2 a_3  \\    \\               w_5 \equiv   b_1 c_2 a_3  \\  \\  w_6 \equiv  b_1 b_2 a_3          , 
\end{array}\right. }  
\end{align*} }

\noindent and the partition function,

{\small \begin{align*}
{\tiny Z_{\textbf{T}} \equiv \underset{\omega \in \Omega^{20V}}{\sum}  w \big( \omega \big) } \text{. }
\end{align*} }

\noindent Similar results also hold given top and bottom partitions of the triangular lattice.

\subsection{Objects from the Ashkin-Teller model} 

\noindent Introduce the probability of sampling some spin-representation configuration $\omega$ of the six-vertex model, where ${\tiny \omega \sim} \mathcal{P}^{\xi}_{\Lambda} {\tiny \big[ \cdot \big]}$, as,

{\small  \begin{align*}
{\tiny \mathcal{P}^{\xi}_{\Lambda} [ \omega ] \equiv \frac{\mathrm{exp} \big[  - \mathcal{H} \big] }{Z^{\mathrm{AT},\xi} \big( i , j , \tau {\tiny \big(i \big) }  , \tau {\tiny \big(j \big) }  , \tau^{\prime}{\tiny \big(i \big)}  , \tau^{\prime} {\tiny \big(j \big)}  ,  \Lambda         \big) }   \equiv \frac{\mathrm{exp} \big[  - \mathcal{H} \big] }{Z^{\mathrm{AT}} \big( \Lambda         \big) } }    \text{, }  
\end{align*} } 

\noindent the Ashkin-Teller probability measure, under boundary conditions ${\tiny \xi  \in \big\{ {\tiny ++ , -- , + / -   \big\} \equiv \big\{ ++, -- , \mathrm{Mixed} } \big\}}$, corresponding to the collection of possible boundary conditions,

{\small \[
\left\{\!\begin{array}{ll@{}>{{}}l} 
 ++ \equiv \textit{Boundary conditions for the Ashkin-Teller model in which all of the faces incident} \\ \textit{to the boundary are colored $+$}  , \\ \\ -- \equiv \textit{Boundary conditions for the Ashkin-Teller model in which all of the faces incident} \\ \textit{to the boundary are colored $-$}   ,  \\ \\ \textit{Mixed} \equiv \textit{Boundary conditions for the Ashkin-Teller model in which all of the faces incident} \\ \textit{to the boundary are colored $+$ and $-$}     , 
\end{array}\right.
\] }

% \begin{figure}
% \begin{center}
%\includegraphics[width=0.4\columnwidth]{IMG_4498.jpeg}
%\end{center}
%\caption{\textit{A depiction of the interior of a finite volume over the hexagonal lattice for which connected components are colored in green, orange, and red, which were previously analyzed by the author for obtaining RSW results for the dilute Potts model.}}
% \end{figure}

\noindent where ${\tiny Z^{\mathrm{AT}}}$ denotes the Ashkin-Teller partition function and configuration ${\tiny \cdot \in \Omega^{\mathrm{AT}}}$, where ${\tiny  \Omega^{\mathrm{AT}}}$ denotes the sample-space for the Ashkin-Teller sample space, that is given by the summation over all ${\tiny i \sim j}$ in finite volume,

{\small \begin{align*}
 {\tiny  Z^{\mathrm{AT},\xi} \big(  i , j , \tau {\tiny \big(i \big) }   , \tau {\tiny \big(j \big) }  , \tau^{\prime} {\tiny \big(i \big) }  , \tau^{\prime} {\tiny \big(j \big) }   , \Lambda     \big) \equiv  Z^{\mathrm{AT}} \big( \Lambda         \big) \equiv  \underset{i,j \in \Lambda}{\underset{i \sim j}{\sum}} }  \big\{     {\tiny J \big(      \tau {\tiny \big(i \big) }  \tau {\tiny \big(j \big) }  + \tau^{\prime} {\tiny \big( i \big) }  \tau^{\prime} {\tiny \big(j \big) }    \big)  + U \big(   \tau{\tiny \big(i \big) } }  \\ {\tiny \times  \tau \big(j \big)  \tau^{\prime} \big( i \big)   \tau^{\prime} \big(j \big)  \big)   }   \big\}       \text{. } \\ 
\end{align*} } 

\noindent From this dependency of the increasing functions only on the even or odd faces of the lattice, given by the respective distributions of spins from ${\tiny \sigma}$ and ${\tiny \sigma^{*}}$, respectively denoted with ${\tiny F^{\mathrm{odd}} \big(} \textbf{Z}^2  {\tiny \big) \subset F \big(}  \textbf{Z}^2  {\tiny\big)}$, and ${\tiny F^{\mathrm{even}} \big(} \textbf{Z}^2  {\tiny \big) \subset F\big(}  \textbf{Z}^2 {\tiny \big)}$, the properties, [22],

{\small \begin{align*}
  \forall \text{ increasing functions } f, g     \text{ }  \Rightarrow \text{ }  {\tiny \mathcal{P}^{\xi}_{\Lambda} \big[ f  g \big] \geq \mathcal{P}^{\xi}_{\Lambda} \big[ f \big] \text{ }   \mathcal{P}^{\xi}_{\Lambda} \big[ g \big] }    \text{, }           \tag{$\mathrm{Marginal \text{ } (FKG)}$} \\ \\ 
  \forall \text{ } \xi^{\prime} \geq \xi \Rightarrow       {\tiny \mathcal{P}^{\xi^{\prime}}_{\Lambda} \big[ f \big]      \geq \mathcal{P}^{\xi}_{\Lambda} \big[ f \big]       } \tag{$\mathrm{Marginal \text{ } (CBC)}$} \text{, }  \\ 
\end{align*} }

\noindent hold for ${\tiny\Lambda^{\prime} \subsetneq \Lambda}$. From the three properties above, next we introduce analogs of \textbf{Proposition} \textit{1.1} and of \textbf{Corollary} \textit{1.2}. Relatedly, for the Ashkin-Teller expectation $\mathcal{E}^{\xi}_{\Lambda} {\tiny \big[ \cdot \big]}$, the following properties hold,

{\small \begin{align*}
\mathcal{E}^{\xi}_{\Lambda} {\tiny \big[ f g \big] \text{ } \geq  }\mathcal{E}^{\xi}_{\Lambda} {\tiny \big[ f \big] }  \text{ } \mathcal{E}^{\xi}_{\Lambda} {\tiny \big[ g \big] }  , \tag{$\mathrm{Marginal \text{ }(FKG)}$}\\ \\ 
 \forall \xi^{\prime} \geq \xi \Rightarrow     \text{ }  \mathcal{E}^{\xi^{\prime}}_{\Lambda} {\tiny \big[ f \big] \geq } \mathcal{E}^{\xi}_{\Lambda} {\tiny \big[ f  \big]  } \text{ } \tag{$\mathrm{Marginal \text{ } (CBC)}$} \text{, }  \\ 
\end{align*} } 

\noindent for increasing functions ${\tiny f,g}$, each of which can be a function of a finite volume that entirely consist of ${\tiny +}$ faces, or of ${\tiny -}$ faces, as the boundary conditions for ${\tiny F^{\mathrm{even}}}$, or for ${\tiny F^{\mathrm{odd}}}$.

\subsection{Discrete holomorphicity from parafermionic observables of the Loop $O(n)$ model}

\noindent We describe how discrete holomorphic observables have been provided in work of the author, [32],  for the loop $O \big( n \big)$ models. Under the assumption that ${\tiny q \equiv 2}$ in the Random-Cluster model, the fermionic observable takes the form, [7],

{\small \begin{align*}
 {\tiny  F \big( e \big) \equiv } \phi^{a,b}_{p,G} \big[ {\tiny  \mathrm{exp} \big( {i} \big/ {2}  \cdot W_{\gamma} \big( e , e_b \big) \big) } \cdot  \textbf{1}_{e \in \gamma}  \big]  \text{, } 
\end{align*} } 

\noindent where the quantity ${\tiny W_{\gamma} \big( \cdot , \cdot \big)}$ in the exponential denotes the winding number of the path ${\tiny \gamma}$, namely the number of left and right turns of the exploration path, ie the total rotation of the path measured in radians between $e$ and $e_b$.

\bigskip

\noindent Observables of the form, and similar forms, above have many applications. In [6], it was shown that the correlation length diverges as ${\tiny p} \longrightarrow {\tiny p_c \big( q \big)}$ from above, which is given by the reciprocal of the infimum,

{\small \begin{align*}
{\tiny \xi \big( p \big)^{-1} \equiv  - } \underset{n > 0 }{\mathrm{inf}}   \bigg\{   {\tiny \frac{1}{n}} \cdot   {\tiny \mathrm{log} }  \text{ }        \phi^0_{\textbf{Z}^2,p,q} \big[ 0 \longleftrightarrow {\tiny \big( n , 0 \big) }  \big]       \bigg\}      \longrightarrow 0  \text{, } 
\end{align*} } 

\noindent and hence, for which,

{\small \begin{align*}
  {\tiny \xi \big( p \big) }   \longrightarrow  + \infty  \text{, }  
\end{align*} }

\noindent On the other hand, in the Ising model, an observable can be defined, which shares connections with massive, and massless, strong-holomorphicity (s-holomorphicity), [13], which is a function of the form,

{\small \begin{align*}
     {\tiny f \big( a, z \big) \equiv }  {\tiny \frac{1}{Z^{\chi}} } \cdot  \bigg\{ \underset{\gamma : a \longrightarrow z}{\sum} \big\{  \mathrm{exp} \big[   {\tiny - 2 \beta } \cdot \big|  \mathrm{edges} {\tiny \big( \gamma \big) }       \big| - {\tiny {i} \big/ {2} } \cdot  {\tiny W_{\gamma} \big( a , z \big)   }    \big] \big\}  \bigg\}   \text{, } 
\end{align*} }

\noindent over a discrete domain ${\tiny \Omega}$, the union of faces of $\textbf{Z}^2$, for the midpoints of edges ${\tiny a}$ and ${\tiny z}$. In addition to the observables ${\tiny F \big( e \big)}$ and ${\tiny f \big( a , z \big)}$ introduced above, it continues to remain of interest to determine properties of observables for other models [6].

\bigskip

\noindent 
\noindent For the $\mathrm{O}\big( n \big)$ model, the parafermionic observable was shown to take the form, for $\Omega \subsetneq \textbf{H} 
 $, [13],

{\small \begin{align*}
     {\tiny F^{\mathrm{loop}} \big( a , z , x ,\sigma \big) \equiv F^{\mathrm{loop}} \big( z \big)  \equiv \underset{\gamma \subset \Omega}{\underset{\gamma : a \longrightarrow z}{\sum}} } \big\{            {\tiny \mathrm{exp} \big( - i \sigma \cdot  W_{\gamma} \big( a , z \big) \big) x^{l \big( \gamma \big) } } \big\}  \text{, } 
\end{align*} }

\noindent where $\sigma$ denotes a real parameter appearing in the winding term of the path in the power of the exponential. Along a similar vein, for the ${\tiny Z_N}$ model the observable takes a similar form as that of the parafermionic observable for the Ashkin-Teller model, in which, as observables that have been expressed through expansion of basis functions defined in [7],

{\small \begin{align*}
 {\tiny \psi \big( r , \vec{r} \big) \equiv \psi \big( r \big)  } \equiv {\tiny \mathrm{exp} \big( - i \sigma_m \cdot  \theta \big( r , \vec{r} \big) \big) s_m \big( r \big) \mu_m \big( r \big)  }  \text{, } 
\end{align*} }

\noindent where in the definition of the observable above, ${\tiny \mu_m \big( r \big)}$ denotes a disorder variable, and ${\tiny m \in }\big\{ {\tiny 1 , \cdots , N-1 } \big\}$, and ${\tiny s_m \big( r \big)}$ denotes a function of the spin of the observable.

\bigskip

\noindent high-temperature expansion (HTE) of the loop probability measure above, which takes the form, 

{\small \begin{align*}
\textbf{P}^{\mathrm{loop}, \xi}_{\Lambda_{\textbf{H}}} {\tiny \big[ \sigma \big] } \overset{(\mathrm{HTE})}{\sim }         {\tiny \frac{n^{k \big( \sigma \big)} x^{e \big(\sigma \big)} \mathrm{exp} \big(    h r \big( \sigma \big)  + h^{\prime}    r^{\prime} \big( \sigma \big)     \big) }{Z^{\mathrm{loop},\xi}_{\Lambda_{\textbf{H}}}\big( \sigma \big)  } }          
\underset{ \big\{ n \equiv 1 , h^{\prime} \equiv 0 \big\} }{\overset{ \big\{ \beta \equiv \frac{1}{2} | \mathrm{log}  x | \big\} }{\longleftrightarrow}} \textbf{P}^{\mathrm{Ising} , \chi}_{\Lambda_{\textbf{Z}^2}} {\tiny \big[ \sigma^{\mathrm{Ising}} \big] } \equiv \mathrm{O} \big( 1 \big) \text{ } \mathrm{measure} \text{, } 
\end{align*} }

\noindent where,

{\small

\begin{align*}
\mathrm{O} \big( 1 \big) \text{ } \mathrm{measure} \equiv \bigg\{ {\tiny \frac{x^{e \big(\sigma \big)} n^{l \big(\sigma \big)}}{Z_{\Lambda, x,n}^{\xi}}} \bigg\} \bigg|_{ \{ {\tiny n = 1}  \} }     = {\tiny \frac{x^{e \big(\sigma \big)} }{Z_{\Lambda, x,n}^{\xi}}   } . 
\end{align*}

}

\noindent The second critical point, along a line of critical points, for the Ashkin-Teller model takes the form, [5],

{\small \begin{align*}
  {\tiny J \equiv U \equiv  {1} \big/ {4} \cdot  \mathrm{log} \big( 3 \big) } \text{, } 
\end{align*} } 

\noindent from the fact that the Ashkin-Teller and Ising models belong to the same universality class, where ${\tiny J}$ denotes one of the coupling constants appearing in the Ashkin-Teller Hamiltonian. Below, we demonstrate how aspects of the phase transition, in particular near critical and at critical behaviors, that have been previously examined by the author from parafermionic observables of the Loop $O ( n)$ model (similar to the observables formulated in [23]), are useful to recall.

\bigskip

\noindent \textbf{Definition} \textit{6} (\textit{massive and massless s-holomorphicity}, a generalization of the conditions provided for discretely holomorphic observables from [23] provided by the author in [32]). Fix $J,U \in \textbf{R}$. Over the square grid $\Omega$, the Ashkin-Teller observable ${\tiny \psi \big( r \big)}$, for couplings ${\tiny J,U < {1} \big/ {4} \cdot  \mathrm{log} \big( 3 \big)}$, the massive s-holomorphicity conditions include,

{\small \begin{align*}
   {\tiny \psi \big( N \big) + \nu^{-1} \lambda \cdot  \bar{\psi \big( N \big) } = \nu^{-1} \cdot  \psi \big( E \big) + \lambda \cdot \bar{\psi \big( E \big) } } \text{, } \\ {\tiny \psi \big( N \big) + \nu \lambda^{-1} \cdot  \bar{\psi \big( N \big)} = \nu \cdot  \psi \big( W \big) + \lambda^{-1} \cdot \bar{\psi \big( W \big)} } \text{, } \\ {\tiny \psi \big( S \big) + \nu \lambda^3 \cdot  \bar{\psi \big( S \big) } = \nu \cdot \psi \big( E \big) + \lambda^3 \cdot  \bar{\psi \big( E \big)} } \text{, } \\ {\tiny \psi \big( S \big) + \nu^{-1} \lambda^{-3} \cdot \bar{\psi \big( S \big)} = \nu^{-1} \cdot  \psi \big( W \big) + \lambda^{-3} \cdot  \bar{\psi \big( W \big) } } \text{, }  
\end{align*} }

\noindent for parameters $\lambda$ and $\nu$, and any face of $\Omega$ with edges E,N,W,S. Similarly, for couplings ${\tiny J \equiv U \equiv {1} \big/ {4} \cdot  \mathrm{log} \big( 3 \big) }$, the masless s-holomorphicty conditions include, 

{\small \begin{align*}
   {\tiny \psi \big( N \big) + \nu^{-1} \cdot  \lambda \bar{\psi \big( N \big) } = \nu^{-1} \cdot  \psi \big( E \big) + \lambda \cdot  \bar{\psi \big( E \big) } } \text{, } \\ {\tiny \psi \big( N \big) + \nu \lambda^{-1} \cdot  \bar{\psi \big( N \big)} = \nu \cdot  \psi \big( W \big) + \lambda^{-1} \cdot \bar{\psi \big( W \big)} } \text{, } \\ {\tiny \psi \big( S \big) + \nu \lambda^3 \cdot  \bar{\psi \big( S \big) } = \nu \cdot  \psi \big( E \big) + \lambda^3 \cdot  \bar{\psi \big( E \big)} } \text{, } \\ {\tiny \psi \big( S \big) + \nu^{-1} \lambda^{-3} \cdot  \bar{\psi \big( S \big)} = \nu^{-1} \cdot \psi \big( W \big) + \lambda^{-3} \cdot  \bar{\psi \big( W \big) } } \text{, }  
\end{align*} }  

\noindent for the parameter ${\tiny \lambda}$ taken to be strictly positive, and any face of ${\tiny \Omega}$ with edges E,N,W,S.

\bigskip

\noindent The massive and massless s-holomorphicity conditions provided above are shown to hold with the following two loop parafermionic observables, [32],

{\small \begin{align*}
     f^{\mathrm{loop},\uparrow}_a {\tiny \big( z \big)    = \frac{1}{\mathscr{C} \big( \mathscr{Z}^{\mathrm{
 loop},\xi}_{\Lambda} \big) \mathscr{Z}^{\mathrm{low-temp 
 \text{ } loop},\xi}_{\Lambda}} }    \cdot    \bigg\{   {\tiny \underset{\gamma \in \mathcal{C}^{\mathrm{loop},\uparrow}_a ( z )}{\underset{\gamma \subset \Omega}{\underset{\gamma : a \longrightarrow z}{\sum}}} \mathrm{exp} \big( - i \sigma W_{\gamma} \big( a , z \big) \big) x^{l \big( \gamma \big) }   }  \bigg\}   \text{, } \\ \\                  f^{\mathrm{loop},\downarrow }_a  {\tiny \big( z \big)   = \frac{1}{\mathscr{C} \big( \mathscr{Z}^{\mathrm{ 
 loop},\xi}_{\Lambda} \big) 
 \mathscr{Z}^{\mathrm{low-temp\text{ }  
 loop},\xi}_{\Lambda}}     } \cdot   \bigg\{    {\tiny \underset{\gamma \in \mathcal{C}^{\mathrm{loop},\downarrow}_a ( z )}{\underset{\gamma \subset \Omega}{\underset{\gamma : a \longrightarrow z}{\sum}}} \mathrm{exp} \big( - i \sigma W_{\gamma} \big( a , z \big) \big) x^{l \big( \gamma \big) } }  \bigg\}          \text{, }
\end{align*}} 

\noindent for,

\begin{itemize}
    \item[$\bullet$] (1): A horizontal edge ${\tiny a \in} \mathscr{I}^{**} \times \mathscr{J}$,

\bigskip

     \item[$\bullet$] (2): a rectangle $\mathscr{I}^{**} \times \mathscr{J}$,

\bigskip

      \item[$\bullet$] (3): the dual lattice $\big( \textbf{H} \big)^{*} = \textbf{T}$,

\bigskip 

       \item[$\bullet$] (4): a subset ${\tiny \big[ \mathscr{I}^{**} \times \mathscr{J}^{**} \big] \subsetneq}  \textbf{T}$,

\bigskip

        \item[$\bullet$] (5): a set ${\tiny \mathcal{C}^{\mathrm{loop},\uparrow}_a \big( z \big)}$, consisting of paths such that for any face of the dual lattice excluding points ${\tiny a + {i} \big/ {2}}$, the parity, ie the number of edges of the path, adjacent to the face is even,

\bigskip

         \item[$\bullet$] (6): a set ${\tiny \mathcal{C}^{\mathrm{loop},\downarrow}_a \big( z \big)}$, consisting of paths such that for any face of the dual lattice excluding points ${\tiny a + {i} \big/ {2}}$, the parity, ie the number of edges of the path, adjacent to the face is odd,

\bigskip

          \item[$\bullet$] (7): a strictly positive constant ${\tiny \mathscr{C} \big( \mathscr{Z}^{\mathrm{ 
 loop},\xi}_{\Lambda} \big) 
 \mathscr{Z}^{\mathrm{low-temp\text{ }  
 loop},\xi}_{\Lambda} \propto \mathscr{Z}^{\mathrm{loop}, \xi}_{\Lambda}}$.
\end{itemize}

\subsection{Grimmett's monotone coupling and the the derivative of increasing events in the planar Random-Cluster model from the Duminil-Copin, Manolescu approach}

\noindent We reiterate several components previously provided in [11] pertaining to the planar Random-Cluster model and the corresponding set of scaling relations.

\bigskip

\noindent \textbf{Definition} \textit{7} (\textit{correlation length for the planar Random-Cluster model}, [13]). Fix ${\tiny 1 \leq q \leq 4}$ and ${\tiny p \in \big( 0 ,1 \big)}$. Introduce,

{\small
\begin{align*}
 {\tiny L_{\mathrm{RC}} \big( p \big) \equiv  L \big( p \big) =      {\mathrm{inf}}  }    \big\{    {\tiny p } :  \phi   \big[ \textit{Horizontal crossing across the scale ${\tiny R > 0}$}  \big] {\tiny \not\in   \big[ \delta , 1 - \delta \big]    }   \big\}            {\tiny \in \big[ 1 , + \infty \big]}   , 
\end{align*} }

\noindent corresponding to the correlation length.

\bigskip

\noindent \textbf{Definition} \textit{8} (\textit{characteristic length for the planar Random-Cluster model}, [13]). Fix ${\tiny 1 \leq q \leq 4}$ and ${\tiny p \in \big( 0 ,1 \big)}$. Introduce,

{\small \begin{align*}
{\tiny \xi_{\mathrm{RC}} \big( p \big)^{-1} \equiv  - } \underset{n > 0 }{\mathrm{inf}}   \bigg\{ {\tiny \frac{1}{n}} \cdot   {\tiny \mathrm{log} }  \text{ }         \phi^0_{\textbf{Z}^2,p,q} \big[ 0 \longleftrightarrow {\tiny \big( n , 0 \big) }  \big]         \bigg\}        \text{, } 
\end{align*} }

\noindent corresponding to the characteristic length.

\bigskip

\noindent \textbf{Definition} \textit{9} (\textit{boxes, ordinary quads and $\eta$-regular, quads}, [13]). Introduce the box of side length ${\tiny R > 0}$ about the origin of ${\tiny 0 \in V} {\tiny \big(} \textbf{Z}^2 {\tiny \big)}$ with ${\tiny \Lambda_R \equiv \big[ - R , R \big]^2}$. Also, introduce the ordinary and ${\tiny \eta}$-regular quads with,

{\small

\begin{align*}
   \mathcal{Q}_{\mathrm{RC}, \textbf{Z}^2} \equiv \mathcal{Q}_{\mathrm{RC}} = \underset{\textit{quad} \text{ }  \cap F ( \textbf{Z}^2  ) \neq \emptyset }{\bigcup }  \big\{   \textit{quad}   :   \textit{distance between each neighboring point on the} \\ \textit{boundary of quad equals 1}     \big\}  ,  
\end{align*}

}

\noindent and with,

{\small

\begin{align*}
  \big( \eta -  \mathcal{Q}_{\mathrm{RC}, \textbf{Z}^2} \big) \equiv \big( \eta - \mathcal{Q}_{\mathrm{RC}} \big)  =\underset{\textit{quad} \text{ }  \cap F ( \textbf{Z}^2  ) \neq \emptyset }{\bigcup }  \big\{   \textit{quad}   :   \textit{distance between each neighboring po-} \\ \textit{int on the boundary of quad equals $\eta$}      \big\}      ,  
\end{align*}

} 

\noindent respectively.

\bigskip

\noindent \textbf{Theorem} (\textbf{Theorem} \textit{1.3}, [13]: \textit{the correlation and characteristic lengths for the planar Random-Cluster model are equivalent}). Fix ${\tiny 1 \leq q \leq 4}$. For ${\tiny p \in \big( 0 , 1 \big)}$,

\begin{align*}
  {\tiny L \big( p \big)   \asymp    \xi \big( p \big) }  ,
\end{align*}

\noindent where the notation "$\asymp$" in '${\tiny L \big( p \big)   \asymp    \xi \big( p \big)}$' means that the ratio ${\tiny L \big( p \big) /  \xi \big( p \big)}$ is bounded by a constant (ie, 'bounded ratio').

\bigskip

\noindent \textbf{Definition} \textit{10} (\textit{the derivative of increasing events for the planar Random-Cluster model from the covariance structure}, [13]). Introduce,

{\small

\begin{align*}
    {\tiny \frac{\mathrm{d}}{\mathrm{d}p} \phi_p } \big[ {\tiny \mathscr{C} \big( \mathscr{D} \big)}  \big]  =      {\tiny \frac{1}{{\tiny p \big( 1 - p \big)} } \cdot  \underset{e \in E}{\sum} \mathrm{Cov}_p \big( \omega_e , \mathscr{C} \big( \mathscr{D} \big) \big) }        ,
\end{align*}

}

\noindent corresponding to the derivative of increasing events, ie of crossing probabilities across the quad ${\tiny \mathscr{D}}$, in the planar Random-Cluster model with respect to ${\tiny p}$ and ${\tiny \mathrm{Cov}_p \big( \cdot , \cdot \big)}$ denotes the covariance of the planar Random-Cluster model with respect to ${\tiny \phi_p \big[ \cdot \big]} $.

\bigskip

\noindent \textbf{Definition} \textit{11} (\textit{the mixing rate}, [13]). For ${\tiny 1 < q \leq 4}$, ${\tiny q \leq r < R}$, ${\tiny p \in \big( 0 ,1 \big)}$ and an edge ${\tiny e}$ that is incident to the origin, denote,

{\small

\begin{align*}
      {\tiny  \Delta_p \big( R \big) \equiv         \phi^1_{\Lambda_R,p} \big[ \omega_e  \big] - \phi^0_{\Lambda_R,p} \big[ \omega_e  \big]  , }\end{align*}

        \begin{align*} {\tiny \Delta_p \big( r,  R \big) \equiv   \phi^1_{\Lambda_R,p} \big[ \mathscr{C} \big( \Lambda_r \big)  \big] - \phi^0_{\Lambda_R,p} \big[ \mathscr{C} \big( \Lambda_r \big)  \big]        , } \\ 
\end{align*}    

}

\noindent corresponding to the mixing rates of ${\tiny \omega_e}$ and of ${\tiny \mathscr{C} \big( \Lambda_r \big)}$, respectively.

\bigskip

\noindent \textbf{Corollary} (\textbf{Corollary} \textit{1.7}, [13]: \textit{up to constants estimates for the derivative of an increasing event supported over the square lattice}). Fix ${\tiny 1 <q \leq 4}$ and ${\tiny \eta >0}$. At scale ${\tiny R \leq L \big( p \big)}$, for every ${\tiny p \in \big( 0 , 1 \big)}$ and ${\tiny \eta}$-regular quad,

{\small

\begin{align*}
     {\tiny   \frac{\mathrm{d}}{\mathrm{d}p} \phi_p } \big[ {\tiny \mathscr{C} \big( \mathscr{D}}  \big)  \big]     {\tiny \asymp       R^2 \Delta_p \big( R \big) + \underset{R \leq l \leq L ( p ) }{\sum} l \Delta_p \big( l \big) \Delta_p \big( R , l \big)    }        ,
\end{align*}

}

\noindent where,

{\small

\begin{align*}
     {\tiny \frac{\mathrm{d}}{\mathrm{d}p} \phi_p } \big[ {\tiny \mathscr{C} \big( \mathscr{D} \big)}   \big] { \bigg/ } \bigg\{ {\tiny  \big( R^2 \Delta_p \big( R \big) + \underset{R \leq l \leq L ( p ) }{\sum} l \Delta_p \big( l \big) \Delta_p \big( R , l \big) \big)     } \bigg\}      ,  
\end{align*}

}

\noindent is bounded by a constant depending on $\eta$.

\bigskip

\noindent \textbf{Definition} \textit{12} (\textbf{Definition} \textit{2.4}, [13]: \textit{decision trees and their stopping times}). Define a decision tree $\textbf{T}$ with the pair ${\tiny \big( e_1 , \big( \psi_t \big)_{2 \leq t \leq n} \big)}$ where ${\tiny e_1 \in E}$ and for each ${\tiny 2 \leq t \leq n}$ the function ${\tiny \psi_t}$ takes a pair ${\tiny \big( e_{[t-1]} , U_{[t-1]}\big)} \equiv \big( {\tiny \big( e_1 , \cdots , e_{t-1} \big) , \big( U_1 , \cdots , U_{t-1} \big)} \big)$ as an input and returns the element ${\tiny e_t \in E \backslash \big\{ e_1 , \cdots , e_{t-1} \big\}}$. Besides the construction of the decision tree define its stopping time as the random variable $\tau$ which takes values in $\big\{ {\tiny 1 , \cdots , n , + \infty } \big\}$ which is taken such that $\big\{ {\tiny \tau \leq t}  \big\}$ is measurable in terms of ${\tiny \big( e_{[t]}, U_{[t]} \big)} \equiv \big( {\tiny \big( e_1 , \cdots , e_t \big) , \big( U_1 , \cdots , U_t \big)} \big)$.

\bigskip

\noindent \textbf{Definition} \textit{13} (\textbf{Definition} \textit{3.1}, [13]: \textit{inner and outer constructions of the flower domain}). An \textit{inner} domain, ie an inner flower domain, on ${\tiny \Lambda_R}$ is a simply connected finite domain ${\tiny \mathscr{F}}$ containing ${\tiny \Lambda_R}$, whose boundary is formed by a sequence of arcs ${\tiny \big( a_j a_{j+1} \big)_{j=1, \cdots , 2k}}$ (under the convention that ${\tiny a_{2k+1}=a_1}$) and each ${\tiny a_j}$ is on ${\tiny \partial \Lambda_R}$. An \textit{outer} domain, ie an outer flower domain, on ${\tiny \Lambda_R}$ is a simply connected finite domain with ${\tiny \Lambda^c_R \subset \mathscr{F}}$ and whose boundary is formed by a sequence of primal arcs ${\tiny \big( a_j a_{j+1} \big)_{j=1,\cdots,2k}}$ (under the convention that ${\tiny a_{2k+1}=a_1}$) and each ${\tiny a_j}$ is on ${\tiny \partial \Lambda_R} $.

\bigskip

\noindent \textbf{Definition} \textit{14} (\textbf{Definition} \textit{3.1}, [13]: \textit{petals of the inner and outer flower domains, $\eta$ separatedness and boundary conditions}). The petals of an inner domain are said to be primal (resp. dual) depending upon whether $j$ is even (resp. odd). In either case we identify $\mathscr{F}$ with the graph formed by the edges that are strictly contained within $\Lambda_R$, as well as the edges contained on the dual petals. From each such $\mathscr{F}$ we say that the petals of the domain are $\eta$-separated if the distance between distinct $a_i$ and $a_j$ is strictly larger than $\eta R$. Lastly, we denote the boundary conditions over each such $\mathscr{F}$ as the partition of vertices along the primal (resp. dual) petals that are either all left wired (resp. open) with probability $p$ (resp. $1-p$). Each such boundary condition along edges of dual (resp. primal) petals are not wired to any edges of the primal (resp. dual) petals.

\bigskip

\noindent \textbf{Definition} \textit{15} (\textbf{Definition} \textit{3.3}, [13]: \textit{double petal flower domains from single petal flower domains}). Fix $1 \leq r \leq R$. A domain that is said to be a \textit{double} petal flower domain between $\Lambda_r$ and $\Lambda_R$ consists of the following components:

{\small \begin{itemize}
    \item[$\bullet$] \textit{Outer part}. The outer part of the double petal flower domain, $\mathscr{F}_{\mathrm{out}}$, explored from $\Lambda_{(rR)^{{\tiny {1} \big/ {2}}}}$ to $\Lambda_R$ exists, is ${\tiny 1 \big/ {2}}$-well-separated and has four petals $\mathscr{P}^{\mathrm{out}}_1, \cdots, \mathscr{P}^{\mathrm{out}}_4$. 

\bigskip

        \item[$\bullet$] \textit{Inner part}. The inner part of the double petal flower domain, $\mathscr{F}_{\mathrm{in}}$, explored from $\Lambda_{(rR)^{{\tiny {1} \big/ {2}}}}$ to $\Lambda_r$ exists, is ${\tiny {1} \big/ {2}}$-well-separated and has four petals $\mathscr{P}^{\mathrm{in}}_1, \cdots, \mathscr{P}^{\mathrm{in}}_4$. 

\bigskip

          \item[$\bullet$] \textit{Connectivity between primal petals}. The first petal of the inner flower domain, $\mathscr{P}^{\mathrm{in}}_1$ is connected to the first petal of the outer flower domain, $\mathscr{P}^{\mathrm{out}}_1$ and the third petal of the inner flower domain, $\mathscr{P}^{\mathrm{in}}_3$ is connected to the third petal of the outer flower domain, $\mathscr{P}^{\mathrm{out}}_3$ in $\omega \cap \mathscr{F}^{\mathrm{c}}_{\mathrm{in}} \cap \mathscr{F}^{\mathrm{c}}_{\mathrm{out}}$. 

\bigskip

        \item[$\bullet$] \textit{Connectivity between dual petals}. The second petal of the inner flower domain, $\mathscr{P}^{\mathrm{in}}_2$ is connected to the first petal of the outer flower domain, $\mathscr{P}^{\mathrm{out}}_2$ and the fourth petal of the inner flower domain, $\mathscr{P}^{\mathrm{in}}_4$ is connected to the third petal of the outer flower domain, $\mathscr{P}^{\mathrm{out}}_4$ in $\omega^{*} \cap \mathscr{F}^{\mathrm{c}}_{\mathrm{in}} \cap \mathscr{F}^{\mathrm{c}}_{\mathrm{out}}$.

\end{itemize} } 

\bigskip

\noindent \textbf{Proposition} (\textbf{Proposition} \textit{5.1}, [13]: \textit{up to constants upper and lower bounds for the derivative of an increasing event for the planar Random-Cluster model, as well as for the natural logarithm of the derivative}). Fix a separatedness parameter $\eta >0$ and ${\tiny \sigma \in \big\{ 0 , 1 \big\}^k}$. Denote the annulus crossing event ${\tiny A_{\sigma} \big( r, R \big)}$ as the crossing between alternating arms with pattern ${\tiny \sigma}$ between ${\tiny \Lambda_r}$ and ${\tiny \Lambda_R}$, in addition to ${\tiny \mathscr{C} \big( \mathscr{D} \big)}$ as the crossing event across the quad $\mathscr{D}$. Furthermore, for ${\tiny p \in \big( 0 , 1 \big)}$ and every ${\tiny \eta}$-regular quad ${\tiny \big( \mathscr{D} , a , b , c , d \big)}$ (ie, the quad $\mathscr{D}$ along with the four demarcated points ${\tiny a,b,c,d}$ along its boundary) at scale ${\tiny R \leq  L \big( p \big)}$,

{\small

\begin{align*}
   {\tiny R^2 \Delta_p \big( R \big)   + \underset{R \leq l \leq L ( p ) }{\sum} l \Delta_p \big( R , l \big) }    \preccurlyeq      {\tiny    \frac{\mathrm{d}}{\mathrm{d}  p} } \phi_p \big[ {\tiny \mathscr{C} \big( \mathscr{D} \big)      }   \big]          \preccurlyeq      {\tiny  \underset{1 \leq l \leq R}{\sum} l \Delta_p \big( l \big)                   + \underset{R \leq l \leq L ( p ) }{\sum} l \Delta_p \big( R , l \big)     }               ,   \end{align*}

    \begin{align*}     {\tiny  R^2 \Delta_p \big( R \big)   + \underset{R \leq l \leq L ( p ) }{\sum} l \Delta_p \big( R , l \big)  }  \preccurlyeq         {\tiny \frac{\mathrm{d}}{\mathrm{d}  p} \mathrm{log} }  \phi_p \big[  {\tiny A_{\sigma} \big( r , R \big)    }    \big]          \preccurlyeq       {\tiny \underset{1 \leq l \leq R}{\sum} l \Delta_p \big( l \big)                   + \underset{R \leq l \leq L ( p ) }{\sum} l \Delta_p \big( R , l \big)        }            , 
\end{align*}

}

\noindent where each of the constants appearing in "$ \preccurlyeq  $" from the derivative ${\tiny \frac{\mathrm{d}}{\mathrm{d}q} \phi_p}  \big[ {\tiny \mathscr{C} \big( \mathscr{D} \big)  } \big]$ depends on ${\tiny \eta}$ and each of the constants appearing in "$ \preccurlyeq  $" from the derivative ${\tiny \frac{\mathrm{d}}{\mathrm{d}q} \mathrm{log}  \phi_p}  \big[ {\tiny \mathscr{C} \big( \mathscr{D} \big)  } \big]$ depends on $\sigma$.

\subsection{A collection of results on crossing probabilities and RSW}

\noindent We state several previous results corresponding to estimates on crossing probabilities for the Ashkin-Teller model. Such estimates are related to crossing probabilities of the 6-vertex model over the strip, from rational slopes of the height function given by the condition,

{\small \[
\left\{\!\begin{array}{ll@{}>{{}}l} \forall F \in F \big( \Lambda \big) \text{ } \mathrm{boundary \text{ } conditions\text{ }} \xi^{\mathrm{Sloped}} \text{ } \mathrm{sloped\text{ } if}  & \xi^{\mathrm{Sloped}} \in  \textbf{Q}  \cap \big( {\tiny \big( -1 , 1 \big) \times \big( - 1 , 1 \big) } \big) \Longleftrightarrow   \\
  &  \big\{ \textbf{P}^{\xi^{\mathrm{Sloped}}}_{F ( \Lambda )}  \big[ \mathrm{all \text{ }vertices\text{ } are \text{ } of \text{ } the \text{ } same} \\  & \mathrm{ \text{ } type} \big]\equiv 0  \big\}   \text{, } \\  \\ 
     \forall F \in F \big( \Lambda \big) \text{ } \mathrm{boundary \text{ } conditions\text{ }} \xi^{\mathrm{Sloped}} \text{ } \mathrm{sloped\text{ } if}  &   \xi^{\mathrm{Sloped}} \in \textbf{Q} \cap \big( {\tiny \big[ -1 , 1 \big] \times \big[ - 1 , 1 \big] }  \big) \Longleftrightarrow     \text{ }  \\     & \big\{  \textbf{P}^{\xi^{\mathrm{Sloped}}}_{F ( \Lambda )} \big[ \mathrm{all \text{ }vertices\text{ } are \text{ } of \text{ } the \text{ } same} \\ & \mathrm{\text{ } type} \big] \equiv 1  \big\}  . 
\end{array}\right.
\] }

\bigskip

\noindent \textbf{Definition} \textit{16} (\textbf{Definition} \textit{19}, [33]: \textit{crossing probability estimates for the Ashkin-Teller model marginally dependent upon all even, or odd, faces}). Define, for ${\tiny \mathscr{F}_i,\mathscr{F}_j \in F^{\mathrm{even}}\big(} \textbf{Z}^2 {\tiny \big)}$,

{\small \begin{align*}
 E^{\mathrm{even}}_{\mathrm{AT}} \equiv   E_{\mathrm{AT}} \equiv E \equiv  \big\{     \mathscr{F}_i      \underset{F^{\mathrm{even}}}{ \overset{+ \backslash -}{\longleftrightarrow}}    \mathscr{F}_j   \big\}  \equiv    \big\{       \mathscr{F}_i      { \overset{+ \backslash -}{\longleftrightarrow}}    \mathscr{F}_j    \big\}    \text{, }  
 \end{align*} } 

\noindent as the crossing event across even faces, for some $i \neq j$, in the strip. Instead, for ${\tiny \mathscr{F}_i , \mathscr{F}_j \in F^{\mathrm{odd}} \big(}  \textbf{Z}^2  {\tiny\big)}$, namely if the connectivity event is taken over odd faces, the crossing event takes the form,

{\small \begin{align*}
 E^{\mathrm{odd}}_{\mathrm{AT}} \equiv   E_{\mathrm{AT}} \equiv E \equiv  \big\{      \mathscr{F}_i      \underset{F^{\mathrm{odd}}}{ \overset{+ \backslash -}{\longleftrightarrow}}    \mathscr{F}_j  \big\}   \equiv    \big\{   \mathscr{F}_i      { \overset{+ \backslash -}{\longleftrightarrow}}    \mathscr{F}_j   \big\}      \text{ . }  
 \end{align*} }

\noindent \textbf{Definition} \textit{17} (\textbf{Definition} \textit{17}, [33]: \textit{Ashkin-Teller outer diameter of freezing clusters}). Introduce,

{\small \begin{align*}
   \mathcal{D}^O_{\mathrm{AT}} \equiv  \mathcal{D}^O {\tiny \big( D-L, O \big) }   \equiv \mathcal{D}^O \equiv    \underset{\mathscr{F}}{\mathrm{max}}  \text{ }   \bigg\{ {\tiny \forall \mathscr{F}\text{ }  \exists\text{ }    \{ \mathscr{F}_k  \}_{1 \leq k \leq D^{\prime\prime}}     \neq \mathscr{F}           }   : \mathcal{P}^{+}_{\Lambda}  \big[             {\tiny      \mathscr{F}                 \overset{ + \backslash -}{\underset{ \mathscr{F}\mathscr{C}\cap F^{\mathrm{even}}  }{\longleftrightarrow}}   \mathscr{F}_{D^{\prime\prime}}   }   \big] \\ > 0      \bigg\} \text{, }  
\end{align*} } 

\noindent for the outer diameter of an Ashkin-Teller \textit{freezing cluster}, with $D^{\prime\prime}>0$. Instead, if the connectivity event occurs across odd faces of the square lattice,

{\small \begin{align*}
   \mathcal{D}^O_{\mathrm{AT}} \equiv  \mathcal{D}^O {\tiny \big( D-L, O \big)  }    \equiv \mathcal{D}^O \equiv    \underset{\mathscr{F}}{\mathrm{max}}  \text{ }   \bigg\{ {\tiny \forall \mathscr{F}\text{ }  \exists\text{ }    \{ \mathscr{F}_k \}_{1 \leq k \leq D^{\prime\prime}}     \neq \mathscr{F}           }  : \mathcal{P}^{+}_{\Lambda} \big[   {\tiny              \mathscr{F}                 \overset{ + \backslash -}{\underset{\mathscr{F}\mathscr{C}\cap F^{\mathrm{odd}}  }{\longleftrightarrow}}   \mathscr{F}_{D^{\prime\prime}}  }   \big] \\  > 0      \bigg\}   \text{. } 
\end{align*} }

\noindent The superscript $+\backslash -$ indicates connectivity between connected components entirely consisting of $+$, or of $-$, faces.

\bigskip

\noindent \textbf{Definition} \textit{18} (\textbf{Definition} \textit{19}, [33]: \textit{Ashkin-Teller symmetric domains whose interior consists of connected components of $+$ or $-$ face variables that are invariant under global spin flips}). Introduce,

{\small \[
F^{\mathrm{even}} {\tiny \big( } \textbf{Z}^2 {\tiny \big) }  \supsetneq  \Gamma^{\mathrm{even}} \equiv \Gamma^{\mathrm{even}}\big(  {\tiny \gamma_L , \gamma_R , {\tiny \big[a_L , \widetilde{a_L} \big] , \big[a_R , \widetilde{a_R} \big] } }  \big) \Longleftrightarrow  
\left\{\!\begin{array}{ll@{}>{{}}l} \gamma_L \subsetneq F^{\mathrm{even}} {\tiny \big(} \textbf{Z}^2  {\tiny \big)} :   \\  \text{ } \mathcal{P}^{+}_{\Lambda} \big[      \mathcal{I}_L                   \underset{  \Lambda \cap F^{\mathrm{even}}}{\overset{+ \backslash -}{\longleftrightarrow }}                    \widetilde{\mathcal{I}_L}        \big] > 0    \text{, } \\ \\ 
 \gamma_R \subsetneq F^{\mathrm{even}} {\tiny \big(}  \textbf{Z}^2 {\tiny \big) } :  \\     \mathcal{P}^{+}_{\Lambda} \big[        \mathcal{I}_R                        \underset{  \Lambda \cap F^{\mathrm{even}}}{\overset{+ \backslash -}{\longleftrightarrow }}                    \widetilde{\mathcal{I}_R}       \big] > 0     \text{, } 
\end{array}\right.
\] }

\noindent where, in the statement above, over the strip the Ashkin-Teller \textit{symmetric domain} is the union of four boundaries, ${\tiny \mathcal{I}_L , \widetilde{\mathcal{I}_L}}$, ${\tiny \mathcal{I}_R}$, ${\tiny \widetilde{\mathcal{I}_R} \subset \Lambda}$, for which there exists positive probability of a \textit{face contour} forming between ${\tiny \mathcal{I}_L}$ and ${\tiny \widetilde{\mathcal{I}_L}}$, and also between ${\tiny \mathcal{I}_R}$ and ${\tiny \widetilde{\mathcal{I}_R}}$, for ${\tiny a_L \in \mathcal{I}_L}$, ${\tiny \widetilde{a_L} \in \widetilde{\mathcal{I}_L}}$, ${\tiny a_R \in \mathcal{I}_R}$ and ${\tiny \widetilde{a_R} \in \widetilde{\mathcal{I}_R}}$. Instead, if the connectivity event occurs for odd faces of the square lattice, by making use of the same quantities described previously, the Ashkin-Teller domain the strip would take the form,

{\small \[
F^{\mathrm{odd}} {\tiny \big(}  \textbf{Z}^2  {\tiny \big)}  \supsetneq  \Gamma^{\mathrm{odd}} \equiv \Gamma^{\mathrm{odd}}\big( {\tiny \gamma_L , \gamma_R , {\tiny \big[a_L , \widetilde{a_L} \big] , \big[a_R , \widetilde{a_R} \big]}  } \big) \Longleftrightarrow 
\left\{\!\begin{array}{ll@{}>{{}}l} \gamma_L \subsetneq F^{\mathrm{odd}} {\tiny \big(}  \textbf{Z}^2  {\tiny \big)} : \\   \mathcal{P}^{+}_{\Lambda} \big[       \mathcal{I}_L                   \underset{  \Lambda \cap F^{\mathrm{odd}}}{\overset{+ \backslash -}{\longleftrightarrow }}                    \widetilde{\mathcal{I}_L}        \big] > 0    \text{, } \\ \\ 
 \gamma_R \subsetneq F^{\mathrm{odd}} {\tiny \big(  } \textbf{Z}^2  {\tiny \big)} : \\     \mathcal{P}^{+}_{\Lambda} \big[        \mathcal{I}_R                        \underset{  \Lambda \cap F^{\mathrm{odd}}}{\overset{+ \backslash -}{\longleftrightarrow }}                    \widetilde{\mathcal{I}_R}      \big] > 0        \text{. } 
\end{array}\right.
\] }

\noindent \textbf{Lemma} (\textbf{Lemma} \textit{AT 2.6.1.3}, [33]: \textit{a lower bound for all other crossing probabilities appearing in the estimate for (AT 2.6.1)}). Suppose that the two crossing events,

{\small \begin{align*}
  \bigg\{   {\tiny  F_i  \underset{(\mathscr{F} \mathscr{C})^c \cap F^{\mathrm{even}} }{\overset{+ \backslash -}{\longleftrightarrow}}      F_{i+1}  }    \bigg\} \equiv \big\{     F_i  \underset{(\mathscr{F} \mathscr{C})^c}{\overset{+ \backslash -}{\longleftrightarrow}}      F_{i+1}     \big\}  \text{, } 
\end{align*}}

\noindent and,

{\small \begin{align*}
 \bigg\{   {\tiny    \mathscr{F}\mathscr{C}_N             \underset{F^{\mathrm{even}}}{\overset{+\backslash -}{\longleftrightarrow}}     \gamma_R  }     \bigg\}   \equiv \big\{    \mathscr{F}\mathscr{C}_N              \overset{+\backslash -}{\longleftrightarrow}     \gamma_R        \big\}   \text{, }   
\end{align*} }

\noindent each are only dependent upon faces that have nonempty intersection with ${\tiny F^{\mathrm{even}} \big(} \textbf{Z}^2 {\tiny \big)}$. The product of crossing random variables, 

{\small \begin{align*}
    \mathcal{P}^{\chi}_{\Lambda}  \big[       {\tiny  F_i  \underset{(\mathscr{F} \mathscr{C})^c}{\overset{+ \backslash -}{\longleftrightarrow}}      F_{i+1}       }    \big]           \text{ }       \mathcal{P}^{\chi}_{\Lambda} \big[        \mathscr{F}\mathscr{C}_N              \overset{+\backslash -}{\longleftrightarrow}     \gamma_R     \big]            \text{, }  
\end{align*} }

\noindent admits the lower bound,

{\small \begin{align*}
       {\tiny \mathscr{C}^{\mathrm{AT}}_3 \big( \mathscr{F}\mathscr{C}_N , \gamma_R \big) \equiv    \mathscr{C}^{\mathrm{AT}}_3       }   \text{, }   
\end{align*}} 

\noindent for ${\tiny \mathcal{I}\big(i^{\prime\prime}, j^{\prime\prime}\big) \equiv \mathcal{I}}$ with ${\tiny i^{\prime\prime} \neq j^{\prime\prime}>0}$, and for ${\tiny \chi \in}  \textbf{B}\textbf{C}_{++} \equiv \textbf{B} \textbf{C}_{11}$.

\bigskip

\noindent \textbf{Proposition} (\textbf{Proposition} \textit{AT 2}, [33]: \textit{adaptation of crossing probability estimate between two segment connectivity events from the six-vertex model onto the symmetric mixed-spin representation}). Suppose ${\tiny F^{\mathrm{even}} \big( \Lambda \cap} \textbf{Z}^2{\tiny \big)\equiv F}$. To quantify a lower bound for a segment connectivity event, fix ${\tiny \chi \in} \textbf{B}\textbf{C}_{++}$, ${\tiny n^{\prime} > n > 0}$, and ${\tiny \rho > 0}$, from which the lower bound takes the form, given strictly positive $\delta^{\prime\prime}$ from previous arguments,

{\small \begin{align*}
  \mathcal{P}^{\chi}_{\Lambda} \big[  {\tiny \big[-n^{\prime} , 2 n^{\prime} \big] \times \big\{ 0 \big\} \longleftrightarrow                \times \big\{ \rho \lfloor \delta^{\prime\prime} n \rfloor  \big\} }  \big] \geq \bigg[     \sqrt[\mathscr{N}^{\prime}]{\mathscr{O}^{\prime}}   \mathcal{P}^{\chi}_{\Lambda} \big[     {\tiny \big[ 0 , \lfloor \delta^{\prime\prime} n \rfloor  \big] \times \big\{ 0 \big\} \longleftrightarrow} \textbf{Z} {\tiny \times \big\{ n \big\}    }        \big]        \bigg]^{\mathscr{N}^{\prime}}  \text{, }   
\end{align*} }

\noindent where in the inequality above, the multiplicative constant to the lower bound probability for quantifying connectivity with the product of the strip with a point, $\big\{ \textbf{Z} \times {\tiny \big\{ n \big\}  } \big\}$, $\mathscr{O}^{\prime}$, is strictly less than $1$, while the power to which the probability in the lower bound is raised, $\mathscr{N}^{\prime}$, is another strictly positive integer.

\bigskip

\noindent The above results for crossing probabilities of the Ashkin-Teller model are related to logarithmic delocalization of the height function for the 6-vertex model under sufficiently flat boundary conditions (ie, boundary conditions with rational slope close to zero).

\bigskip

\noindent \textbf{Theorem} (\textbf{Theorem} $\textit{1.1}$, [17]: \textit{delocalization phase of the height function with a tight logarithmic bound on the balanced expectation}): For ${\tiny c \in \big[1,2 \big]}$, and the balanced probability measure,

{\small \begin{align*}
         \textbf{P}^{Bal}_{\textbf{T}_N} {\tiny \big[  \cdot \big]}  = \textbf{P}^{\mathrm{B}} \big[  \cdot  | \text{ }  \omega \in \Omega^{\mathrm{Bal}} \big]         \text{ , } 
    \end{align*}}

\noindent with expectation,

{\small  \begin{align*}
      \textbf{E}^{\mathrm{B}} \big[   {\tiny \big(h \big(x \big) - h \big(y \big) \big)^2  }    \big]  = \mathrm{Var}^{\mathrm{B}} \big[   {\tiny  h\big(x\big) - h \big(y\big)}   \big] \text{, } 
    \end{align*} }

\noindent given the balance variance ${\tiny \mathrm{Var}^{\mathrm{B}} \big[ \cdot \big]}$ of the 6-vertex model there exits constants ${\tiny c,C > 0}$ such that the following expectation of balanced six-vertex configurations satisfies,
    
    {\small \begin{align*}
    c \text{ } \mathrm{log} \big( {\tiny d \big(x,y  \big) } \big)   \leq  \textbf{E}^{\mathrm{B}} \big[  {\tiny \big(h \big(x \big) - h\big( y \big) \big)^2   }   \big]  \leq  C \text{ }  \mathrm{log}\big( {\tiny d \big(x,y \big) }  \big) \text{, } 
    \end{align*} } 
    
    \noindent where ${\tiny N}$ is even, ${\tiny x,y \in  F \big( }\textbf{T}_N {\tiny \big)}$, and ${\tiny d \big(x,y \big) \geq 2}$, for the graph distance $d$ of the dual ${ \textbf{T}^{*}_N}$ of $ \textbf{T}_N$.

    \bigskip
    
    \noindent \textbf{Theorem} (\textbf{Theorem} $\textit{1.2}$, [17]: \textit{localiztion phase of the height function}): For ${\tiny c >2}$, there exists some ${\tiny C \in \big(0, + \infty \big)}$ such that the six-vertex height function under the balanced expectation satisfies,
    
    {\small \begin{align*}
         \textbf{E}^{\mathrm{B}}\big[    {\tiny \big(h \big(x \big) - h \big(y \big) \big)^2 }  \big]     \leq C \text{, } 
    \end{align*} } 
    
    \noindent for ${\tiny N}$ even and, ${\tiny x,y \in  F \big(}\textbf{T}_N {\tiny \big)}$.

\bigskip

\noindent Next we provide an overview of the relation between the phase diagram and covariance structure of the Ashkin-Teller model.

\subsection{Random-Cluster representation of the Ashkin-Teller model and its covariance structure in the phase diagram}

\noindent The phase diagram for the Ashkin-Teller model, as opposed to that of the planar Random-Cluster model, is dependent upon the coupling constants $U, J$ provided in the definition of the Hamiltonian under $++ \equiv 11$ or $-- \equiv 00$ boundary conditions. Given the duality relation,

{\small \begin{align*}
       {\tiny \frac{\mathrm{exp} \big( - 2 J + 2 U \big) -1}{\mathrm{exp} \big( - 2 J^{*} + 2U^{*} \big)-1}  = \mathrm{exp} \big( 2 U \big) \mathrm{sinh} \big( 2 J \big) = 1 / \big\{ \mathrm{exp} \big( 2 U^{*} \big) \mathrm{sinh} \big( 2 J^{*} \big) \big\} }    \text{, }   
\end{align*}}

\noindent for the Ashkin-Teller model whether the coupling constants satisfy $J \geq U$, or $J < U$, is crucial for relating the covariance to the derivative of increasing events. We state how the authors in [2] shed light upon the covariance structure with the following results. To state the behavior of this result, we first introduced several curves that are used to partition the phase diagram of the Ashkin-Teller model. That is, define, [2],

{\small

\begin{align*}
 w_{\tau} \equiv  \mathrm{exp} {\tiny \big[    2 \beta U     \big]    \big( \mathrm{exp} \big[ 2 \beta J  \big] -  \mathrm{exp} \big[  - 2 \beta J  \big]   \big)   }       , \end{align*}

 \begin{align*} w_{\tau\tau^{\prime}} \equiv          \mathrm{exp} {\tiny \big[ 2 \beta \big( U - J \big)  \big]  - 1 }     , \end{align*}

 \begin{align*}   \gamma_{\tau} \equiv   \big\{  {\tiny \big( J , U \big) }  \in  \textbf{R}^2 :  0 < J < U , \beta^{\tau}_c {\tiny \big( J , U \big) = 1   }  \big\}        , \\ \\ \gamma_{\tau \tau^{\prime}} \equiv         \big\{ {\tiny \big( J , U \big)  } \in \textbf{R}^2 :  0 < J < U , \beta^{\tau\tau^{\prime}}_c {\tiny \big( J , U \big) = 1  }   \big\}           ,   
\end{align*}

}

\noindent where,

{\small

\begin{align*}
{\tiny \beta^{\tau}_c \big( J , U \big)  > 0    , }\\ \\  {\tiny  \beta^{\tau \tau^{\prime}}_c \big( J , U \big)  > 0  , }  
\end{align*}

} 

\noindent correspond to the weight under $\tau$, the weight under $\tau \tau^{\prime}$, $\gamma_{\tau}$ as the curve of the phase diagram of the Ashkin-Teller model for which the condition on ${\tiny \beta^{\tau}_c \big( J , U \big)}$ is satisfied, and the ${\tiny \gamma_{\tau\tau^{\prime}}}$ as the curve of the phase diagram for the Ashkin-Teller model on ${\tiny \beta^{\tau\tau^{\prime}}_c \big( J , U \big)}$ is satisfied, respectively. Equipped with the above parameters in ${\tiny U}$ and ${\tiny J}$, we restate the following results from [33], given instances of bond percolation configurations defined below.

\bigskip

\noindent \textbf{Definition} \textit{19} (\textit{cell-complex lattice structure}, [33]). From the set of all bonds $\mathcal{B} {\tiny \big(} \textbf{Z}^2 {\tiny\big)}$ over the square lattice, the \textit{cell-complex lattice}, $\mathscr{L}$, satisfies,

\begin{itemize}
    \item[$\bullet$]   \underline{Property one} (\textit{boundary of the bond percolation configuration}): Given a bond $b$, the \textit{boundary} of ${\tiny b}$, ${\tiny \{ t , t^{\prime} \}}$, for nearest-neighbors ${\tiny t}$ and $t^{\prime}$, is given by ${\tiny \delta \mathcal{B} \equiv \{   t \in} \textbf{Z}^2 {\tiny : t \in \delta b  \}}$, for ${\tiny \delta b \equiv \{ t , t^{\prime} \}}$. 

    \bigskip 
    
    \item[$\bullet$]    \underline{Property two} (\textit{plaquettes from the bond percolation configuration}): A \textit{plaquette} in the generalized Random-Cluster model is a subset of $\textbf{R}^2$, unit squares, whose corners are sites.                    
        \bigskip

    \item[$\bullet$]   \underline{Property three} (\textit{boundaries of plaquettes from}, \underline{Property 1}, \textit{and,} \underline{Property 2}): From \textit{generalized Random-Cluster model plaquettes} introduced in \underline{Property two}, the \textit{boundary} of a \textit{plaquette} is given by their boundary, which is another subset of $\textbf{R}^2$.            
\end{itemize}

\bigskip

\noindent \noindent \textbf{Definition} \textit{20} (\textit{notion of set connectedness for the generalized Random-Cluster model from logarithmic delocalization of the height function for the six-vertex model}, [33]). For a bond configuration ${\tiny \underline{n} \in \big\{ 0 , 1 \big\} \times \big\{ 0 , 1 \big\}}$, denote,

{\small \begin{align*}
    \big\{    i       \overset{\sigma}{\longleftrightarrow}      j        \big\}      \equiv  \bigg\{  \big\{    i     {\longleftrightarrow}      j        \big\}  \text{ } \textit{contained within the generalized bond percolation configuration $\sigma$}   \bigg\}     \text{, } 
\end{align*}}

\noindent as the $\sigma$-connectivity (ie, connectivity with respect to ${\tiny \sigma}$) event between sites $i$ and $j$, where the two sites are said to be \textit{connected}, if,

{\small \begin{align*}
       \big\{   {\tiny t_0 \equiv i , t_1 , \cdots , t_{k-1} , t_k \equiv j   } \big\} \Longleftrightarrow    \big\{ {\tiny  t_0 \sim i \sim  t_1  \sim \cdots \sim   t_{k-1} \sim  t_k \equiv j  }  \big\}                        \text{, } 
\end{align*}}

\noindent such that from the sequence of $t$ variables above,

{\small \begin{align*}
         n_{\sigma} \big(   < t_i , t_{i+1} >     \big)      \equiv 1         \text{, } 
\end{align*} }

\noindent ${\tiny \forall i = 0 , \cdots , k-1}$, where ${\tiny \big< t_i , t_{i+1} \big>}$ denotes the bond percolation configuration that is obtained for each $i$ with the edge shared between ${\tiny t_i}$ and ${\tiny t_{i+1}}$.

\bigskip

\noindent \noindent \textbf{Definition} \textit{21} (\textit{from ordering of bond configurations provided from the notion of the increasing function}, [33]). Given a bond percolation configuration sampled uniformly and independently at random from the set of all bond configurations a function $f$ supported over the bond space is said to be \textit{increasing}, under the correspondence,

{\small \begin{align*}
    \big\{   {\tiny \underline{n} \geq \underline{n^{\prime}} }  \big\}  \Longleftrightarrow     \big\{         {\tiny f \big(   \underline{n} \big) \geq f \big( \underline{n^{\prime}} \big) }  \big\}  \text{, } 
\end{align*} } 

\noindent and otherwise, is said to be \textit{decreasing}, under the correspondence,

{\small \begin{align*}
       \big\{  f \text{ } \mathrm{decreasing} \big\} \Longleftrightarrow   \big\{    - f \text{ } \mathrm{increasing}  \big\}      \text{, } 
\end{align*} }

\noindent $\forall b \in \mathcal{B}$.

\bigskip

\noindent \textbf{Lemma} (\textit{the distribution of a dual configuration of the Ashkin-Teller model given the distribution of a configuration with coupling constants $U,J$}: \textbf{Lemma} \textit{2.2}, [27]). Let ${\tiny 0 < J < U}$ and the weight-correspondence ${\tiny \big( w_{\tau} , w_{\tau\tau^{\prime}} \big) \longleftrightarrow \big( \hat{w}_{\tau} , \hat{w}_{\tau\tau^{\prime}} \big)}$ be a original and dual tuple of weights for the Ashkin-Teller model. Let ${\tiny \big( w_{\tau} , w_{\tau\tau^{\prime}} \big)}$ be distributed according to the probability measure of the Random-Cluster representation of the Ashkin-Teller model,

{\small \begin{align*}
    \nu^{+}_{\Lambda} \big( {\tiny \big\{  \underline{n} | q_{\sigma} , q_{\tau} \big\}}   \big)   \equiv  \nu^{+} \big( {\tiny \big\{ \underline{n} | q_{\sigma} , q_{\tau} \big\} }  \big) = \mathrm{ATRC}^{11}_{J,U}  =  \frac{\lambda_{\mathcal{B}^{+}(\Lambda)} {\tiny \big(\underline{n} \big) }  q_{\sigma}^{N_{\sigma}( \underline{n} | \Lambda)} q_{\tau}^{N_{\tau}(\underline{n} | \Lambda )}  } {\underset{\underline{n} : \underline{n}|_{\partial \Lambda} ++}{\underset{\underline{n} \equiv (\underline{n}_{\sigma} , \underline{n}_{\tau})}{\sum} } \lambda_{\mathcal{B}^{+}(\Lambda)} {\tiny \big(\underline{n} \big) } q_{\sigma}^{N_{\sigma}( \underline{n} | \Lambda)} q_{\tau}^{N_{\tau}(\underline{n} | \Lambda )}  }                             \text{, }  
\end{align*}}

\noindent for $\underline{n}$ satisfying $++ \equiv 11$ boundary conditions on ${\tiny \Lambda}$, as the \textit{generalized Random-Cluster probability measure} with $++$ boundary conditions, and, similarly,

{\small \begin{align*}
         \nu^{\mathrm{f}}_{\Lambda}  \big( {\tiny \big\{ \underline{n} | q_{\sigma} , q_{\tau} \big\} }  \big) \equiv   \nu^{\mathrm{f}}  \big( {\tiny \big\{ \underline{n} | q_{\sigma} , q_{\tau} \big\} }  \big)  = \mathrm{ATRC}^{00}_{J^{*}, U^{*}} =  \frac{\lambda_{\mathcal{B}(\Lambda)} {\tiny \big(\underline{n} \big) }  q_{\sigma}^{N_{\sigma}( \underline{n} | \Lambda)} q_{\tau}^{N_{\tau}(\underline{n} | \Lambda )}}{\underset{\underline{n} : \underline{n}|_{\partial \Lambda} \mathrm{f}}{\underset{\underline{n} \equiv ( \underline{n}_{\sigma} , \underline{n}_{\tau})}{\sum}  } \lambda_{\mathcal{B}(\Lambda)} {\tiny \big(\underline{n} \big) }  q_{\sigma}^{N_{\sigma}( \underline{n} | \Lambda)} q_{\tau}^{N_{\tau}(\underline{n} | \Lambda )} }            \text{, }   
\end{align*} } 

\noindent for $\underline{n}$ satisfying \textit{free} boundary conditions on $\Lambda$, as the \textit{generalized Random-Cluster probability measure} with \textit{free} $\equiv 00$ boundary conditions given a percolation bond measure,

{\small

\begin{align*}
     \lambda_{\mathcal{B}}( {\tiny \underline{n} } ) \equiv \bigg\{ \underset{n_b \equiv (0,0)}{\underset{ b \in \mathcal{B}}{\prod}}              \lambda_b \big( {\tiny \big(0,0 \big)} \big)      \underset{n_b \equiv (1,0)}{\underset{b \in \mathcal{B}}{ \prod }}            \lambda_b \big({\tiny \big(1,0 \big)}\big)     \underset{n_b \equiv \big(0,1 \big)}{\underset{b \in \mathcal{B}}{\prod} }          \lambda_b \big({\tiny \big(1,1 \big)}\big)      \underset{n_b \equiv (1,1)}{\underset{b \in \mathcal{B}}{\prod }} \lambda_b \big({\tiny \big(0,1 \big)}\big)  \bigg\}  \\  \\  \equiv   \bigg\{ \underset{n_b \equiv (0,0)}{\underset{ b \in \mathcal{B}}{\prod}}          a_0 {\tiny \big(  b \big)  }     \underset{n_b \equiv (1,0)}{\underset{b \in \mathcal{B}}{ \prod }}          a_{\sigma} {\tiny \big(b \big) }      \underset{n_b \equiv (0,1)}{\underset{b \in \mathcal{B}}{\prod} }          a_{\sigma\tau} {\tiny \big(b \big) }      \underset{n_b \equiv (1,1)}{\underset{b \in \mathcal{B}}{\prod }} a_{\tau} {\tiny \big(b \big) }          \bigg\}     , 
\end{align*}

}

\noindent where,

{\small \begin{align*}
   \lambda_b \big( {\tiny \big( 0,0 \big)} \big) \equiv a_0 {\tiny \big(b \big)    }   \text{, }  \\ \\  \lambda_b \big( {\tiny \big(1,0 \big)} \big) \equiv  a_{\sigma} {\tiny \big(b \big)  }   \text{, } \\  \\      \lambda_b \big( {\tiny \big(1,1 \big)} \big) \equiv       a_{\sigma \tau} {\tiny \big(b \big)  }    \text{, }  \\   \\         \lambda_b\big( {\tiny \big(0,1 \big)} \big) \equiv a_{\tau} {\tiny \big(b \big)   } \text{, } 
\end{align*} }

\noindent satisfies,

{\small

\begin{align*}
  \mathrm{ATRC}^{11}_{J,U} \sim \mathrm{ATRC}^{00}_{J^* U^*}  . 
\end{align*}

}

\noindent The above correspondence between  ${\tiny \mathrm{ATRC}^{11}_{J,U}}$ and ${\tiny \mathrm{ATRC}^{00}_{J^* U^*}}$ through "${\tiny\sim}$" is understood as the duality relation.

\bigskip

\noindent \textbf{Lemma} (\textit{a connected component in the Random-Cluster representation of the Ashkin-Teller model to distance ${\tiny n>0}$ occurs with probability exponentially small in $n$}: \textbf{Lemma} \textit{2.6}, [2]). Fix a subgraph ${\tiny S}$. Let ${\tiny \beta > 0}$. Assume that,

{\small

\begin{align*}
 \varphi_B {\tiny \big( S \big)}  \equiv    \big| {\tiny \partial S } \big|  \cdot      \mathrm{ATRC}^{1,1}_{S, \beta} \big[  0   \overset{\omega_{\tau}}{\longleftrightarrow}     \partial S     \big]              < 1    ,  
\end{align*}

}

\noindent and for some finite subgraph $S$ containing $0$, there exists ${\tiny c \equiv c \big( \beta , S \big) >0}$ such that,

{\small

\begin{align*}
      \mathrm{ATRC}^{11}_{\beta} \big[ 0 \overset{\omega_{\tau}}{\longleftrightarrow }\partial \Lambda_N \big]   \leq \mathrm{exp} \big[ {\tiny - c n }  \big]  .  
\end{align*}

}

\noindent where $\big\{ \cdot \overset{\omega_{\tau}}{\longleftrightarrow } \cdot \big\}  $ denotes a connectivity event occurring in ${\tiny \omega_{\tau}}$.

\bigskip

\noindent \textbf{Proposition} (\textit{an infinite connected component under wired boundary conditions of the Ashkin-Teller model exists with strictly positive probability}, \textbf{Proposition} \textit{5.6}, [2]). Let ${\tiny 0 < J < U}$ which satisfy ${\tiny \mathrm{sinh}  \big[ 2 J \big]  = \mathrm{exp} \big[ - 2 U \big]}$. Then,

{\small

\begin{align*}
  \mathrm{ATRC}^{1,1}_{J,U} \big[ 0 \overset{\omega^{*}_{\tau}}{\longleftrightarrow} + \infty  \big] > 0   ,  
\end{align*}

}

\noindent where $\big\{ \cdot \overset{\omega^{*}_{\tau}}{\longleftrightarrow } \cdot \big\}  $ denotes a connectivity event occurring in ${\tiny \omega^{*}_{\tau}}$.

\bigskip

\noindent \textbf{Lemma} (\textit{a differential inequality for the derivative of the Random-Cluster representation for the Ashkin-Teller model when $0 < J < U$}: \textbf{Lemma} \textit{A.1}, [2]). Let ${\tiny 0 < J < U}$ and ${\tiny \epsilon >0}$. Then there exists a constant ${\tiny c^{\prime} \equiv c^{\prime} \big( \epsilon , J , U \big) >0}$ such that, for any finite subgraph ${\tiny \Omega}$, any increasing event ${\tiny A}$ and any ${\tiny \beta_0 \in \big[ \epsilon , \epsilon^{-1} \big]}$,

{\small

\begin{align*}
 \bigg\{  \frac{\mathrm{d}}{\mathrm{d} \beta} \big\{ \mathrm{ATRC}^{1,1}_{\beta} {\tiny \big[ A \big] }  \big\}  \bigg\}  \bigg|_{\beta = \beta_0} \geq   c^{\prime}  \cdot \underset{e \in E}{\sum} \big\{   {\tiny \mathrm{COV} \big(}     \textbf{1}_A    {\tiny,  w_{\tau} \big( e \big)      \big)  }  +   {\tiny \mathrm{COV} \big( }  \textbf{1}_A    ,  {\tiny w_{\tau \tau^{\prime}} \big( e \big)     \big) }      \big\}             ,  
\end{align*}

}

\noindent where ${\tiny \mathrm{COV} \big( \cdot , \cdot \big)}$ denotes the covariance function with respect to the probability measure for the Random-Cluster representation of the Ashkin-Teller model.

\bigskip

\noindent It is important to distinguish how the above differential inequality which relates to the derivative of an increasing event for the ATRC probability measure and covariance function is related to the choice of $J,U$.

\bigskip

\noindent \textbf{Lemma} (\textit{the differential inequality for the derivative of an increasing event when $J \geq U$}: \textbf{Lemma} \textit{A.3}, [2]). Let ${\tiny J \geq U \geq 0}$ and ${\tiny \epsilon > 0}$. Then there exists ${\tiny c^{\prime} \equiv c^{\prime} \big( J , U , \epsilon \big) > 0}$ such that, for any finite subgraph $\Omega$, an increasing event $A$ and any ${\tiny \beta_0 \in  \big[ \epsilon , \epsilon^{-1} \big]}$,

{\small

\begin{align*}
 \bigg\{  \frac{\mathrm{d}}{\mathrm{d} \beta} \big\{ \mathrm{ATRC}^{1,1}_{\beta} {\tiny \big[ A \big] } \big\} \bigg\}  \bigg|_{\beta = \beta_0} \geq   c^{\prime} \cdot  \underset{e \in E}{\sum} \big\{ {\tiny  \mathrm{COV} \big(    }\textbf{1}_A    {\tiny ,  w_{\tau} \big( e \big)      \big) }  +   {\tiny\mathrm{COV} \big(  } \textbf{1}_A    , {\tiny  w_{\tau } \big( e \big)     \big)  }     \big\}             , 
\end{align*}

}

\noindent where ${\tiny \mathrm{COV} \big( \cdot , \cdot \big)}$ denotes the covariance function with respect to the probability measure for the Random-Cluster representation of the Ashkin-Teller model.

\subsection{Organization}

\noindent In the remaining sections of this paper we provide an overview of the dynamical elliptic percolation model under the bootstrap provided in [1]. Specifically, in light of a recent separate work from the author, [35], we state how the derivative of an increasing event is related to the homogenized influence which is in turn related to critical and near-critical scaling relations expressed with the 1-arm event, variance and covariance functions. Albeit the fact that the 1-arm event plays a crucial role in obtaining up to constants estimates for the scaling relations of the dynamical elliptic percolation model under the bootstrap, as another topic of independent interest it is intriguing to determine whether an analog of a question raised by Duminil-Copin and Manolescu in [13] can be formulated in the bootstrap percolation setting. The notion of taking the derivative of a nondecreasing event, while useful for obtaining scaling relations to further generalize scaling relations for independent Bernoulli bond percolation previously analyzed by Duminil-Copin and Manolescu, [13], can also be leveraged to characterize couplings and self-organization mechanisms in the subcritical regime when approaching the critical point. To pursue additional research directions of interest related to the author's previous work, [35], which answered a question raised in [1], we: (1) explicitly define how the infinitesimal generator for the dynamical elliptic percolation model under the bootstrap is related to time-dependent defects; (2) the divergence between the characteristic and correlation lengths; (3) ordinary and thinned graphical representations, in addition to the manners by which one incorporates such representations in the macroscopic and microscopic mixing rates; (4) dependency of the mixing rate under $+$ and $-$ boundary conditions; (5) time-dependence of connectivity events between inner and outer petals of double-petal flower domains.

\section{Critical and near-critical Statistical Physics objects for analysis of the scaling and hyperscaling relations}

\noindent We discuss how other dependent percolation models of interest satisfy alternative formulations of quasimultiplicativity, and how such properties of crossing probabilities are related to other models of interest in Statistical Physics.

\subsection{An overview of previous results due to the author on scaling relations for dynamical elliptic percolation under the bootstrap}

\subsubsection{Probabilistic objects}

\noindent We first draw the attention of the reader to differences between scaling relations for bootstrap percolation and scaling relations for the planar Random-Cluster model.

\bigskip

\noindent \textbf{Definition} \textit{22} (\textit{dynamical elliptic percolation under the bootstrap from the Alves-Amir-Baldasso-Teixeira framework}, [1]). The stochastic process corresponding to dynamical elliptic percolation under the bootstrap consists of the following setup:

\begin{itemize}
    \item[$\bullet$] \textit{Initialization of the opinions from spins over sites of the plane}. Denote the opinions of a vertex over the plane before initializing $\sigma_0 {\tiny \big( x \big)}$ as the value of the spin in ${\tiny \big\{ \pm 1 \big\}}$. To initialize the set of opinions over the plane set all spins to be ${\tiny -1}$.

    \bigskip

      \item[$\bullet$] \textit{Choice of the rate function over the plane}. Denote the rate function, ${\tiny \lambda}$, where,

      {\small
      
      \begin{align*}
          {\tiny  \lambda :   \big\{ \pm 1 \big\}^{B ( 0 , 1)} }\longrightarrow \textbf{R}_{+}    , 
      \end{align*}

      }

      \noindent for the unit ball over the plane, ${\tiny B \big( 0 , 1 \big)}$ of unit radius centered about the origin ${\tiny 0}$.

      \bigskip

        \item[$\bullet$] \textit{Rotational invariance and monotonicity of the rate function}. The previously defined rate function in the item above is said to be rotationally invariant (ie, that the update rule given an angle of rotation in the plane is equal to the update function absent of the rotation) and monotone.  

        \bigskip

 \item[$\bullet$] \textit{Explicit definition of the image of the rate function}. The image ${\tiny \lambda \big( \tau_x \big( \sigma_t \big)    \big) }$ of the translation ${\tiny  \tau_x \big( \sigma_t \big) = \sigma_t - x }$ of the opinion of a spin $\sigma_t$ at time $t$ takes the form,

{\small \[
     {\tiny \lambda \big( \tau_x \big( \sigma_t \big)    \big) }   \equiv \left\{\!\begin{array}{ll@{}>{{}}l}
      \big\{ {\tiny \lambda \big( \tau_x \big( \sigma_t \big)    \big) = \lambda \big( \sigma_t - x    \big) = +  1   } \big\} \Longleftrightarrow   \big\{  {\tiny \sigma_t \equiv -1  }      \big\}   , \\ \\     \big\{ {\tiny \lambda \big( \tau_x \big( \sigma_t \big)    \big) = \lambda \big( \sigma_t - x    \big) = + 1   } \big\} \Longleftrightarrow   \big\{  {\tiny \sigma_t \equiv  + 1   }      \big\}       .  
\end{array}\right.
\]}

\bigskip 

 \item[$\bullet$] \textit{Time evolution through the choice of an infinitesimal generator}. Fix a local function ${\tiny f \equiv f \big( \sigma \big) : \big\{ \pm 1 \big\}}^{\textbf{Z}^2} \longrightarrow \textbf{R}$. Denote an infinitesimal generator, ${\tiny \mathcal{L}}$, of the dynamical elliptic bootstrap percolation process with the action,

{\small

\begin{align*}
  {\tiny \mathcal{L} \cdot \big( f \big( \sigma \big) \big)  \equiv  }  \underset{x \in \textbf{Z}^2}{\sum}     {\tiny \lambda \big( \tau_x \big( \sigma \big) \big) \cdot}  \big\{  {\tiny f \big( \sigma^x \big)  -   f \big( \sigma \big)   } \big\}      , 
\end{align*}

}

 \noindent on ${\tiny f}$, where ${\tiny \big\{ \sigma^x \big( y \big) = 1  \big\} \Longleftrightarrow \big\{ y =x\big\}}$ and ${\tiny \big\{  \sigma^x \big( y \big) = \sigma \big( y \big) \big\} }$ otherwise.

 \bigskip

 \item[$\bullet$] \textit{Quantification of the time dependent percolation probability}. Introduce the time-dependent threshold,

{\small

\begin{align*}
  {\tiny t_c \equiv {\mathrm{inf}} }\big\{ {\tiny t \in \big[ 0 , \infty \big) : } \textbf{P}_t {\tiny \big[ 0  \overset{+}{\longleftrightarrow} \infty            \big] > 0   }    \big\}  ,  
\end{align*}

}

 \noindent corresponding to a quantification of the percolation threshold for dynamical elliptic bootstrap percolation.

\end{itemize}

\bigskip

\noindent \textbf{Definition} \textit{23} (\textit{counterparts to the objects provided in \textbf{Definitions} \textit{7},\textit{8},\textit{9},\textit{10},\textit{11} for the time dependent percolation model appearing in the dynamical bootstrap setting over $\textbf{Z}^2$ from the Alves-Amir-Baldasso-Teixeira framework: \textbf{Definition} \textit{40} from a previous work of the author on scaling phenomena}, [35]). Fix a time $t>0$. Define the following objects,

{\small

\begin{align*}
      \textbf{L} {\tiny \big(} t   {\tiny \big)}    \equiv \textbf{L}   =     \underset{t > 0 }{\mathrm{inf}}   \big\{  t    :       \textbf{P}_t {\tiny \big[}     {\tiny \big\{ }    0                   \overset{+}{\longleftrightarrow }     \partial \Lambda_R  {\tiny \big\}} , {\tiny \big\{ }    \textit{none of the update rules dictated by $\lambda$ for any times $t^{\prime} \leq t$} \end{align*}
        
        \begin{align*}  \textit{impacts  the  connectivity event up to scale $R$ from $0$}     {\tiny \big\} }                        {\tiny \big] }         \not\in    {\tiny \big[}  \delta_t , 1 - \delta_t  {\tiny \big]}     \big\}  \end{align*}

        \begin{align*} \in {\tiny \big[ 0 , +\infty \big]}                                  , \end{align*}

        \begin{align*}  \underline{\chi} {\tiny \big(} t   {\tiny \big)}^{-1}   \equiv  \underline{\chi}^{-1}    =         -     \underset{t>0}{\underset{n > 0 }{\mathrm{inf}}}    \bigg\{             \frac{1}{nt} \cdot \mathrm{log} \text{ }   \textbf{P}_t {\tiny \big[}    {\tiny \big\{ }    0 \overset{+}{\longleftrightarrow }  {\tiny \big( } 0 , n  {\tiny \big) }_t {\tiny \big] }     {\tiny \big\} } , {\tiny \big\{ }          \textit{none of the update rules dictated by $\lambda$ for} \end{align*}
        
        \begin{align*} \textit{   any times $t^{\prime} \leq t$ impacts the connectivity event between $0$ and ${\tiny \big( } 0 , n  {\tiny \big) }$}     {\tiny \big\} }      \bigg\}                                     , \end{align*}

\noindent where,

{\small

\begin{align*}
  {\tiny \big\{ }    0 \overset{+}{\longleftrightarrow }  {\tiny \big( } 0 , n  {\tiny \big) }_t {\tiny \big\} } \equiv \bigg\{   {\tiny \big\{ }    0 \overset{+}{\longleftrightarrow }  {\tiny \big( } 0 , n  {\tiny \big) }         {\tiny \big\} }   \textit{ happens, where any of the sites over $\textbf{Z}^2$ for which the above} \end{align*}
  
  \begin{align*} \textit{$+$ connectivity event occurs is updated according to $\lambda$ at some $t^{\prime} \leq t$}      \bigg\}           , 
\end{align*}

}

   \noindent denotes how the standard connectivity event ${\tiny \big\{  }  0 \longleftrightarrow {\tiny \big( } n , 0 {\tiny \big)}  {\tiny \big\} }$ over $\textbf{Z}^2$ of $+$ spins, similar to the event previously considered for the planar Random-Cluster model, which is dependent upon the update rules dictated by $\lambda$ up to some $t > 0$,

        \begin{align*}       \mathcal{Q}_{\mathrm{EP}, \textbf{Z}^2} \equiv \mathcal{Q}_{\mathrm{EP}} = \underset{\textit{quad} \text{ }  \cap F ( \textbf{Z}^2  ) \neq \emptyset }{\bigcup }  \big\{   \textit{quad}   :   \textit{distance between each neighboring point on the } \end{align*}
        
        \begin{align*} \textit{boundary of quad equals 1}     \big\}  \subsetneq F {\tiny \big( } \textbf{Z}^2 {\tiny \big) }        , \end{align*}

        \begin{align*}      \big( \eta -  \mathcal{Q}_{\mathrm{EP}, \textbf{Z}^2} \big) \equiv \big( \eta - \mathcal{Q}_{\mathrm{EP}} \big)  =\underset{\textit{quad} \text{ }  \cap F ( \textbf{Z}^2  ) \neq \emptyset }{\bigcup }  \big\{   \textit{quad}   :   \textit{distance between each neighboring } \end{align*}
        
        \begin{align*}  \textit{point on the boundary of quad equals $\eta$}      \big\}  \subsetneq F {\tiny \big( } \textbf{Z}^2 {\tiny \big) }    ,            
\end{align*}

     \begin{align*}        \Delta^{\mathrm{EP}}_t {\tiny \big(} R     {\tiny \big)}  \equiv   \Delta_t {\tiny \big(} R     {\tiny \big)}  \equiv   \textbf{P}^+_{\Lambda_R , t} \big[  \omega_x {\tiny \big( } \lambda    {\tiny \big) }    \big| \mu^{\prime}           \big] -   \textbf{P}^-_{\Lambda_R , t}  \big[  \omega_x {\tiny \big( } \lambda    {\tiny \big) }       \big| \mu^{\prime}          \big]                    , \end{align*}
     
     \begin{align*} \Delta^{\mathrm{EP}}_t {\tiny \big(} r , R     {\tiny \big)}  \equiv       \Delta_t {\tiny \big(} r , R     {\tiny \big)}  \equiv       \textbf{P}^+_{\Lambda_R , t} \big[   \mathscr{C}       {\tiny \big( } \Lambda_r  , \lambda    {\tiny \big) }    \big| \mu^{\prime}             \big] -   \textbf{P}^-_{\Lambda_R , t}  \big[       \mathscr{C}       {\tiny \big( } \Lambda_r  , \lambda    {\tiny \big) }    \big| \mu^{\prime}   \big]              ,   \end{align*}

}

\noindent for $x \in V {\tiny \big( } \textbf{Z}^2 {\tiny \big)}$ where,

{\small

\begin{align*}
    {\tiny   \omega_x {\tiny \big( } \lambda    {\tiny \big) }        \equiv    }  \begin{cases} 
  \big\{  \omega_x {\tiny \big( } \lambda    {\tiny \big) }    \equiv    \text{ }  '+ 1'      \big\}   \Longleftrightarrow  \big\{ {\tiny \lambda } \text{ } \textit{updates a '$-1$' label at the site  $x$ to '$+1$'}          \big\}  ,  \\   \\  \big\{  \omega_x {\tiny \big( } \lambda    {\tiny \big) }    \equiv \text{ }   '+ 1'     \big\} {\tiny \Longleftrightarrow}  \big\{ \textit{otherwise (ie, if a label corresponding to the site is} \\ \textit{ already marked with '$+1$')} \big\}  , 
   \end{cases}      
\end{align*}

}

\bigskip

{\small

\begin{align*}
    {  \mathscr{C}  {\tiny \big( } \Lambda_r , \lambda    {\tiny \big) }        \equiv  \big\{     \mathscr{C}  {\tiny \big( } \Lambda_r   {\tiny \big) } \text{ } } \textit{subject to the update rules of $\lambda$ for any times $t^{\prime} \leq t$}         { \big\}  }           ,          
\end{align*}

}

\noindent denote the state of the random variables $\omega$ and the crossing event under the action of $\lambda$, corresponding to the correlation length for some $\delta_t > 0$, the characteristic length, ordinary quads, $\eta$-regular quads, the microscopic mixing rate and macroscopic mixing rate, for the elliptic percolation model under the bootstrap, respectively given the graphical representation $\mu^{\prime} \equiv \underset{i \geq 0 }{\sum} \delta_{{\tiny \big( X_i, T_i , R_i  \big) }}  , $ which is obtained from the graphical representation via the procedure of thinning countably many $R_i$ to be zero, [1],

        {\small
        
          \begin{align*}
                \mu \equiv \underset{i \geq 0 }{\sum} \delta_{{\tiny \big( X_i, T_i , R_i , D_i  \big) }}      .  
          \end{align*}

        }

 \bigskip

\noindent \textbf{Definition} \textit{24} (\textit{counterparts to the objects provided in $\textbf{Definitions}$ \textit{12},\textit{13},\textit{14},\textit{15} for quantifying how the exploration processes over decision trees for the time-dependent elliptic bootstrap percolation process behave below, above and between $\textbf{L}$ and $\underline{\chi}^{-1}$: \textbf{Definition} \textit{41} from a previous work of the author on scaling phenomena}, [35]). Define the following objects,

{\small

\begin{align*}
   \textbf{T}_t \equiv \big\{ \textit{Decision trees up to times $t^{\prime}\leq t$} \big\}  = {\tiny \big(     v_1 }   ,  \textit{Decision rule as a funciton of $t$}     {\tiny   \big)} , \end{align*}
   
   \begin{align*} \underset{t \in \textbf{R}}{\bigcup} \textbf{T}_t  , \end{align*}
   
   \begin{align*}          \bigg\{  { \big( }  \mathscr{P}^{1,t}_{\mathrm{in}} , \mathscr{P}^{2,t}_{\mathrm{in}} ,  \big( \mathscr{P}^{\prime} \big)^{1,t}_{\mathrm{in}} , \big( \mathscr{P}^{\prime} \big)^{2,t}_{\mathrm{in}} {\big)} ,  { \big( }  \mathscr{P}^{1,t}_{\mathrm{out}} , \mathscr{P}^{2,t}_{\mathrm{out}} ,  \big( \mathscr{P}^{\prime} \big)^{1,t}_{\mathrm{out}} , \big( \mathscr{P}^{\prime} \big)^{2,t}_{\mathrm{out}} {\big)}   \bigg\}      , 
\end{align*}

  \begin{align*}      {\tiny \big(} \mathscr{F}^{\mathrm{in}}_t ,  \mathscr{F}^{\mathrm{out}}_t {\tiny\big) }             , 
\end{align*} 

}

\noindent corresponding to a decision tree, the decision tree superset, inner and outer petals of flower domains dependent upon $t$ that are formed over the union,

{\small 

\begin{align*}
\mathscr{F}^{\mathrm{in}}_t  \equiv      \big\{  \mathscr{P}^{1,t}_{\mathrm{in}}   \cup   \mathscr{P}^{2,t}_{\mathrm{in}}   \big\}        \cup  \big\{  \big(  \mathscr{P}^{\prime} \big)^{1,t}_{\mathrm{in}}   \cup   \big(  \mathscr{P}^{\prime} \big)^{2,t}_{\mathrm{in}}  \big\}        , \\ \\  \mathscr{F}^{\mathrm{out}}_t  \equiv  \big\{  \mathscr{P}^{1,t}_{\mathrm{out}}   \cup   \mathscr{P}^{2,t}_{\mathrm{out}}   \big\}        \cup  \big\{  \big(  \mathscr{P}^{\prime} \big)^{1,t}_{\mathrm{out}}   \cup   \big(  \mathscr{P}^{\prime} \big)^{2,t}_{\mathrm{out}}  \big\}          , 
\end{align*}

}

\noindent of petals where denote boundary conditions for which,

{\small

\begin{align*}
\big\{  \mathscr{P}^{1,t}_{\mathrm{in}}     \overset{+}{\longleftrightarrow}  \mathscr{P}^{1,t}_{\mathrm{out}}  \big\} \equiv     \big\{  \mathscr{P}^{1}_{\mathrm{in}}     \overset{+}{\longleftrightarrow}  \mathscr{P}^{1}_{\mathrm{out}}  \big\}   , \end{align*}

\begin{align*}  \big\{ \big(  \mathscr{P}^{\prime} \big)^{1,t}_{\mathrm{in}}     \overset{-,*}{\longleftrightarrow}  \big( \mathscr{P}^{\prime} \big)^{1,t}_{\mathrm{out}}  \big\} \equiv       \big\{ \big(  \mathscr{P}^{\prime} \big)^{1}_{\mathrm{in}}     \overset{-,*}{\longleftrightarrow}  \big( \mathscr{P}^{\prime} \big)^{1}_{\mathrm{out}}  \big\}    , \end{align*}

\begin{align*}    \big\{  \mathscr{P}^{2,t}_{\mathrm{in}}     \overset{+}{\longleftrightarrow}  \mathscr{P}^{2,t}_{\mathrm{out}}  \big\} \equiv     \big\{  \mathscr{P}^{1}_{\mathrm{in}}     \overset{+}{\longleftrightarrow}  \mathscr{P}^{2}_{\mathrm{out}}  \big\}   , \end{align*}

\begin{align*}  \big\{ \big(  \mathscr{P}^{\prime} \big)^{2,t}_{\mathrm{in}}     \overset{-,*}{\longleftrightarrow}  \big( \mathscr{P}^{\prime} \big)^{2,t}_{\mathrm{out}}  \big\} \equiv       \big\{ \big(  \mathscr{P}^{\prime} \big)^{2}_{\mathrm{in}}     \overset{-,*}{\longleftrightarrow}  \big( \mathscr{P}^{\prime} \big)^{2}_{\mathrm{out}}  \big\}      ,
\end{align*}

}

\noindent over the inner and outer flower domain ${\tiny \big(} \mathscr{F}^{\mathrm{in}}_t ,  \mathscr{F}^{\mathrm{out}}_t {\tiny\big) }$, respectively. Straightforwardly given the above construction of the inner and outer flower domains one introduces the respective connectivity events,

{\small

\begin{align*}
\big\{  \mathscr{P}^{1,t}_{\mathrm{in}}     \overset{+}{\longleftrightarrow}  \mathscr{P}^{2,t}_{\mathrm{in}}  \big\} \equiv        \big\{   \mathscr{P}^{1}_{\mathrm{in}}     \overset{+}{\longleftrightarrow}  \mathscr{P}^{2}_{\mathrm{in}}    \big\}   , \end{align*}

\begin{align*}  \big\{ \big(  \mathscr{P}^{\prime} \big)^{1,t}_{\mathrm{in}}     \overset{-,*}{\longleftrightarrow}  \big( \mathscr{P}^{\prime} \big)^{2,t}_{\mathrm{in}}  \big\} \equiv        \big\{  \big(  \mathscr{P}^{\prime} \big)^{1}_{\mathrm{in}}     \overset{-,*}{\longleftrightarrow}  \big( \mathscr{P}^{\prime} \big)^{2}_{\mathrm{in}}    \big\}   , \end{align*}

\begin{align*}      \big\{  \mathscr{P}^{1,t}_{\mathrm{out}}     \overset{+}{\longleftrightarrow}  \mathscr{P}^{2,t}_{\mathrm{out}}  \big\} \equiv        \big\{   \mathscr{P}^{1}_{\mathrm{out}}     \overset{+}{\longleftrightarrow}  \mathscr{P}^{2}_{\mathrm{out}}    \big\}   , \end{align*}

\begin{align*} \big\{ \big(  \mathscr{P}^{\prime} \big)^{1,t}_{\mathrm{out}}     \overset{-,*}{\longleftrightarrow}  \big( \mathscr{P}^{\prime} \big)^{2,t}_{\mathrm{out}}  \big\} \equiv        \big\{  \big(  \mathscr{P}^{\prime} \big)^{1}_{\mathrm{out}}     \overset{-,*}{\longleftrightarrow}  \big( \mathscr{P}^{\prime} \big)^{2}_{\mathrm{out}}    \big\}   ,
\end{align*}

}

\noindent between primal and dual petals of $\mathscr{F}^{\mathrm{in}}_t$ and $\mathscr{F}^{\mathrm{out}}_t$.
 
\bigskip

\noindent \textbf{Definition} \textit{25} (\textit{time-dependent influence terms in the OSSS inequality for dependent percolation models given graphical representations of the form indicated above in addition to the left and right time-dependent boundaries of the critical window from the Alves-Amir-Baldassso-Teixeira framework}, [35]). Define, [1],

{\small

\begin{align*}
 \mathrm{Inf}_t \equiv \big\{ \textit{Influence term from the OSSS inequality given a choice of the thinned graphical representation $\mu^{\prime}$}  \\   \textit{from the action of $\lambda$ up to time $t$}  \big\}  =  \mathrm{Inf}_i {\tiny \big( f  \big| \lambda , t  \big) } \equiv   \textbf{P}_t  \big[                    {\tiny \big\{ }  {\tiny f \big(   \omega_1 {\tiny \big( } t {\tiny \big) }      , \cdots ,   \omega_i {\tiny \big( } t {\tiny \big) }  , \omega_{i+1}   {\tiny \big( } t {\tiny \big) }   , \cdots ,     \omega {\tiny \big( } t {\tiny \big) }      \big) } \\ {\tiny    \neq     f \big(  \omega_1  {\tiny \big( } t {\tiny \big) }      , \cdots ,  -   \omega_i {\tiny \big( } t {\tiny \big) }  , \omega_{i+1}  {\tiny \big( } t {\tiny \big) }    , \cdots ,     \omega   {\tiny \big( } t {\tiny \big) }      \big)   }   {\tiny  \big\}   }            \big]   , \end{align*}
 
 \begin{align*} t_+ \equiv            {\mathrm{inf}}   \big\{ t \in \textbf{R}_{+} : \textbf{P}_t \big[ \mathcal{C} {\tiny \big( } 3 n , n {\tiny \big) } \big]     > 1 - c_{10} \textit{ for some $n \geq 1$}     \big\}       \equiv   {\mathrm{sup}}   \big\{ t \in \textbf{R}_{+} : \textbf{P}_t \big[ \mathcal{C}^*  {\tiny \big( } 3 n , n {\tiny \big) } \big]     \geq  c_{10} \end{align*}

 \begin{align*} \textit{ for some $n \geq 1$}     \big\}       , \end{align*}
 
 \begin{align*}    t_- \equiv    {\mathrm{sup}}   \big\{ t \in \textbf{R}_{+} : \textbf{P}_t \big[ \mathcal{C}^*  {\tiny \big( } 3 n , n {\tiny \big) } \big]     > 1 -   c_{10} \textit{ for some $n \geq 1$}     \big\}        =    {\mathrm{inf}}   \big\{ t \in \textbf{R}_{+} : \textbf{P}_t \big[ \mathcal{C}  {\tiny \big( } 3 n , n {\tiny \big) } \big]     \geq     c_{10} \end{align*}

 \begin{align*}   \textit{ for some $n \geq 1$}     \big\}       , 
\end{align*}

}

\noindent corresponding to the time-dependent influence term, $t_+$ and $t_-$ (ie, the left and right boundaries of the interval of the critical window ${\tiny \big[ t_- , t_+ \big]}$, akin to the quantities which can be associated with Glauber dynamics of the Ising model), respectively. Equipped with a modification to the standard OSSS inequality, with,

{\small \begin{align*}
  \mathrm{Var} {\tiny \big( f \big| \mu^{\prime} \big)} \leq \underset{1 \leq i \leq n}{\sum} \delta_i {\tiny \big( \mathcal{A} \big| \mu^{\prime}\big) } \cdot \mathrm{Inf}_i {\tiny \big( f \big| \mu^{\prime} \big) } \leq {\tiny \underset{x \in \textbf{Z}^2 }{\sum}  \mathrm{Inf}_{\rho} \big[ {\tiny x , F \big| \mu^{\prime}}  \big] \cdot \delta_{\rho}  {\tiny \big[  A , x  , \mu^{\prime}  \big]}  + \underset{1 \leq i \leq n }{\sum}    \mathrm{Inf}_{\rho}  \big[ {\tiny i , F \big| \mu^{\prime}}  \big]          } \\ \times  \delta_{\rho} {\tiny \big[  A , i , \mu^{\prime}  \big]}    , 
\end{align*} } 

\noindent conditionally upon $\mu^{\prime}$ for test functions of the form,

{\small \begin{align*}
  f \equiv  \textbf{1} \bigg\{ {\tiny \big\{\sigma_{\rho,0} \big( x \big)  }        {\tiny \big\}}_{x \in \textbf{Z}^2}, {\tiny \big\{ D_i \big\}_{i \geq 0} } , \mu^{\prime}   \bigg\}  , 
\end{align*} } 

\noindent and the revealment and influence functions,

{\small

\begin{align*}
  \delta_i {\tiny \big( \mathcal{A} \big) }  \equiv \textbf{P} \big[      {\tiny \big\{ X_j = i  \big\}    }  \text{ for some ${\tiny j \leq T}$}              \big]  ,  
\end{align*}

\begin{align*}
    \mathrm{Inf}_i {\tiny \big( f   \big) } \equiv   \textbf{P} \big[                    {\tiny \big\{ }  {\tiny f \big(   \omega_1       , \cdots ,   \omega_i  , \omega_{i+1}     , \cdots ,     \omega      \big)      \neq     f \big(  \omega_1       , \cdots ,  -   \omega_i  , \omega_{i+1}     , \cdots ,     \omega        \big)   }   {\tiny  \big\}   }            \big]    , 
\end{align*}

} 

\noindent respectively, for a randomized algorithm $\mathscr{A}$, the above time-dependent quantities of the critical window for the dynamical elliptic percolation model under the bootstrap are used to establish several quantitative observations from the correspondence, [1], 

{\small

\begin{align*}
 E_1 {\tiny \big(} \mu^{\prime} {\tiny \big)} \equiv  \bigg\{ \mu^{\prime} :           \mathcal{B} {\tiny \big(} x {\tiny \big)} \subset B    \big(  x ,     \lceil  \alpha \cdot \mathrm{log} n \big/ \mathrm{log} \mathrm{log} n            \rceil   \big)  , \mu^{\prime} \big(         \partial B \big(        x ,     \lceil  \alpha \cdot \mathrm{log} n \big/ \mathrm{log} \mathrm{log} n            \rceil      \big)  \times {\tiny \big[}  0 , \tau {\tiny \big]} \times {\tiny \big[} 0 , 1 {\tiny \big]}    \big)          \end{align*}

   \begin{align*}    \leq \mathrm{log} \text{ } n^{\chi}             \bigg\} \overset{(\mathrm{Aizenman-Grimmett})}{\Longleftrightarrow}
   \bigg\{ \mu^{\prime} :     \mathcal{B} {\tiny \big(} x {\tiny \big)} \subset B    \big(  x ,     \lceil  \alpha \cdot \mathrm{log} n \big/ \mathrm{log} \mathrm{log} n            \rceil   \big) ,    {\tiny \big|}   J_x {\tiny \big(} l {\tiny \big)}      {\tiny \big|} \leq \mathrm{log} \text{ } n^{\chi} \text{ } \textit{for }         \end{align*}

  \begin{align*}     l \equiv     \lceil  \alpha \cdot \mathrm{log} n \big/ \mathrm{log} \mathrm{log} n            \rceil   - 1 ,     \lceil  \alpha \cdot \mathrm{log} n \big/ \mathrm{log} \mathrm{log} n            \rceil ,    \lceil  \alpha \cdot \mathrm{log} n \big/ \mathrm{log} \mathrm{log} n            \rceil    +  1         \bigg\} \equiv  E_2 {\tiny \big(} \mu^{\prime} {\tiny \big)}    , 
\end{align*}

}

\noindent between 'good' arm events that are independent, and dependent, on Poisson distributed times, where,

{\small

\begin{align*}
   J_x {\tiny \big(} l {\tiny \big)} \equiv   \big\{ j \in \textbf{N} : {\tiny \big(}  X_j , T_j {\tiny \big)} \in \partial B {\tiny \big(} x , l {\tiny \big)} \times {\tiny \big[}  0 , \tau {\tiny \big]} \big\}                                     , \end{align*}
   \begin{align*} \mathcal{B} {\tiny \big(} x {\tiny \big)} \equiv  {\tiny \big\{} y :   y \overset{\tau,k}{\rightarrow} x   {\tiny \big\} }     , \end{align*}
   \begin{align*}  B    \big(  x ,     \lceil  \alpha \cdot \mathrm{log} n \big/ \mathrm{log} \mathrm{log} n            \rceil   \big) \equiv        \big\{ \textit{Ball centered at $x$ with radius $\lceil  \alpha \cdot \mathrm{log} n \big/ \mathrm{log} \mathrm{log} n            \rceil $} \big\}    ,
\end{align*}

}

\noindent which was first introduced for $E_1 {\tiny \big(} \mu^{\prime} {\tiny \big)}$, and subsequently for $E_2 {\tiny \big(} \mu^{\prime} {\tiny \big)}$, given an $\alpha > 0$, for Glauber dynamics of the Ising model and the dynamical elliptic percolation model under the bootstrap, respectively. 

\bigskip

\noindent \textbf{Properties of $\textbf{P}_t {\tiny \big[ \cdot \big]}$} as outlined from a previous work of the author on scaling phenomena, [35]. As does Glauber dynamics of the Ising model, it is important to emphasize that the dynamical elliptic percolation model under the bootstrap also satisfies a similar collection of properties which will also come into play for the statement of the Main Results. Specifically, the bootstrap percolation model satisfies the following properties:

\begin{itemize}
    \item[$\bullet$] (i): \textit{Positive association through the Fortuin-Kestelyn-Ginibre lattice condition (ie, the FKG inequality)}. Fix two increasing events $A,B$ (ie, $A,B \nearrow$ as indicated previously). One has,

    {\small

    \begin{align*}
     \textbf{P}_t {\tiny \big[ A \cap B \big]} \geq  \textbf{P}_t {\tiny \big[ A \big]} \textbf{P}_t {\tiny \big[  B]}  . \\ \tag{FKG} \\  
    \end{align*}
    
    }

\item[$\bullet$] (ii): \textit{Comparison between boundary conditions at fixed $t>0$}. One has the following stochastic domination between boundary conditions of dynamical elliptic percolation under the bootstrap that are all under boundary conditions in which all of the spins are $+$, in comparison to the boundary conditions in which all of the spins are $-$,

    {\small

    \begin{align*}
     \textbf{P}^+_{t} {\tiny \big[ A \big]}  \geq \textbf{P}^-_{t} {\tiny \big[ A \big]} . \\ \tag{$t$-CBC}  \\  
    \end{align*}
    
    }

\item[$\bullet$] (iii): \textit{Monotonicity with respect to time iff the times over which the bootstrap probability measure is supported belong to the rings of a Poissonian clock at which the update rule flips $-$ signs to $+$ signs}. Recall the increasing event introduced with the previous items above. Denote,

 {\small

    \begin{align*}
      \mathscr{T} \equiv       \big\{ t \in \textbf{R} : \textit{the time $t$ is a Poisson distributed variable for some $\lambda >0$} \big\}   , 
    \end{align*}
    
    }

\noindent corresponding to the set of Poisson distributed times at which the update rule $\lambda$ (ie, $\lambda$ flips a site labeled with a $-$ sign to a $+$ sign after which the site is immutable) is activated from which one has,

    {\small

    \begin{align*}
     \textbf{P}^{\xi}_{\mathscr{T} / t} {\tiny \big[     A   \big]} \geq  \textbf{P}^{\xi}_{ t} {\tiny \big[  A   \big]}   , \\ \tag{$t$-MON} \\ 
    \end{align*}
    
    }

\noindent where $\xi \in {\tiny \big\{ 0 , 1 , 0 \big/ 1 \big\}} \equiv {\tiny \big\{ + , - ,} \textit{Mixed} {\tiny\big\}}$.

\end{itemize}

 \subsubsection{Statement of previous results on the derivative of increasing events in addition to the behavior of closely related objects due to the author}

\noindent \textbf{Corollary} (\textit{the derivative of a nondecreasing event for dynamical elliptic percolation under the bootstrap with respect to the intensity $\rho$ after a bootstrap percolation configuration is initialized at inverse temperature $\beta$, and with also respect to the times over which updates dictated by $\lambda$ over '$-1$' sites could possibly occur: \textbf{Corollary} \textit{3.3.1.1} from a previous work of the author on scaling phenomena}, [35]). Fix a nondecreasing event $A {\tiny \big( r \big)} \equiv \mathscr{C} {\tiny \big( \mathscr{D} {\tiny \big( r \big)} , \lambda \big)}$ for some $r>0$, $\rho \in {\tiny \big[ 0 , 1 \big]}$, $t>0$, update rule $\lambda$, $\eta > 0$ and the $\eta$-regular quad $\mathscr{D}$ with four demarcated points $a,b,c,d$ on the boundary. For the influence terms,

{\small

\begin{align*}
  \mathrm{Inf}^{\mathrm{Init}}_t {\tiny \big[ i , A  \big| \mu^{\prime} \big]}  \equiv    \mathrm{Inf} {\tiny \big[ i , A  \big| \mu^{\prime} \big]}    ,  \\ \\      \mathrm{Inf}^{\mathrm{Thinned}}_t {\tiny \big[ x , A  \big| \mu^{\prime} \big]}  \equiv  \mathrm{Inf} {\tiny \big[ x , A  \big| \mu^{\prime} \big]}     , 
\end{align*}

}

\noindent corresponding to the initial influence at a site $i$ and the thinned (ie, homogenized) influence away from $i$ (namely for $x \in V \big\{ {\tiny \big(} \textbf{Z}^2 {\tiny \big)} \backslash i \big\}$, respectively, conditionally upon the existence of the graphical representation $\mu^{\prime}$ there exists the following collection of expressions for the second order mixed derivative of $A$ under $\textbf{P}_{t} {\tiny \big[ \cdot \big]}$:

\begin{itemize}
    \item[$\bullet$] \textit{Less than, or equal to, the characteristic length for $R^{\prime} >R > 0$ so that $1 \leq R^{\prime} \leq \underline{\chi}$}. There exists a $C{\tiny \big( \eta \big)}$ for which one has,

{\small

\begin{align*}
   \frac{\mathrm{d}}{\mathrm{d} t} \bigg\{   \frac{\mathrm{d}}{\mathrm{d} \rho }      \textbf{P}_{t} {\tiny \big[  A \big]}            \bigg\} \equiv        \underset{1 \leq R^{\prime\prime} \leq \underline{\chi}}{\sum}       \frac{\mathrm{d}}{\mathrm{d} t} \bigg\{   \frac{\mathrm{d}}{\mathrm{d} \rho }      \textbf{P}_{t} {\tiny \big[  A {\tiny \big( R^{\prime\prime} \big) } \big]}            \bigg\}         \asymp     R^2 \cdot   \frac{\mathrm{d}}{\mathrm{d} t} \bigg\{    \mathrm{Inf} {\tiny \big[ i , A  \big| \mu^{\prime} \big]}    \bigg\}    +          \underset{i \in V ( \textbf{Z}^2)}{\underset{R \leq R^{\prime} \leq \underline{\chi}}{\sum}}   R^{\prime} \end{align*}

   \begin{align*} \times    \frac{\mathrm{d}}{\mathrm{d} t} \bigg\{   \frac{\mathrm{Inf} {\tiny \big[ R^{\prime}  , A  \big| \mu^{\prime} \big]}  }{\mathrm{Inf} {\tiny \big[ i  , A  \big| \mu^{\prime} \big]}  }      \bigg\}       , 
\end{align*}

}

\noindent from the fact that,

{\small

\begin{align*}
      R^2 \cdot   \frac{\mathrm{d}}{\mathrm{d} t} \bigg\{    \mathrm{Inf} {\tiny \big[ i , A  \big| \mu^{\prime} \big]}    \bigg\}    +          \underset{i \in V ( \textbf{Z}^2)}{\underset{R \leq R^{\prime} \leq \underline{\chi}}{\sum}}   R^{\prime} \cdot  \bigg\{   \frac{ \frac{\mathrm{d}}{\mathrm{d} t}   \mathrm{Inf} {\tiny \big[ R^{\prime}  , A  \big| \mu^{\prime} \big]}  }{ \frac{\mathrm{d}}{\mathrm{d} t}  \mathrm{Inf} {\tiny \big[ i  , A  \big| \mu^{\prime} \big]}  }      \bigg\}   
\end{align*}

\begin{align*}
    \asymp        R^2 \cdot   \frac{\mathrm{d}}{\mathrm{d} t} \bigg\{    \mathrm{Inf} {\tiny \big[ i , A  \big| \mu^{\prime} \big]}    \bigg\}    +          \underset{i \in V ( \textbf{Z}^2)}{\underset{R \leq R^{\prime} \leq \underline{\chi}}{\sum}}   R^{\prime} \cdot  \frac{\mathrm{d}}{\mathrm{d} t} \bigg\{   \frac{\mathrm{Inf} {\tiny \big[ R^{\prime}  , A  \big| \mu^{\prime} \big]}  }{\mathrm{Inf} {\tiny \big[ i  , A  \big| \mu^{\prime} \big]}  }      \bigg\}           . 
\end{align*}

}

 \item[$\bullet$] \textit{Less than or equal to the correlation length for $R^{\prime} >R > 0$ so that $1  <  R^{\prime} \leq \textbf{L}$}. There exists a $C^{\prime}{\tiny \big( \eta \big)}$ for which one has,

 {\small

\begin{align*}
     \frac{\mathrm{d}}{\mathrm{d} t} \bigg\{   \frac{\mathrm{d}}{\mathrm{d} \rho }      \textbf{P}_{t} {\tiny \big[  A \big]}            \bigg\}  \equiv        \underset{1 \leq R^{\prime\prime} \leq \textbf{L}}{\sum}       \frac{\mathrm{d}}{\mathrm{d} t} \bigg\{   \frac{\mathrm{d}}{\mathrm{d} \rho }      \textbf{P}_{t} {\tiny \big[  A {\tiny \big( R^{\prime\prime} \big) } \big]}            \bigg\}           \asymp  R^2 \cdot   \frac{\mathrm{d}}{\mathrm{d} t} \bigg\{      \mathrm{Inf} {\tiny \big[ i , A  \big| \mu^{\prime} \big]} \bigg\}  +          \underset{i \in V ( \textbf{Z}^2)}{\underset{R \leq R^{\prime} <  \underline{\chi}}{\sum}}   R^{\prime} \end{align*}

   \begin{align*} \times    \frac{\mathrm{d}}{\mathrm{d} t} \bigg\{      \frac{\mathrm{Inf} {\tiny \big[ R^{\prime}  , A  \big| \mu^{\prime} \big]}  }{\mathrm{Inf} {\tiny \big[ i  , A  \big| \mu^{\prime} \big]}  }      \bigg\}  \end{align*}

       \begin{align*} +    \underset{i \in V ( \textbf{Z}^2)}{\underset{\underline{\chi}  \leq R^{\prime} \leq \textbf{L}}{\sum}} R^{\prime} \cdot              \frac{\mathrm{d}}{\mathrm{d} t} \bigg\{      \frac{\mathrm{Inf} {\tiny \big[ R^{\prime}  , A  \big| \mu^{\prime} \big]}  }{\mathrm{Inf} {\tiny \big[ i  , A  \big| \mu^{\prime} \big]}  }      \bigg\}      , 
\end{align*}

}

\noindent from the fact that,

{\small

\begin{align*}
    R^2 \cdot   \frac{\mathrm{d}}{\mathrm{d} t} \bigg\{      \mathrm{Inf} {\tiny \big[ i , A  \big| \mu^{\prime} \big]} \bigg\}  +          \underset{i \in V ( \textbf{Z}^2)}{\underset{R \leq R^{\prime} <  \underline{\chi}}{\sum}}   R^{\prime} \cdot   \bigg\{      \frac{ \frac{\mathrm{d}}{\mathrm{d} t}   \mathrm{Inf} {\tiny \big[ R^{\prime}  , A  \big| \mu^{\prime} \big]}  }{ \frac{\mathrm{d}}{\mathrm{d} t}  \mathrm{Inf} {\tiny \big[ i  , A  \big| \mu^{\prime} \big]}  }      \bigg\}  +  \underset{i \in V ( \textbf{Z}^2)}{\underset{\underline{\chi}  \leq R^{\prime} \leq \textbf{L}}{\sum}} R^{\prime} \cdot              \bigg\{      \frac{ \frac{\mathrm{d}}{\mathrm{d} t}  \mathrm{Inf} {\tiny \big[ R^{\prime}  , A  \big| \mu^{\prime} \big]}  }{ \frac{\mathrm{d}}{\mathrm{d} t}  \mathrm{Inf} {\tiny \big[ i  , A  \big| \mu^{\prime} \big]}  }      \bigg\}   
\end{align*}

\begin{align*}
    \asymp  R^2 \cdot   \frac{\mathrm{d}}{\mathrm{d} t} \bigg\{      \mathrm{Inf} {\tiny \big[ i , A  \big| \mu^{\prime} \big]} \bigg\}  +          \underset{i \in V ( \textbf{Z}^2)}{\underset{R \leq R^{\prime} <  \underline{\chi}}{\sum}}   R^{\prime} \cdot   \frac{\mathrm{d}}{\mathrm{d} t} \bigg\{      \frac{\mathrm{Inf} {\tiny \big[ R^{\prime}  , A  \big| \mu^{\prime} \big]}  }{\mathrm{Inf} {\tiny \big[ i  , A  \big| \mu^{\prime} \big]}  }      \bigg\} 
\end{align*}

 \begin{align*} +    \underset{i \in V ( \textbf{Z}^2)}{\underset{\underline{\chi}  \leq R^{\prime} \leq \textbf{L}}{\sum}} R^{\prime} \cdot              \frac{\mathrm{d}}{\mathrm{d} t} \bigg\{      \frac{\mathrm{Inf} {\tiny \big[ R^{\prime}  , A  \big| \mu^{\prime} \big]}  }{\mathrm{Inf} {\tiny \big[ i  , A  \big| \mu^{\prime} \big]}  }      \bigg\}      . 
\end{align*}

}

 \item[$\bullet$] \textit{Strictly above the correlation length for finite $R^{\prime} >R > 0$ under the assumption that there exists $R^{\prime\prime}$ taken sufficiently large so that $R^{\prime\prime} \geq R^{\prime} > \textbf{L}$}. There exists a $C^{\prime\prime}{\tiny \big( \eta \big)}$ for which one has,

 {\small

\begin{align*}
       \frac{\mathrm{d}}{\mathrm{d} t} \bigg\{   \frac{\mathrm{d}}{\mathrm{d} \rho }      \textbf{P}_{t} {\tiny \big[  A \big]}            \bigg\}   \equiv        \underset{1 \leq R^{\prime\prime\prime} \leq R^{\prime\prime}}{\sum}       \frac{\mathrm{d}}{\mathrm{d} t} \bigg\{   \frac{\mathrm{d}}{\mathrm{d} \rho }      \textbf{P}_{t} {\tiny \big[  A {\tiny \big( R^{\prime\prime\prime} \big) } \big]}            \bigg\}            \asymp   R^2 \cdot     \frac{\mathrm{d}}{\mathrm{d} t} \bigg\{         \mathrm{Inf} {\tiny \big[ i , A  \big| \mu^{\prime} \big]}     \bigg\}     +            \underset{i \in V ( \textbf{Z}^2)}{\underset{R \leq R^{\prime} <  \underline{\chi}}{\sum}}   R^{\prime} \end{align*}

       \begin{align*} \times                \frac{\mathrm{d}}{\mathrm{d} t} \bigg\{      \frac{\mathrm{Inf} {\tiny \big[ R^{\prime}  , A  \big| \mu^{\prime} \big]}  }{\mathrm{Inf} {\tiny \big[ i  , A  \big| \mu^{\prime} \big]}  }      \bigg\}      \end{align*}

       \begin{align*} +    \underset{i \in V ( \textbf{Z}^2)}{\underset{\underline{\chi}  \leq R^{\prime} \leq \textbf{L} }{\sum}} R^{\prime} \cdot              \frac{\mathrm{d}}{\mathrm{d} t} \bigg\{      \frac{\mathrm{Inf} {\tiny \big[ R^{\prime}  , A  \big| \mu^{\prime} \big]}  }{\mathrm{Inf} {\tiny \big[ i  , A  \big| \mu^{\prime} \big]}  }      \bigg\}           +   \underset{i \in V ( \textbf{Z}^2 )}{\underset{\textbf{L} < R^{\prime} \leq R^{\prime\prime}}{\sum}}          R^{\prime} \cdot     \frac{\mathrm{d}}{\mathrm{d} t} \bigg\{       {\mathrm{Inf} {\tiny \big[ R^{\prime}  , A  \big| \mu^{\prime} \big]}  } \cdot {\mathrm{Inf} {\tiny \big[ i  , A  \big| \mu^{\prime} \big]}  }                  \bigg\}     ,  
\end{align*}

}

\noindent from the fact that,

{\small

\begin{align*}
     R^2 \cdot     \frac{\mathrm{d}}{\mathrm{d} t} \bigg\{         \mathrm{Inf} {\tiny \big[ i , A  \big| \mu^{\prime} \big]}     \bigg\}     +            \underset{i \in V ( \textbf{Z}^2)}{\underset{R \leq R^{\prime} <  \underline{\chi}}{\sum}}   R^{\prime} \cdot    \bigg\{      \frac{ \frac{\mathrm{d}}{\mathrm{d} t}  \mathrm{Inf} {\tiny \big[ R^{\prime}  , A  \big| \mu^{\prime} \big]}  }{ \frac{\mathrm{d}}{\mathrm{d} t}  \mathrm{Inf} {\tiny \big[ i  , A  \big| \mu^{\prime} \big]}  }      \bigg\}     
\end{align*}

\begin{align*}
    +    \underset{i \in V ( \textbf{Z}^2)}{\underset{\underline{\chi}  \leq R^{\prime} \leq \textbf{L} }{\sum}} R^{\prime} \cdot             \bigg\{      \frac{ \frac{\mathrm{d}}{\mathrm{d} t}  \mathrm{Inf} {\tiny \big[ R^{\prime}  , A  \big| \mu^{\prime} \big]}  }{ \frac{\mathrm{d}}{\mathrm{d} t}  \mathrm{Inf} {\tiny \big[ i  , A  \big| \mu^{\prime} \big]}  }      \bigg\}           +   \underset{i \in V ( \textbf{Z}^2 )}{\underset{\textbf{L} < R^{\prime} \leq R^{\prime\prime}}{\sum}}          R^{\prime} \cdot     \frac{\mathrm{d}}{\mathrm{d} t} \bigg\{       {\mathrm{Inf} {\tiny \big[ R^{\prime}  , A  \big| \mu^{\prime} \big]}  } \bigg\} \cdot  \frac{\mathrm{d}}{\mathrm{d} t}  \bigg\{ {\mathrm{Inf} {\tiny \big[ i  , A  \big| \mu^{\prime} \big]}  }                  \bigg\} 
\end{align*}

\begin{align*}
    \asymp  R^2 \cdot     \frac{\mathrm{d}}{\mathrm{d} t} \bigg\{         \mathrm{Inf} {\tiny \big[ i , A  \big| \mu^{\prime} \big]}     \bigg\}     +            \underset{i \in V ( \textbf{Z}^2)}{\underset{R \leq R^{\prime} <  \underline{\chi}}{\sum}}   R^{\prime} \cdot   \frac{\mathrm{d}}{\mathrm{d} t} \bigg\{      \frac{\mathrm{Inf} {\tiny \big[ R^{\prime}  , A  \big| \mu^{\prime} \big]}  }{\mathrm{Inf} {\tiny \big[ i  , A  \big| \mu^{\prime} \big]}  }      \bigg\}     
\end{align*}

\begin{align*}
     +    \underset{i \in V ( \textbf{Z}^2)}{\underset{\underline{\chi}  \leq R^{\prime} \leq \textbf{L} }{\sum}} R^{\prime} \cdot              \frac{\mathrm{d}}{\mathrm{d} t} \bigg\{      \frac{\mathrm{Inf} {\tiny \big[ R^{\prime}  , A  \big| \mu^{\prime} \big]}  }{\mathrm{Inf} {\tiny \big[ i  , A  \big| \mu^{\prime} \big]}  }      \bigg\}           +   \underset{i \in V ( \textbf{Z}^2 )}{\underset{\textbf{L} < R^{\prime} \leq R^{\prime\prime}}{\sum}}          R^{\prime} \cdot     \frac{\mathrm{d}}{\mathrm{d} t} \bigg\{       {\mathrm{Inf} {\tiny \big[ R^{\prime}  , A  \big| \mu^{\prime} \big]}  } \cdot {\mathrm{Inf} {\tiny \big[ i  , A  \big| \mu^{\prime} \big]}  }                  \bigg\}  . 
\end{align*}

}

\end{itemize}

\noindent \textbf{Proposition} (\textit{up to constants estimates for the derivative of an increasing event in terms of the homogenized influence terms: \textbf{Proposition} \textit{3.3.1.1} from a previous work of the author on scaling phenomena}, [35]). Recall the event $A$ introduced in the previous item above. In addition to this crossing event, denote the alternating arm event,

 {\small
 
 \begin{align*}
    A_{\sigma} {\tiny \big( r , R , \lambda \big)} \equiv \big\{ \textit{There exists a bootstrap percolation configuration that is measurable wrt $\textbf{P}_t {\tiny \big[ \cdot \big]}$ so that} \\ \textit{$+$ and $-$ arms emanating from $\partial \Lambda_r$ not only intersect $\partial \Lambda_R$, but also alternate between} \\ \textit{$+$ and $-$ connected components}         \big\}      ,
 \end{align*}

 }

\noindent of $+$ and $-$ arms given a \textit{pattern} $\sigma$ (ie, $\sigma \equiv + - + - \cdots$ consists of finitely many $+$ and $-$ alternating arms, with special cases of the pattern $\sigma_{+-}$ and $\sigma_{-+}$ denoting two alternating arms that are $+$ and $-$, and $-$ and $+$, respectively). For two such crossing events one has:

{\small \begin{itemize}
\item[$\bullet$] \textit{Less than, or equal to, the characteristic length for $R^{\prime} > R > 0$ so that $1 \leq R^{\prime} \leq \underline{\chi}$}. Recall $C {\tiny \big( \eta \big)}$ provided in the first statement of the previous result. There exists $C^{\prime}_1  {\tiny \big( \eta \big)} \neq C^{\prime}_2  {\tiny \big( \eta \big)} \neq C {\tiny \big( \eta \big)}$, in addition to $C^{\prime}_1  {\tiny \big( \eta , \sigma \big)} \neq C^{\prime}_2  {\tiny \big( \eta , \sigma \big)} $ for which:

\begin{itemize}

\item[$\bullet$] \textbf{(i)}:

   {\small
   
   \begin{align*}
  C^{\prime}_1 {\tiny \big( \eta \big)}  \bigg(       R^2 \cdot   \frac{\mathrm{d}}{\mathrm{d} t} \bigg\{    \mathrm{Inf} {\tiny \big[ i , A  \big| \mu^{\prime} \big]}    \bigg\}    +          \underset{i \in V ( \textbf{Z}^2)}{\underset{R \leq R^{\prime} \leq \underline{\chi}}{\sum}}   R^{\prime} \cdot  \frac{\mathrm{d}}{\mathrm{d} t} \bigg\{   \frac{\mathrm{Inf} {\tiny \big[ R^{\prime}  , A  \big| \mu^{\prime} \big]}  }{\mathrm{Inf} {\tiny \big[ i  , A  \big| \mu^{\prime} \big]}  }      \bigg\}      \bigg)    \end{align*}

  \begin{align*}     \leq       \underset{1 \leq R^{\prime\prime} \leq \underline{\chi}}{\sum}       \frac{\mathrm{d}}{\mathrm{d} t} \bigg\{   \frac{\mathrm{d}}{\mathrm{d} \rho }      \textbf{P}_{t} {\tiny \big[  A {\tiny \big( R^{\prime\prime} \big) } \big]}            \bigg\} \leq C^{\prime}_2 {\tiny \big( \eta \big)} \bigg(        \underset{i \in V ( \textbf{Z}^2)}{\underset{1 \leq i \leq R}{\sum}}   i \cdot   \frac{\mathrm{d}}{\mathrm{d} t} \bigg\{    \mathrm{Inf} {\tiny \big[ i , A  \big| \mu^{\prime} \big]}    \bigg\}    +          \underset{i \in V ( \textbf{Z}^2)}{\underset{R \leq R^{\prime} \leq \underline{\chi}}{\sum}}   R^{\prime} \end{align*}

  \begin{align*} \times  \frac{\mathrm{d}}{\mathrm{d} t} \bigg\{   \frac{\mathrm{Inf} {\tiny \big[ R^{\prime}  , A  \big| \mu^{\prime} \big]}  }{\mathrm{Inf} {\tiny \big[ i  , A  \big| \mu^{\prime} \big]}  }      \bigg\}           \bigg)      .  
   \end{align*}

   }

\item[$\bullet$] \textbf{(ii)}: An estimate of the above form holds upon replacing,

{\small

\begin{align*}
  C^{\prime}_1 {\tiny \big( \eta \big)} \longleftrightarrow   C^{\prime}_1 {\tiny \big( \eta , \sigma  \big)}  , \\  C^{\prime}_2 {\tiny \big( \eta \big)} \longleftrightarrow  C^{\prime}_2 {\tiny \big( \eta , \sigma  \big)}   , \end{align*}

 \begin{align*} \underset{1 \leq R^{\prime\prime} \leq \underline{\chi}}{\sum}     \frac{\mathrm{d}}{\mathrm{d} t} \bigg\{   \frac{\mathrm{d}}{\mathrm{d} \rho }      \textbf{P}_{t} {\tiny \big[  A {\tiny \big( R^{\prime\prime} \big) } \big]}            \bigg\} \longleftrightarrow  \frac{\mathrm{d}}{\mathrm{d} t} \bigg\{   \frac{\mathrm{d}}{\mathrm{d} \rho }   \mathrm{log}   \textbf{P}_{t} {\tiny \big[  A_{\sigma} {\tiny \big( r, \underline{\chi} , \lambda  \big) } \big]}            \bigg\}  . 
\end{align*} 

}

\end{itemize}

\item[$\bullet$] \textit{Less than or equal to the correlation length for $R^{\prime} >R > 0$ so that $1  <  R^{\prime} \leq \textbf{L}$}. Recall $C^{\prime} {\tiny \big( \eta \big)}$ provided in the second statement of the previous result. There exists $C^{\prime}_3 {\tiny \big( \eta \big)} \neq C^{\prime}_4 {\tiny \big( \eta \big)} \neq C^{\prime} {\tiny \big( \eta \big)}$, in addition to $C^{\prime}_3  {\tiny \big( \eta , \sigma \big)} \neq C^{\prime}_4  {\tiny \big( \eta , \sigma \big)} $ for which,

\begin{itemize}

\item[$\bullet$] \textbf{(i)}: 

{\small

\begin{align*}
 C^{\prime}_3  {\tiny \big( \eta \big)}  \bigg(       R^2 \cdot   \frac{\mathrm{d}}{\mathrm{d} t} \bigg\{      \mathrm{Inf} {\tiny \big[ i , A  \big| \mu^{\prime} \big]} \bigg\}  +          \underset{i \in V ( \textbf{Z}^2)}{\underset{R \leq R^{\prime} <  \underline{\chi}}{\sum}}   R^{\prime} \cdot   \frac{\mathrm{d}}{\mathrm{d} t} \bigg\{      \frac{\mathrm{Inf} {\tiny \big[ R^{\prime}  , A  \big| \mu^{\prime} \big]}  }{\mathrm{Inf} {\tiny \big[ i  , A  \big| \mu^{\prime} \big]}  }      \bigg\}   +          \underset{i \in V ( \textbf{Z}^2)}{\underset{\underline{\chi}  \leq R^{\prime} \leq \textbf{L}}{\sum}} R^{\prime} \end{align*}

 \begin{align*} \times \frac{\mathrm{d}}{\mathrm{d} t} \bigg\{      \frac{\mathrm{Inf} {\tiny \big[ R^{\prime}  , A  \big| \mu^{\prime} \big]}  }{\mathrm{Inf} {\tiny \big[ i  , A  \big| \mu^{\prime} \big]}  }      \bigg\}       \bigg) \end{align*}

  \begin{align*}    \leq  \underset{1 \leq R^{\prime\prime} \leq \textbf{L}}{\sum}       \frac{\mathrm{d}}{\mathrm{d} t} \bigg\{   \frac{\mathrm{d}}{\mathrm{d} \rho }      \textbf{P}_{t} {\tiny \big[  A {\tiny \big( R^{\prime\prime} \big) } \big]}            \bigg\}           \leq  C^{\prime}_4  {\tiny \big( \eta \big)} \bigg(   \underset{i \in V ( \textbf{Z}^2)}{\underset{1 \leq i \leq R}{\sum}}   i \cdot   \frac{\mathrm{d}}{\mathrm{d} t} \bigg\{    \mathrm{Inf} {\tiny \big[ i , A  \big| \mu^{\prime} \big]}    \bigg\}       +     \underset{i \in V ( \textbf{Z}^2)}{\underset{R \leq R^{\prime} <  \underline{\chi}}{\sum}}   R^{\prime}  \end{align*}

 \begin{align*} \times    \frac{\mathrm{d}}{\mathrm{d} t} \bigg\{      \frac{\mathrm{Inf} {\tiny \big[ R^{\prime}  , A  \big| \mu^{\prime} \big]}  }{\mathrm{Inf} {\tiny \big[ i  , A  \big| \mu^{\prime} \big]}  }      \bigg\}    +          \underset{i \in V ( \textbf{Z}^2)}{\underset{\underline{\chi}  \leq R^{\prime} \leq \textbf{L}}{\sum}} R^{\prime} \cdot              \frac{\mathrm{d}}{\mathrm{d} t} \bigg\{      \frac{\mathrm{Inf} {\tiny \big[ R^{\prime}  , A  \big| \mu^{\prime} \big]}  }{\mathrm{Inf} {\tiny \big[ i  , A  \big| \mu^{\prime} \big]}  }      \bigg\}    \bigg)     , 
\end{align*}

}

\noindent from the fact that an up to constants estimate of a similar form to the one provided in \textbf{Corollary} above holds for the above up to constants estimate.

\bigskip

\item[$\bullet$] \textbf{(ii)}: An estimate of the above form holds upon replacing,

{\small

\begin{align*}
   C^{\prime}_3 {\tiny \big( \eta \big)} \longleftrightarrow   C^{\prime}_3 {\tiny \big( \eta , \sigma  \big)}  , \\  C^{\prime}_4 {\tiny \big( \eta \big)} \longleftrightarrow  C^{\prime}_4 {\tiny \big( \eta , \sigma  \big)}   , \end{align*}

 \begin{align*}  \underset{1 \leq R^{\prime\prime} \leq \textbf{L}}{\sum}    \frac{\mathrm{d}}{\mathrm{d} t} \bigg\{   \frac{\mathrm{d}}{\mathrm{d} \rho }      \textbf{P}_{t} {\tiny \big[  A {\tiny \big( R^{\prime\prime} \big) } \big]}            \bigg\} \longleftrightarrow  \frac{\mathrm{d}}{\mathrm{d} t} \bigg\{   \frac{\mathrm{d}}{\mathrm{d} \rho }   \mathrm{log}   \textbf{P}_{t} {\tiny \big[  A_{\sigma}} {\tiny \big( r,} \textbf{L} {\tiny , \lambda  \big) } {\tiny \big]  }           \bigg\}  ,  
\end{align*} 

}

\noindent from the fact that an up to constants estimate of a similar form to the one provided in \textbf{Corollary} above holds for the above up to constants estimate.

\end{itemize}

\item[$\bullet$] \textit{Strictly above the correlation length for finite $R^{\prime} >R > 0$ under the assumption that there exists $R^{\prime\prime}$ taken sufficiently large so that $R^{\prime\prime} \geq R^{\prime} > \textbf{L}$}. Recall $C^{\prime\prime} {\tiny \big( \eta \big)}$ provided in the third statement of the previous result. There exists $C^{\prime}_5 {\tiny \big( \eta \big)} \neq C^{\prime}_6 {\tiny \big( \eta \big)} \neq C^{\prime\prime} {\tiny \big( \eta \big)}$, in addition to $C^{\prime}_5  {\tiny \big( \eta , \sigma \big)} \neq C^{\prime}_6  {\tiny \big( \eta , \sigma \big)} $ for which,

\begin{itemize}

\item[$\bullet$] \textbf{(i)}:

{\small

\begin{align*}
 C^{\prime}_5 {\tiny \big( \eta \big)} \bigg(       R^2 \cdot     \frac{\mathrm{d}}{\mathrm{d} t} \bigg\{         \mathrm{Inf} {\tiny \big[ i , A  \big| \mu^{\prime} \big]}     \bigg\}     +            \underset{i \in V ( \textbf{Z}^2)}{\underset{R \leq R^{\prime} <  \underline{\chi}}{\sum}}   R^{\prime} \cdot   \frac{\mathrm{d}}{\mathrm{d} t} \bigg\{      \frac{\mathrm{Inf} {\tiny \big[ R^{\prime}  , A  \big| \mu^{\prime} \big]}  }{\mathrm{Inf} {\tiny \big[ i  , A  \big| \mu^{\prime} \big]}  }      \bigg\}                +    \underset{i \in V ( \textbf{Z}^2)}{\underset{\underline{\chi}  \leq R^{\prime} \leq \textbf{L} }{\sum}} R^{\prime} \end{align*}

 \begin{align*} \times              \frac{\mathrm{d}}{\mathrm{d} t} \bigg\{      \frac{\mathrm{Inf} {\tiny \big[ R^{\prime}  , A  \big| \mu^{\prime} \big]}  }{\mathrm{Inf} {\tiny \big[ i  , A  \big| \mu^{\prime} \big]}  }      \bigg\}   \end{align*}
 
 \begin{align*} +   \underset{i \in V ( \textbf{Z}^2 )}{\underset{\textbf{L} < R^{\prime} \leq R^{\prime\prime}}{\sum}}          R^{\prime} \cdot     \frac{\mathrm{d}}{\mathrm{d} t} \bigg\{       {\mathrm{Inf} {\tiny \big[ R^{\prime}  , A  \big| \mu^{\prime} \big]}  } \cdot {\mathrm{Inf} {\tiny \big[ i  , A  \big| \mu^{\prime} \big]}  }                  \bigg\}     \bigg)      \leq   \underset{1 \leq R^{\prime\prime\prime} \leq R^{\prime\prime}}{\sum}       \frac{\mathrm{d}}{\mathrm{d} t} \bigg\{   \frac{\mathrm{d}}{\mathrm{d} \rho }      \textbf{P}_{t} {\tiny \big[  A {\tiny \big( R^{\prime\prime\prime} \big) } \big]}            \bigg\}  \end{align*}
 
 \begin{align*}   \leq  C^{\prime}_6 {\tiny \big( \eta \big)} \bigg(    \underset{i \in V ( \textbf{Z}^2)}{\underset{1 \leq i \leq R}{\sum}}   i \cdot   \frac{\mathrm{d}}{\mathrm{d} t} \bigg\{    \mathrm{Inf} {\tiny \big[ i , A  \big| \mu^{\prime} \big]}    \bigg\}   +               \underset{i \in V ( \textbf{Z}^2)}{\underset{R \leq R^{\prime} <  \underline{\chi}}{\sum}}   R^{\prime} \cdot   \frac{\mathrm{d}}{\mathrm{d} t} \bigg\{      \frac{\mathrm{Inf} {\tiny \big[ R^{\prime}  , A  \big| \mu^{\prime} \big]}  }{\mathrm{Inf} {\tiny \big[ i  , A  \big| \mu^{\prime} \big]}  }      \bigg\}                +    \underset{i \in V ( \textbf{Z}^2)}{\underset{\underline{\chi}  \leq R^{\prime} \leq \textbf{L} }{\sum}} R^{\prime} \end{align*}

 \begin{align*}                                         \times                          \frac{\mathrm{d}}{\mathrm{d} t} \bigg\{      \frac{\mathrm{Inf} {\tiny \big[ R^{\prime}  , A  \big| \mu^{\prime} \big]}  }{\mathrm{Inf} {\tiny \big[ i  , A  \big| \mu^{\prime} \big]}  }      \bigg\}     +   \underset{i \in V ( \textbf{Z}^2 )}{\underset{\textbf{L} < R^{\prime} \leq R^{\prime\prime}}{\sum}}          R^{\prime} \cdot     \frac{\mathrm{d}}{\mathrm{d} t} \bigg\{       {\mathrm{Inf} {\tiny \big[ R^{\prime}  , A  \big| \mu^{\prime} \big]}  }  \end{align*}

  \begin{align*}  \times  {\mathrm{Inf} {\tiny \big[ i  , A  \big| \mu^{\prime} \big]}  }                  \bigg\}                     \bigg)     , 
\end{align*}

}

\noindent from the fact that an up to constants estimate of a similar form to the one provided in \textbf{Corollary} above holds for the above up to constants estimate.

\item[$\bullet$] \textbf{(ii)}: An estimate of the above form holds upon replacing,

{\small

\begin{align*}
  C^{\prime}_5 {\tiny \big( \eta \big)} \longleftrightarrow   C^{\prime}_5 {\tiny \big( \eta , \sigma  \big)}  , \\  C^{\prime}_6 {\tiny \big( \eta \big)} \longleftrightarrow  C^{\prime}_6 {\tiny \big( \eta , \sigma  \big)}   , \end{align*}

 \begin{align*}  \underset{1 \leq R^{\prime\prime\prime} \leq R^{\prime\prime}}{\sum}    \frac{\mathrm{d}}{\mathrm{d} t} \bigg\{   \frac{\mathrm{d}}{\mathrm{d} \rho }      \textbf{P}_{t} {\tiny \big[  A {\tiny \big( R^{\prime\prime} \big) } \big]}            \bigg\} \longleftrightarrow  \frac{\mathrm{d}}{\mathrm{d} t} \bigg\{   \frac{\mathrm{d}}{\mathrm{d} \rho }   \mathrm{log}   \textbf{P}_{t} {\tiny \big[  A_{\sigma} {\tiny \big( r, R^{\prime\prime} , \lambda  \big) } \big]}            \bigg\} ,  
\end{align*} 

}

\noindent from the fact that an up to constants estimate of a similar form to the one provided in \textbf{Corollary} above holds for the above up to constants estimate.

\end{itemize}

\end{itemize} }

\bigskip

\noindent \textbf{Proposition} (\textit{up to constants estimates of the derivative of the natural logarithm of the covariance underlying the dynamical elliptic percolation model under the bootstrap: \textbf{Proposition} \textit{3.3.1.2} from a previous work of the author on scaling phenomena}, [35]). Fix the constants $C^{\prime\prime}_1, C^{\prime\prime}_2$, $C^{\prime\prime\prime}_1, C^{\prime\prime\prime}_2$, $C^{\prime\prime\prime\prime}_1, C^{\prime\prime\prime\prime}_2$. For two respective spins $\sigma_{\rho,x_1 } {\tiny \big( t  \big)}$, $\sigma_{\rho,x_2 } {\tiny \big( t  \big)}$ at the sites $x_1 \neq x_2 \in V {\tiny \big(} \textbf{Z}^2 {\tiny \big)}$ the time-dependent covariance function exhibits the following three possible behaviors:

{\small \begin{itemize}
\item[$\bullet$] \textit{Less than, or equal to, the characteristic length for $R^{\prime} > R > 0$ so that $1 \leq R^{\prime} \leq \underline{\chi}$}. One has that,

{\small

\begin{align*}
   C^{\prime\prime}_1             \bigg(     \underset{i \in V ( \textbf{Z}^2)}{\underset{1 \leq i \leq R}{\sum}}   i \cdot   \frac{\mathrm{d}}{\mathrm{d} t} \bigg\{    \mathrm{Inf} {\tiny \big[ i , A  \big| \mu^{\prime} \big]}    \bigg\}    +          \underset{i \in V ( \textbf{Z}^2)}{\underset{R \leq R^{\prime} \leq \underline{\chi}}{\sum}}   R^{\prime} \cdot  \frac{\mathrm{d}}{\mathrm{d} t} \bigg\{   \frac{\mathrm{Inf} {\tiny \big[ R^{\prime}  , A  \big| \mu^{\prime} \big]}  }{\mathrm{Inf} {\tiny \big[ i  , A  \big| \mu^{\prime} \big]}  }      \bigg\}     \bigg)     \leq    \bigg|        \frac{\mathrm{d}}{\mathrm{d} t} \bigg\{   \frac{\mathrm{d}}{\mathrm{d} \rho }      \mathrm{Cov}_{t} {\tiny \big[    \sigma_{\rho,x_1 } {\tiny \big( t  \big)} } , \cdots \end{align*}

  \begin{align*}   \cdots {\tiny \sigma_{\rho,x_2 } {\tiny \big( t  \big)}      \big]}            \bigg\}          \bigg|      \leq             C^{\prime\prime}_2 \bigg(       \underset{i \in V ( \textbf{Z}^2)}{\underset{1 \leq i \leq R}{\sum}}   i \cdot   \frac{\mathrm{d}}{\mathrm{d} t} \bigg\{    \mathrm{Inf} {\tiny \big[ i , A  \big| \mu^{\prime} \big]}    \bigg\}    +          \underset{i \in V ( \textbf{Z}^2)}{\underset{R \leq R^{\prime} \leq \underline{\chi}}{\sum}}   R^{\prime} \end{align*}

 \begin{align*} \times   \frac{\mathrm{d}}{\mathrm{d} t} \bigg\{   \frac{\mathrm{Inf} {\tiny \big[ R^{\prime}  , A  \big| \mu^{\prime} \big]}  }{\mathrm{Inf} {\tiny \big[ i  , A  \big| \mu^{\prime} \big]}  }      \bigg\}           \bigg)              ,  
\end{align*}

} 

\noindent from the fact that an up to constants estimate of a similar form to the one provided in \textbf{Corollary} above holds for the above up to constants estimate.

  \bigskip

\item[$\bullet$] \textit{Less than or equal to the correlation length for $R^{\prime} >R > 0$ so that $1  <  R^{\prime} \leq \textbf{L}$}. One has that,

{\small

\begin{align*}
   C^{\prime\prime\prime}_1 \bigg(     \underset{i \in V ( \textbf{Z}^2)}{\underset{1 \leq i \leq R}{\sum}}   i \cdot   \frac{\mathrm{d}}{\mathrm{d} t} \bigg\{    \mathrm{Inf} {\tiny \big[ i , A  \big| \mu^{\prime} \big]}    \bigg\}      +     \underset{i \in V ( \textbf{Z}^2)}{\underset{R \leq R^{\prime} <  \underline{\chi}}{\sum}}   R^{\prime} \cdot   \frac{\mathrm{d}}{\mathrm{d} t} \bigg\{      \frac{\mathrm{Inf} {\tiny \big[ R^{\prime}  , A  \big| \mu^{\prime} \big]}  }{\mathrm{Inf} {\tiny \big[ i  , A  \big| \mu^{\prime} \big]}  }      \bigg\}    +          \underset{i \in V ( \textbf{Z}^2)}{\underset{\underline{\chi}  \leq R^{\prime} \leq \textbf{L}}{\sum}} R^{\prime} \end{align*}

 \begin{align*} \times               \frac{\mathrm{d}}{\mathrm{d} t} \bigg\{      \frac{\mathrm{Inf} {\tiny \big[ R^{\prime}  , A  \big| \mu^{\prime} \big]}  }{\mathrm{Inf} {\tiny \big[ i  , A  \big| \mu^{\prime} \big]}  }      \bigg\}                \bigg) \end{align*}

  \begin{align*}     \leq    \bigg|        \frac{\mathrm{d}}{\mathrm{d} t} \bigg\{   \frac{\mathrm{d}}{\mathrm{d} \rho }      \mathrm{Cov}_{t} {\tiny \big[   \sigma_{\rho,x_1 } {\tiny \big( t  \big)}  , \sigma_{\rho,x_2 } {\tiny \big( t  \big)}      \big]}            \bigg\}          \bigg|       \leq             C^{\prime\prime\prime}_2 \bigg(       \underset{i \in V ( \textbf{Z}^2)}{\underset{1 \leq i \leq R}{\sum}}   i \cdot   \frac{\mathrm{d}}{\mathrm{d} t} \bigg\{    \mathrm{Inf} {\tiny \big[ i , A  \big| \mu^{\prime} \big]}    \bigg\}    +     \underset{i \in V ( \textbf{Z}^2)}{\underset{R \leq R^{\prime} <  \underline{\chi}}{\sum}}   R^{\prime} \end{align*}

 \begin{align*} \times     \frac{\mathrm{d}}{\mathrm{d} t} \bigg\{      \frac{\mathrm{Inf} {\tiny \big[ R^{\prime}  , A  \big| \mu^{\prime} \big]}  }{\mathrm{Inf} {\tiny \big[ i  , A  \big| \mu^{\prime} \big]}  }      \bigg\}     +          \underset{i \in V ( \textbf{Z}^2)}{\underset{\underline{\chi}  \leq R^{\prime} \leq \textbf{L}}{\sum}} R^{\prime} \cdot              \frac{\mathrm{d}}{\mathrm{d} t} \bigg\{      \frac{\mathrm{Inf} {\tiny \big[ R^{\prime}  , A  \big| \mu^{\prime} \big]}  }{\mathrm{Inf} {\tiny \big[ i  , A  \big| \mu^{\prime} \big]}  }      \bigg\}             \bigg)      , 
\end{align*}

} 

\noindent from the fact that an up to constants estimate of a similar form to the one provided in \textbf{Corollary} above holds for the above up to constants estimate.

 \bigskip

\item[$\bullet$] \textit{Strictly above the correlation length for finite $R^{\prime} >R > 0$ under the assumption that there exists $R^{\prime\prime}$ taken sufficiently large so that $R^{\prime\prime} \geq R^{\prime} > \textbf{L}$}. One has that,

{\small

\begin{align*}
   C^{\prime\prime\prime\prime}_1 \bigg(      \underset{i \in V ( \textbf{Z}^2)}{\underset{1 \leq i \leq R}{\sum}}   i \cdot   \frac{\mathrm{d}}{\mathrm{d} t} \bigg\{    \mathrm{Inf} {\tiny \big[ i , A  \big| \mu^{\prime} \big]}    \bigg\}   +               \underset{i \in V ( \textbf{Z}^2)}{\underset{R \leq R^{\prime} <  \underline{\chi}}{\sum}}   R^{\prime} \cdot   \frac{\mathrm{d}}{\mathrm{d} t} \bigg\{      \frac{\mathrm{Inf} {\tiny \big[ R^{\prime}  , A  \big| \mu^{\prime} \big]}  }{\mathrm{Inf} {\tiny \big[ i  , A  \big| \mu^{\prime} \big]}  }      \bigg\}                +    \underset{i \in V ( \textbf{Z}^2)}{\underset{\underline{\chi}  \leq R^{\prime} \leq \textbf{L} }{\sum}} R^{\prime} \end{align*}

   \begin{align*} \times \frac{\mathrm{d}}{\mathrm{d} t} \bigg\{      \frac{\mathrm{Inf} {\tiny \big[ R^{\prime}  , A  \big| \mu^{\prime} \big]}  }{\mathrm{Inf} {\tiny \big[ i  , A  \big| \mu^{\prime} \big]}  }      \bigg\}         +   \underset{i \in V ( \textbf{Z}^2 )}{\underset{\textbf{L} < R^{\prime} \leq R^{\prime\prime}}{\sum}}          R^{\prime}    \frac{\mathrm{d}}{\mathrm{d} t} \bigg\{       {\mathrm{Inf} {\tiny \big[ R^{\prime}  , A  \big| \mu^{\prime} \big]}  } \end{align*}

  \begin{align*} \times  {\mathrm{Inf} {\tiny \big[ i  , A  \big| \mu^{\prime} \big]}  }                  \bigg\}                               \bigg)    \leq    \bigg|        \frac{\mathrm{d}}{\mathrm{d} t} \bigg\{   \frac{\mathrm{d}}{\mathrm{d} \rho }      \mathrm{Cov}_{t} {\tiny \big[    \sigma_{\rho,x_1 } {\tiny \big( t  \big)}  , \sigma_{\rho,x_2 } {\tiny \big( t  \big)}         \big]}            \bigg\}          \bigg|       \leq             C^{\prime\prime\prime\prime}_2   \bigg(     \underset{i \in V ( \textbf{Z}^2)}{\underset{1 \leq i \leq R}{\sum}}   i \\ \times    \frac{\mathrm{d}}{\mathrm{d} t} \bigg\{    \mathrm{Inf} {\tiny \big[ i , A  \big| \mu^{\prime} \big]}    \bigg\}    +               \underset{i \in V ( \textbf{Z}^2)}{\underset{R \leq R^{\prime} <  \underline{\chi}}{\sum}}   R^{\prime} \cdot   \frac{\mathrm{d}}{\mathrm{d} t} \bigg\{      \frac{\mathrm{Inf} {\tiny \big[ R^{\prime}  , A  \big| \mu^{\prime} \big]}  }{\mathrm{Inf} {\tiny \big[ i  , A  \big| \mu^{\prime} \big]}  }      \bigg\}                 +    \underset{i \in V ( \textbf{Z}^2)}{\underset{\underline{\chi}  \leq R^{\prime} \leq \textbf{L} }{\sum}} R^{\prime} \end{align*}

   \begin{align*} \times              \frac{\mathrm{d}}{\mathrm{d} t} \bigg\{      \frac{\mathrm{Inf} {\tiny \big[ R^{\prime}  , A  \big| \mu^{\prime} \big]}  }{\mathrm{Inf} {\tiny \big[ i  , A  \big| \mu^{\prime} \big]}  }      \bigg\}      +   \underset{i \in V ( \textbf{Z}^2 )}{\underset{\textbf{L} < R^{\prime} \leq R^{\prime\prime}}{\sum}}          R^{\prime}   \cdot     \frac{\mathrm{d}}{\mathrm{d} t} \bigg\{       {\mathrm{Inf} {\tiny \big[ R^{\prime}  , A  \big| \mu^{\prime} \big]}  } \cdot {\mathrm{Inf} {\tiny \big[ i  , A  \big| \mu^{\prime} \big]}  }                  \bigg\}                                \bigg)      , 
\end{align*}

}  

\noindent from the fact that an up to constants estimate of a similar form to the one provided in \textbf{Corollary} above holds for the above up to constants estimate.

\end{itemize} }

\noindent Consequentially, there exists constants $\mathcal{C}_1 {\tiny \big( \eta , \sigma , \rho , \rho_c , t \big)} \equiv \mathcal{C}_1$, $\mathcal{C}_2 {\tiny \big( \eta , \sigma , \rho , \rho_c , t \big)} \equiv \mathcal{C}_2$ for which,

{\small

\begin{align*}
\mathcal{C}_1 \bigg(  \int_0^{t} \int_{\rho_c}^{\rho} \bigg[          \underset{i \in V ( \textbf{Z}^2)}{\underset{1 \leq i \leq R}{\sum}}   i \cdot   \frac{\mathrm{d}}{\mathrm{d} t} \bigg\{    \mathrm{Inf} {\tiny \big[ i , A  \big| \mu^{\prime} \big]}    \bigg\}   +               \underset{i \in V ( \textbf{Z}^2)}{\underset{R \leq R^{\prime} <  \underline{\chi}}{\sum}}   R^{\prime} \cdot   \frac{\mathrm{d}}{\mathrm{d} t} \bigg\{      \frac{\mathrm{Inf} {\tiny \big[ R^{\prime}  , A  \big| \mu^{\prime} \big]}  }{\mathrm{Inf} {\tiny \big[ i  , A  \big| \mu^{\prime} \big]}  }      \bigg\}                +    \underset{i \in V ( \textbf{Z}^2)}{\underset{\underline{\chi}  \leq R^{\prime} \leq \textbf{L} }{\sum}} R^{\prime} \end{align*}

\begin{align*} \times         \frac{\mathrm{d}}{\mathrm{d} t} \bigg\{      \frac{\mathrm{Inf} {\tiny \big[ R^{\prime}  , A  \big| \mu^{\prime} \big]}  }{\mathrm{Inf} {\tiny \big[ i  , A  \big| \mu^{\prime} \big]}  }      \bigg\}      \end{align*}

 \begin{align*} +   \underset{i \in V ( \textbf{Z}^2 )}{\underset{\textbf{L} < R^{\prime} \leq R^{\prime\prime}}{\sum}}          R^{\prime} \cdot     \frac{\mathrm{d}}{\mathrm{d} t} \bigg\{       {\mathrm{Inf} {\tiny \big[ R^{\prime}  , A  \big| \mu^{\prime} \big]}  } \cdot {\mathrm{Inf} {\tiny \big[ i  , A  \big| \mu^{\prime} \big]}  }                  \bigg\}                                   \bigg]                \bigg)  \leq  \bigg|   \mathrm{log} \bigg[    \frac{\Delta_{\rho ( t )} {\tiny \big( R \big)}}{\Delta_{\rho_c ( t )}  {\tiny \big( R \big)} }     \bigg]          \bigg|  \leq   \end{align*}

\begin{align*}    \mathcal{C}_2 \bigg(  \int_0^{t} \int_{\rho_c}^{\rho}         \bigg[         \underset{i \in V ( \textbf{Z}^2)}{\underset{1 \leq i \leq R}{\sum}}   i  \cdot    \frac{\mathrm{d}}{\mathrm{d} t} \bigg\{    \mathrm{Inf} {\tiny \big[ i , A  \big| \mu^{\prime} \big]}    \bigg\} \end{align*}

 \begin{align*}   +               \underset{i \in V ( \textbf{Z}^2)}{\underset{R \leq R^{\prime} <  \underline{\chi}}{\sum}}   R^{\prime} \cdot   \frac{\mathrm{d}}{\mathrm{d} t} \bigg\{      \frac{\mathrm{Inf} {\tiny \big[ R^{\prime}  , A  \big| \mu^{\prime} \big]}  }{\mathrm{Inf} {\tiny \big[ i  , A  \big| \mu^{\prime} \big]}  }      \bigg\}                +    \underset{i \in V ( \textbf{Z}^2)}{\underset{\underline{\chi}  \leq R^{\prime} \leq \textbf{L} }{\sum}} R^{\prime} \cdot              \frac{\mathrm{d}}{\mathrm{d} t} \bigg\{      \frac{\mathrm{Inf} {\tiny \big[ R^{\prime}  , A  \big| \mu^{\prime} \big]}  }{\mathrm{Inf} {\tiny \big[ i  , A  \big| \mu^{\prime} \big]}  }      \bigg\}            +   \underset{i \in V ( \textbf{Z}^2 )}{\underset{\textbf{L} < R^{\prime} \leq R^{\prime\prime}}{\sum}}          R^{\prime} \end{align*}

   \begin{align*} \times       \frac{\mathrm{d}}{\mathrm{d} t} \bigg\{       {\mathrm{Inf} {\tiny \big[ R^{\prime}  , A  \big| \mu^{\prime} \big]}  } \cdot {\mathrm{Inf} {\tiny \big[ i  , A  \big| \mu^{\prime} \big]}  }                  \bigg\}                                     \bigg]            \bigg)  .
\end{align*}

}

\noindent given $R > \textbf{L}$. Closely related expressions for the up to constants bound provided for the above natural logarithm of the mixing rates $\Delta_{\rho ( t )} {\tiny \big( R \big)}$, $\Delta_{\rho_c ( t )} {\tiny \big( R \big)}$ can be formulated given the scale of $R$, in light of the expressions provided in \textbf{Corollary} and \textbf{Proposition} above.

\bigskip

\noindent Accounting for the source of dependencies that one can observe from a percolation model is strongly expected to influence the geometry of its connected components. As a topic of interest related to exploring research directions vaguely alluded to in [11] through mention of a 'number of implications,' the fact that there is no update rule for Glauber dynamics of the Ising model has the following relationship between pivotality and the derivative of an increasing event:

\bigskip

\noindent \textbf{Corollary} (\textit{the derivative of a nondecreasing event for Glauber dynamics of the Ising model given the expressions provided for the bootstrap percolation setting in \textbf{Corollary} \text{ }  \textit{3.3.2.6} from a previous work of the author on scaling phenomena}, [35]). Fix a nondecreasing event $A {\tiny \big( r \big)} \equiv \mathscr{C} {\tiny \big( \mathscr{D} {\tiny \big( r \big)} , \lambda \big)}$ for some $r>0$, $\rho \in {\tiny \big[ 0 , 1 \big]}$, $t>0$, update rule $\lambda$, $\eta > 0$ and the $\eta$-regular quad $\mathscr{D}$ with four demarcated points $a,b,c,d$ on the boundary. For the influence terms, [1],

{\small

\begin{align*}
  \mathrm{Inf}^{\mathrm{Init}}_{\rho} {\tiny \big[ i , A  \big| \mu^{\prime} \big]}  \equiv    \mathrm{Inf} {\tiny \big[ i , A  \big| \mu^{\prime} \big]}    ,  \\ \\      \mathrm{Inf}^{\mathrm{Thinned}}_{\rho } {\tiny \big[ x , A  \big| \mu^{\prime} \big]}  \equiv  \mathrm{Inf} {\tiny \big[ x , A  \big| \mu^{\prime} \big]}     , 
\end{align*}

}

\noindent corresponding to the initial influence at a site $i$ and the thinned (ie, homogenized) influence away from $i$ (namely for $x \in V \big\{ {\tiny \big(} \textbf{Z}^2 {\tiny \big)} \backslash i \big\}$, respectively, conditionally upon the existence of the graphical representation $\mu^{\prime}$ there exists the following collection of expressions for the second order mixed derivative of $A$ under $\textbf{P}_{\rho} {\tiny \big[ \cdot \big]}$:

\begin{itemize}
    \item[$\bullet$] \textit{Less than, or equal to, the characteristic length for $R^{\prime} >R > 0$ so that $1 \leq R^{\prime} \leq \chi_{\mathrm{GD}}$}. There exists a $C{\tiny \big( \eta \big)}$ for which one has,

{\small

\begin{align*}
     \frac{\mathrm{d}}{\mathrm{d} \rho }      \big\{ \textbf{P}_{\rho} {\tiny \big[  A \big]}      \big\}    \equiv        \underset{1 \leq R^{\prime\prime} \leq \chi_{\mathrm{GD}}}{\sum}     \frac{\mathrm{d}}{\mathrm{d} \rho }      \textbf{P}_{\rho} {\tiny \big[  A {\tiny \big( R^{\prime\prime} \big) } \big]}                   \asymp     R^2 \cdot      \mathrm{Inf} {\tiny \big[ i , A  \big| \mu^{\prime} \big]}       +          \underset{i \in V ( \textbf{Z}^2)}{\underset{R \leq R^{\prime} \leq \chi_{\mathrm{GD}}}{\sum}}   R^{\prime} \cdot   \bigg\{   \frac{\mathrm{Inf} {\tiny \big[ R^{\prime}  , A  \big| \mu^{\prime} \big]}  }{\mathrm{Inf} {\tiny \big[ i  , A  \big| \mu^{\prime} \big]}  }      \bigg\}       .  
\end{align*}

} 

 \item[$\bullet$] \textit{Less than or equal to the correlation length for $R^{\prime} >R > 0$ so that $1  <  R^{\prime} \leq L_{\mathrm{GD}}$}. There exists a $C^{\prime}{\tiny \big( \eta \big)}$ for which one has,

 {\small

\begin{align*}
  \frac{\mathrm{d}}{\mathrm{d} \rho }   \big\{    \textbf{P}_{\rho} {\tiny \big[  A \big]}            \big\}  \equiv        \underset{1 \leq R^{\prime\prime} \leq L_{\mathrm{GD}}}{\sum}          \frac{\mathrm{d}}{\mathrm{d} \rho }      \textbf{P}_{\rho} {\tiny \big[  A {\tiny \big( R^{\prime\prime} \big) } \big]}                  \asymp  R^2 \cdot        \mathrm{Inf} {\tiny \big[ i , A  \big| \mu^{\prime} \big]}   +          \underset{i \in V ( \textbf{Z}^2)}{\underset{R \leq R^{\prime} <  \chi_{\mathrm{GD}} }{\sum}}   R^{\prime} \cdot   \bigg\{      \frac{\mathrm{Inf} {\tiny \big[ R^{\prime}  , A  \big| \mu^{\prime} \big]}  }{\mathrm{Inf} {\tiny \big[ i  , A  \big| \mu^{\prime} \big]}  }      \bigg\}  \end{align*}

       \begin{align*} +    \underset{i \in V ( \textbf{Z}^2)}{\underset{\chi_{\mathrm{GD}}  \leq R^{\prime} \leq L_{\mathrm{GD}}}{\sum}} R^{\prime} \cdot      \bigg\{      \frac{\mathrm{Inf} {\tiny \big[ R^{\prime}  , A  \big| \mu^{\prime} \big]}  }{\mathrm{Inf} {\tiny \big[ i  , A  \big| \mu^{\prime} \big]}  }      \bigg\}      . 
\end{align*}

}

 \item[$\bullet$] \textit{Strictly above the correlation length for finite $R^{\prime} >R > 0$ under the assumption that there exists $R^{\prime\prime}$ taken sufficiently large so that $R^{\prime\prime} \geq R^{\prime} > L_{\mathrm{GD}}$}. There exists a $C^{\prime\prime}{\tiny \big( \eta \big)}$ for which one has,

 {\small

\begin{align*}
    \frac{\mathrm{d}}{\mathrm{d} \rho }  \big\{     \textbf{P}_{\rho} {\tiny \big[  A \big]}            \big\}   \equiv        \underset{1 \leq R^{\prime\prime\prime} \leq R^{\prime\prime}}{\sum}        \frac{\mathrm{d}}{\mathrm{d} \rho }      \textbf{P}_{\rho} {\tiny \big[  A {\tiny \big( R^{\prime\prime\prime} \big) } \big]}                    \asymp   R^2 \cdot              \mathrm{Inf} {\tiny \big[ i , A  \big| \mu^{\prime} \big]}         +            \underset{i \in V ( \textbf{Z}^2)}{\underset{R \leq R^{\prime} <  \chi_{\mathrm{GD}}}{\sum}}   R^{\prime} \cdot   \bigg\{      \frac{\mathrm{Inf} {\tiny \big[ R^{\prime}  , A  \big| \mu^{\prime} \big]}  }{\mathrm{Inf} {\tiny \big[ i  , A  \big| \mu^{\prime} \big]}  }      \bigg\}      \end{align*}

       \begin{align*} +    \underset{i \in V ( \textbf{Z}^2)}{\underset{\underline{\chi}  \leq R^{\prime} \leq L_{\mathrm{GD}}  }{\sum}} R^{\prime} \cdot      \bigg\{      \frac{\mathrm{Inf} {\tiny \big[ R^{\prime}  , A  \big| \mu^{\prime} \big]}  }{\mathrm{Inf} {\tiny \big[ i  , A  \big| \mu^{\prime} \big]}  }      \bigg\}           +   \underset{i \in V ( \textbf{Z}^2 )}{\underset{L_{\mathrm{GD}}  < R^{\prime} \leq R^{\prime\prime}}{\sum}}          R^{\prime} \cdot     \bigg\{       {\mathrm{Inf} {\tiny \big[ R^{\prime}  , A  \big| \mu^{\prime} \big]}  } \cdot {\mathrm{Inf} {\tiny \big[ i  , A  \big| \mu^{\prime} \big]}  }                  \bigg\}     .  
\end{align*}

}  

\end{itemize}

\noindent

\noindent \textbf{Remark} \textit{3.2.1.1}. The ratio of influence terms expressed above for $\textbf{P}_{\rho} {\tiny \big[ \cdot \big]}$ and $\textbf{P}_{t} {\tiny \big[ \cdot \big]}$ replaces the ratio of four arm events for FK-Ising percolation associated with the planar Random-Cluster model examined in [13]. Quantifying how macroscopic dependencies arise in the bootstrap percolation setting presents the need to introduce time dependencies to various probabilities. We accommodate such dependencies for the bootstrap percolation model by making use of additional esstimates on the first and second order derivatives of nondecreasing crossing events that are of the form, [35], 

{\small

 \begin{align*}
    \frac{   \big(  \textbf{P} \cdot \textbf{P}^+_{t^{\prime}}     \big)      \big[    {\tiny          C \big( t , t^{\prime} \big)                }     \big]    }{ \textbf{P}^+_{t^{\prime}}    \big[    {\tiny          C \big( t \big)                }     \big]        }             ,
 \end{align*}

 \begin{align*}
       \frac{ \frac{\mathrm{d}}{\mathrm{d} \rho} \big\{    \big(  \textbf{P} \cdot \textbf{P}^+_{t^{\prime}}     \big)      \big[    {\tiny          C \big( t , t^{\prime} \big)                }     \big]           \big\}     }{\frac{\mathrm{d}}{\mathrm{d} \rho}  \big\{ \textbf{P}^+_{t^{\prime}}    \big[    {\tiny          C \big( t \big)                }     \big]        \big\}     } ,
 \end{align*}

\begin{align*}
    \frac{ \frac{\mathrm{d}}{\mathrm{d} t}  \big\{ \frac{\mathrm{d}}{\mathrm{d} \rho} \big\{    \big(  \textbf{P} \cdot \textbf{P}^+_{t^{\prime}}     \big)      \big[    {\tiny          C \big( t , t^{\prime} \big)                }     \big]           \big\}   \big\}   }{ \frac{\mathrm{d}}{\mathrm{d} t}   \big\{ \frac{\mathrm{d}}{\mathrm{d} \rho}  \big\{ \textbf{P}^+_{t^{\prime}}    \big[    {\tiny          C \big( t \big)                }     \big]       \big\}  \big\}    }     , 
\end{align*}

}

 \noindent where,

{\small

\begin{align*}
   C {\tiny \big( t \big)} \equiv          \textit{$\bigg\{ \big\{     \mathscr{P}^1_{\mathrm{in}}   \underset{\omega_+ {\tiny \big(t)}}{\overset{+}{\longleftrightarrow}}            \mathscr{P}^1_{\mathrm{out}}        \big\}$, $\big\{     \mathscr{P}^3_{\mathrm{in}}               \underset{\omega_+ {\tiny \big(t)}}{\overset{+}{\longleftrightarrow}}          \mathscr{P}^3_{\mathrm{out}}       \big\}$, $\big\{  \big(  \mathscr{P}^{\prime} \big)^1_{\mathrm{in}}   \underset{\omega_- {\tiny \big(t)}}{\overset{-}{\longleftrightarrow}}           \big(  \mathscr{P}^{\prime} \big) ^1_{\mathrm{out}}  \big\}$,}  \textit{$\big\{                 \big(  \mathscr{P}^{\prime} \big)^3_{\mathrm{in}}   \underset{\omega_- {\tiny \big(t)}}{\overset{-}{\longleftrightarrow}}            \big(  \mathscr{P}^{\prime} \big) ^3_{\mathrm{out}}        \big\} \bigg\}$ at $t$}                                        , \end{align*}

      \begin{align*} C {\tiny \big( t , t^{\prime} \big)} \equiv \textit{$\bigg\{ \big\{    \mathscr{P}^1_{\mathrm{in}}      \underset{\omega_+ {\tiny \big( t^{\prime} \big)}}{\overset{+}{\longleftrightarrow}}     \mathscr{P}^1_{\mathrm{out}}           \big\}$, $\big\{     \mathscr{P}^3_{\mathrm{in}}      \underset{\omega_+ {\tiny \big( t^{\prime} \big)}}{\overset{+}{\longleftrightarrow}}     \mathscr{P}^3_{\mathrm{out}}                 \big\}$, $\big\{  \big(  \mathscr{P}^{\prime} \big)^1_{\mathrm{in}}   \underset{\omega_- {\tiny \big(t^{\prime})}}{\overset{-}{\not\longleftrightarrow}}           \big(  \mathscr{P}^{\prime} \big) ^1_{\mathrm{out}}  \big\} $,}  \textit{or $\big\{                 \big(  \mathscr{P}^{\prime} \big)^3_{\mathrm{in}}   \underset{\omega_- {\tiny \big(t^{\prime})}}{\overset{-}{\not\longleftrightarrow}}           \big(  \mathscr{P}^{\prime} \big) ^3_{\mathrm{out}}               \big\},$}    \end{align*}
 
 \begin{align*}  \textit{$ \big\{  \omega_+ {\tiny \big( t \big)} \underset{\mathscr{F}_{\mathrm{in}} \cap \mathscr{F}_{\mathrm{out}}}{\overset{+}{\longleftrightarrow}}      \omega_+ {\tiny \big( t^{\prime} \big)}    \big\} , \big\{       \omega_+ {\tiny \big( t^{\prime} \big)}  \textit{occupies a site over $\textbf{Z}^2$ with a '$+1$'}$ label at $t^{\prime}$}      \end{align*}
 
 \begin{align*} \textit{that previously had a '$-1$' label}     \textit{ $\textit{at $t$ } \big\}  \bigg\}$}  \textit{at $t^{\prime}$}             .  
\end{align*} 

}

\noindent The estimate on the four-arm event related to the $C$ above is related to previous work of the author, [35], which demonstrated how scaling relations at the critical threshold in the critical window are related to intermediate supercritical and subcritical phases of behavior. While such characterizations are of interest to formulate whether self-organization mechanisms exists for the bootstrap percolation model, as previously examined by Duminil-Copin, Garban and Pete in [10], has not yet been formulated. To provide such a characterization in the context of time-dependent properties of $\lambda$ within the bootstrap percolation setting we discuss how dependencies of similar forms can be encountered in closely related dependent percolation models of interest.

\noindent

\subsection{Counterpart objects to the mixing rate, flower domains, and the like from the planar Random-Cluster model for the Ashkin-Teller model}

\noindent Intuitively, given the fact that one is interested in determining how scaling and hyperscaling relations interact for other models we first describe which parts of the framework provided in [13] can be leveraged for analyzing other models that are of interest in Statistical Physics. That is, one expects for a straightforward adaptation of the revealment algorithm to express how connectivity events between primal or dual petals of single or double petal flower domains is related to modifications of the OSSS inequality as provided in \textbf{Definition} \textit{25} (dependent percolation configurations for the Poisson-Boolean model, as a model which encodes spatial dependencies in a different way than does the bootstrap percolation model considered in this work, are provided for the sake of visualization for the reader in \textbf{Figure} \textit{1} below). 

\bigskip

\noindent \textbf{Definition} \textit{26} (\textit{a counterpart to the objects provided in \textbf{Definition} \textit{7}}). Define the correlation, and the characteristic, lengths for the Ashkin-Teller model, from an adaptation of those for the planar Random-Cluster model, with ${\tiny \mathcal{L}_{\mathrm{AT}} \equiv \mathcal{L}}$ and ${\tiny \chi^{\prime}_{\mathrm{AT}} \equiv \chi^{\prime}}$.

\bigskip

\noindent \textbf{Definition} \textit{27} (\textit{a counterpart to the objects provided in \textbf{Definition} \textit{9}}). Fix some $R>0$. Define boxes, ordinary, and $\eta$-regular quads for the Ashkin-Teller model, from an adaptation of those for the planar Random-Cluster model, with ${\tiny \Lambda_{\mathrm{AT}, \textbf{Z}^2} \equiv {\Lambda_{\mathrm{AT}}} = \big[ R , R \big]^2 \subsetneq F \big(} \textbf{Z}^2 {\tiny \big)}$, ${\tiny \mathcal{Q}_{\mathrm{AT}, \textbf{Z}^2} \equiv \mathcal{Q}_{\mathrm{AT}} \subsetneq F \big(} \textbf{Z}^2 {\tiny \big)}$, and ${\tiny \big( \eta-\mathcal{Q}_{\mathrm{AT}, \textbf{Z}^2} \big) \equiv \big( \eta-\mathcal{Q}_{\mathrm{AT}} \big)  \subsetneq F \big(} \textbf{Z}^2 {\tiny \big)}$, respectively.

\bigskip

\noindent \textbf{Definition} \textit{28} (\textit{a counterpart to the objects provided in \textbf{Definition} \textit{11}}). Fix some ${\tiny > 0}$ with ${\tiny r < R}$. Define the microscopic, and macroscopic, mixing rates of the Ashkin-Teller model with,

{\small

\begin{align*}
  {\tiny  \Delta^{\mathrm{AT}} \big(  R \big)}   \equiv  \mathcal{P}^{++}_{\Lambda_R, J , U }  \big[        \textit{${\tiny \big\{ \omega_f \equiv +\big\}}$ for ${\tiny f \in F \big(} \Lambda_R {\tiny \big)}$}     \big]    -   \mathcal{P}^{--}_{\Lambda_R, J , U } \big[    \textit{${\tiny \big\{\omega_f \equiv -\big\}}$ for ${\tiny f \in F \big(}\Lambda_R {\tiny \big)}$}           \big] ,   \end{align*}
  
  \begin{align*} {\tiny \Delta^{\mathrm{AT}}  \big( r , R \big) }  \equiv  \mathcal{P}^{++}_{\Lambda_R, J , U }   \big[        \textit{Crossing event across $\Lambda_r$}   \big]      -   \mathcal{P}^{--}_{\Lambda_R, J , U }   \big[      \textit{Crossing event across $\Lambda_r$}         \big]  ,   \\ 
\end{align*}

}

\begin{figure}[H]
\begin{center}
\includegraphics[width=1\columnwidth]{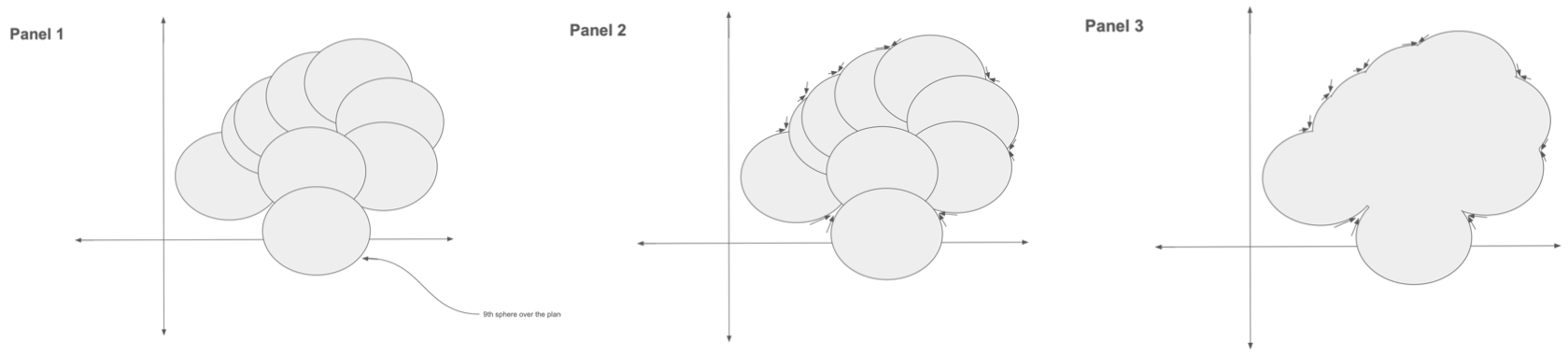}
\end{center}
\caption{\textit{A depiction of the spatial dependencies over the plane for Poisson-Boolean percolation. As a separate model of dependent percolation than the one considered in this work, Poisson-Boolean percolation raises interesting implications with regards to the expression provided from previous work of the author on the derivative of increasing events.}}
\end{figure}

\noindent where ${\tiny \Delta^{\mathrm{AT}} \big(  R \big)  \equiv \Delta^{\mathrm{AT}}_{J,U} \big(  R \big)}$ and ${\tiny \Delta^{\mathrm{AT}}  \big( r , R \big) \equiv  \Delta^{\mathrm{AT}}_{J,U}  \big( r , R \big)}$. 

\bigskip

\noindent Given the duality notion through the correspondence ${\tiny \big( J , U \big) \longleftrightarrow \big( J^* , U^* \big)}$, one would expect for,

{\small

\begin{align*}
 \frac{\Delta^{\mathrm{AT}}_{J,U}    }{\Delta^{\mathrm{AT}}_{J^*,U^*}   }  = \frac{ \mathcal{P}^{++}_{\Lambda_R, J , U }  \big[        \textit{${\tiny \big\{\omega_f \equiv +\big\}}$ for ${\tiny f \in F \big(} \Lambda_R {\tiny \big)}$}     \big]    -   \mathcal{P}^{--}_{\Lambda_R, J , U } \big[    \textit{${\tiny \big\{\omega_f \equiv -\big\}}$ for ${\tiny f \in F \big(}\Lambda_R {\tiny\big)}$}           \big] }{ \mathcal{P}^{--}_{\Lambda_R, J ^*, U^* }  \big[        \textit{${\tiny \big\{\omega_f \equiv +\big\}}$ for ${\tiny f \in F \big(} \Lambda_R {\tiny \big)}$}     \big]    -   \mathcal{P}^{++}_{\Lambda_R, J^* , U^* } \big[    \textit{${\tiny \big\{\omega_f \equiv -\big\}}$ for ${\tiny f \in F \big(}\Lambda_R {\tiny \big)}$}           \big] } \\  \propto  \bigg\{   \frac{ \mathcal{P}^{++}_{\Lambda_R, J , U }  \big[   {\tiny \big\{ w_f = + \big\} , \big\{ w_f \overset{+, \cdot }{\longleftrightarrow}   \Lambda_R \big\} }      \big]   }{ \mathcal{P}^{--}_{\Lambda_R, J ^*, U^* }  \big[   {\tiny  \big\{ w_f = + \big\} , \big\{ w_f \overset{-, * }{\longleftrightarrow}   \Lambda_R \big\}   }      \big]   }  \bigg\}    ,  \\ 
\end{align*}

}

\noindent corresponding to the fact that the ratio of mixing factors for the coupling constants ${\tiny \big(J , U \big)}$ and ${\tiny \big( J^*, U^* \big)}$, respectively, where,

{\small 

\begin{align*}
 * \equiv \underset{\textit{test functions $f$}}{\bigcup} \textit{CE} {\tiny \big( f \big)}      \equiv  \textit{Crossing events} \longrightarrow \textit{Dual Crossing events}  :  \big\{ \cdot \overset{+, \cdot }{\longleftrightarrow  } \cdot \big\} \\  \mapsto \bigg\{  \big\{ \cdot \overset{-,*}{\longleftrightarrow  } \cdot \big\} =  \big\{ \cdot \overset{-}{\longleftrightarrow  } \cdot \big\}  \bigg\}     . 
\end{align*}

}

\noindent \textbf{Definition} \textit{29} (\textit{coupling the distinct probability measures of the Ashkin-Teller model}). For the definition of the exploration process for flower domains of the Ashkin-Teller model below, there exists a unique coupling, ${\tiny \mathcal{P}\mathcal{P}^{\pm,\pm } \big[ \cdot , \cdot \big]}$, between the measures ${\tiny \mathcal{P}^{++} \big[ \cdot \big]}$ and ${\tiny \mathcal{P}^{--} \big[ \cdot \big]}$.

\bigskip

\noindent \textbf{Definition} \textit{30} (\textit{a counterpart to the objects provided in \textbf{Definition} \textit{13}, \textbf{Definition} \textit{14} and \textbf{Definition} \textit{15}}). Define the exploration process of inner, outer, and double petal, flower domains

{\small 

\begin{align*}
\mathscr{F}^{\mathrm{in}}_t  \equiv      \big\{  \mathscr{P}^{1,t}_{\mathrm{in}}   \cup   \mathscr{P}^{2,t}_{\mathrm{in}}   \big\}        \cup  \big\{  \big(  \mathscr{P}^{\prime} \big)^{1,t}_{\mathrm{in}}   \cup   \big(  \mathscr{P}^{\prime} \big)^{2,t}_{\mathrm{in}}  \big\}        , \end{align*}
}

{\small
\begin{align*} 
\mathscr{F}^{\mathrm{out}}_t  \equiv  \big\{  \mathscr{P}^{1,t}_{\mathrm{out}}   \cup   \mathscr{P}^{2,t}_{\mathrm{out}}   \big\}        \cup  \big\{  \big(  \mathscr{P}^{\prime} \big)^{1,t}_{\mathrm{out}}   \cup   \big(  \mathscr{P}^{\prime} \big)^{2,t}_{\mathrm{out}}  \big\}          , 
\end{align*}

}

\noindent of petals where denote boundary conditions for which,

{\small 

\begin{align*}
 \bigg\{   { \bigg( }  \mathscr{P}^{1,t}_{\mathrm{in}} \equiv  \mathscr{P}^{1,t}_{\mathrm{in}} \big( \xi^{\mathrm{in}} \big)  , \mathscr{P}^{2,t}_{\mathrm{in}} \equiv  \mathscr{P}^{2,t}_{\mathrm{in}} \big( \xi^{\mathrm{in}} \big)   ,  \big( \mathscr{P}^{\prime} \big)^{1,t}_{\mathrm{in}} \equiv  \big( \mathscr{P}^{\prime} \big)^{1,t}_{\mathrm{in}} \big( \xi^{\prime,\mathrm{in}} \big)   , \big( \mathscr{P}^{\prime} \big)^{2,t}_{\mathrm{in}}  \equiv \big( \mathscr{P}^{\prime} \big)^{2,t}_{\mathrm{in}} \big( \xi^{\prime,\mathrm{in}} \big) \bigg)  ,      \end{align*}

 \begin{align*} { \bigg( }  \mathscr{P}^{1,t}_{\mathrm{out}}  \equiv  \mathscr{P}^{1,t}_{\mathrm{out}} \big( \xi^{\mathrm{out}} \big) ,    \mathscr{P}^{2,t}_{\mathrm{out}} \equiv  \mathscr{P}^{2,t}_{\mathrm{out}} \big( \xi^{\mathrm{out}} \big) ,  \big( \mathscr{P}^{\prime} \big)^{1,t}_{\mathrm{out}}  \equiv \big( \mathscr{P}^{\prime} \big)^{1,t}_{\mathrm{out}} \big( \xi^{\prime,\mathrm{out}} \big)    , \big( \mathscr{P}^{\prime} \big)^{2,t}_{\mathrm{out}} {\big)}  \\ \equiv          \big( \mathscr{P}^{\prime} \big)^{2,t}_{\mathrm{out}} \big( \xi^{\prime,\mathrm{out}} \big)         \bigg)       \bigg\}    , 
\end{align*}

}

\noindent over the inner and outer flower domain ${\tiny \big(} \mathscr{F}^{\mathrm{in}}_t ,  \mathscr{F}^{\mathrm{out}}_t {\tiny\big) }$, respectively. Straightforwardly given the above construction of the inner and outer flower domains one introduces the respective connectivity events,

{\small

\begin{align*}
\big\{  \mathscr{P}^{1,t}_{\mathrm{in}}     \overset{+}{\longleftrightarrow}  \mathscr{P}^{1,t}_{\mathrm{out}}  \big\} \equiv     \big\{  \mathscr{P}^{1}_{\mathrm{in}}     \overset{+}{\longleftrightarrow}  \mathscr{P}^{1}_{\mathrm{out}}  \big\}   , \end{align*}

\begin{align*}  \big\{ \big(  \mathscr{P}^{\prime} \big)^{1,t}_{\mathrm{in}}     \overset{-,*}{\longleftrightarrow}  \big( \mathscr{P}^{\prime} \big)^{1,t}_{\mathrm{out}}  \big\} \equiv       \big\{ \big(  \mathscr{P}^{\prime} \big)^{1}_{\mathrm{in}}     \overset{-,*}{\longleftrightarrow}  \big( \mathscr{P}^{\prime} \big)^{1}_{\mathrm{out}}  \big\}    , \end{align*}

\begin{align*}    \big\{  \mathscr{P}^{2,t}_{\mathrm{in}}     \overset{+}{\longleftrightarrow}  \mathscr{P}^{2,t}_{\mathrm{out}}  \big\} \equiv     \big\{  \mathscr{P}^{1}_{\mathrm{in}}     \overset{+}{\longleftrightarrow}  \mathscr{P}^{2}_{\mathrm{out}}  \big\}   , \end{align*} }

{\small 

\begin{align*}  \big\{ \big(  \mathscr{P}^{\prime} \big)^{2,t}_{\mathrm{in}}     \overset{-,*}{\longleftrightarrow}  \big( \mathscr{P}^{\prime} \big)^{2,t}_{\mathrm{out}}  \big\} \equiv       \big\{ \big(  \mathscr{P}^{\prime} \big)^{2}_{\mathrm{in}}     \overset{-,*}{\longleftrightarrow}  \big( \mathscr{P}^{\prime} \big)^{2}_{\mathrm{out}}  \big\}      ,
\end{align*}

}

\noindent between primal and dual petals of $\mathscr{F}^{\mathrm{in}}_t$ and $\mathscr{F}^{\mathrm{out}}_t$.

\bigskip

\noindent \textbf{Proposition} 
(\textbf{Proposition} \textit{AT 1} [33]: \textit{Mixed Ashkin-Teller analog of upper bound for connectivity event occurring in the strip}). Fix $c$ where $0<c< 1$.WLOG suppose that the connectivity event below occurs over $F^{\mathrm{even}}$. Introduce the same choice of parameters mentioned in \textbf{Proposition} \textit{1.2}, including, $\delta , \delta^{\prime\prime}, n >0$ such that $\lfloor{}\delta n\rfloor{}> \lfloor{}\delta^{\prime\prime} n\rfloor{} \in \textbf{Z}$. For any $k \geq {c^{\prime\prime\prime}}^{-1}$ and $i  \in \textbf{Z}$, the crossing probability,

{\small \begin{align*}
 \mathcal{P}^{\xi}_{\Lambda} \big[  {\tiny   \big[ 0, \lfloor \delta^{\prime\prime} n \rfloor \big] \times \big\{ 0 \big\} \underset{F^{\mathrm{even}}}{\longleftrightarrow}  \big[i , i+ \lfloor \delta^{\prime\prime}n \rfloor   \big]  \times \big\{n \big\} }  \big]  \equiv \mathcal{P}^{\xi}_{\Lambda} \big[    {\tiny \big[ 0, \lfloor \delta^{\prime\prime} n \rfloor \big] \times \big\{ 0 \big\} {\longleftrightarrow}  \big[i , i+ \delta^{\prime\prime}n  \big]  \times \big\{n \big\} }   \big]  \leq 1 \\ - c^{\prime\prime\prime}  \text{, }  
\end{align*} } 

\noindent admits an upper bound proportional to ${\tiny c^{\prime\prime\prime}}$.

\bigskip

\noindent The above result is not only important for generalizing crossing probability estimates for the 6-vertex model over the strip under sufficiently flat boundary conditions first introduced in [12], but also for establishing connections with the Ashkin-Teller model and its Random-Cluster representation through the generalized Random-Cluster model. The \textit{generalized Random-Cluster model measure}, obtained through the percolation bond measure and the \textit{Ashkin-Teller measure} stated in $\textbf{Lemma}$ $\textit{2.2}$, [33], satisfies the following correspondence,

{\small \begin{align*}
    {\nu}^{+}_{\Lambda} \big[ {\tiny i \overset{\sigma}{\longleftrightarrow}    \Lambda^c  } \big] \equiv  \mathcal{P}^{++}    {\tiny  \big[  \sigma_i  \big]   }          \text{, } \\  \\   {\nu}^{+}_{\Lambda} \big[ {\tiny i \overset{\sigma}{\longleftrightarrow} j}   \big]              \equiv       \mathcal{P}^{++}     {\tiny \big[  \sigma_i        \sigma_j   \big]  }   \text{, }  
\end{align*} }

\noindent in which, from each equality provided above, the probability, under the \textit{Ashkin-Teller measure}, of sampling ${\tiny \sigma_i}$, for $i \in \Lambda$ under $++$ boundary conditions, is equal to the probability of the connectivity event ${\tiny \big\{ i \longleftrightarrow \Lambda^c \big\}}$ occurring under the \textit{generalized Random-Cluster measure}. In the second equality, the spin-spin correlation ${\tiny \sigma_i \sigma_j} $, for ${\tiny j \in \Lambda}$ under $++$ boundary conditions, is equal to the probability of the connectivity event ${\tiny \big\{ i \longleftrightarrow j \big\}} $ occurring under the \textit{generalized Random-Cluster measure}.

\noindent To quantify behaviors of the critical and near-critical regimes of other models in Statistical Physics besides those of Bernoulli percolation and the planar Random-Cluster model, we identify the possible manners in which quasimultiplicativity of crossing probabilities for dependent percolation models other than those for the planar Random-Cluster model. Recall that the up to constants upper and lower bounds through, [13],

{\small

\begin{align*}
       {\tiny \Delta_p \big( R \big)   \asymp  \Delta_p \big( r \big) \Delta_p \big( r , R \big) }     , \\ 
\end{align*}

}

\noindent is the \textit{quasimultiplicative} property of crossing probabilities for the planar Random-Cluster model. Simply put, crossing events across the larger scale $R$ can be decomposed into a product of crossings across intermediate scales $r$, where as in the above definition of ${\tiny \Delta^{\mathrm{AT}}_p \big( R \big)}$ and ${\tiny \Delta^{\mathrm{AT}}_p \big( r, R \big)} $, $r< R$ (the above property of crossing probabilities for a dependent percolation model is somewhat similar to the stability of the one-arm event presented in \textbf{Theorem} \textit{1.4} from [13]). For other dependent percolation models, the above property could behave as follows:

{\small

\begin{itemize}
    \item[$\bullet$] \textit{Quasimultiplicativity of crossing probabilities for dependent percolation models which is dependent upon }. For dependent percolation models (in particular, the FK-Ising model, ie planar Random-Cluster model), as opposed to being multiplicative, the quasimultiplicative property of crossing probabilities can take the form,

    {\small
    
    \begin{align*}
      {\tiny \Delta^{\mathrm{PRC}} \big(  R \big)   \asymp   
      \Delta^{\mathrm{PRC}} \big(  r \big)   }  , 
    \end{align*}

    }

    \noindent where '$\asymp$' denotes that there exists a constant for which the above estimate holds, regarded as a \textit{stability} property of the quasimultiplicativity of crossing probabilities. 

    \bigskip

    \item[$\bullet$] \textit{Quasimultiplicativity of crossing probabilities in dependent percolation models for which crossing probabilities across larger scale are bounded above and below, up to constants, by a prefactor dependent upon the number of vertices that have a $+$ signs contained within various boxes}. For the Ashkin-Teller model given the marginalized statements of positive association and comparison between boundary conditions one could expect to have,

     {\small
    
    \begin{align*}
       {\tiny \Delta^{\mathrm{AT}} \big(  R \big)   \asymp}  \bigg\{  \bigg[ {\tiny  {V \big( R \big) } \big/ {V \big( \Lambda_R \big) }      +  {V \big( r \big) } \big/ {V \big( \Lambda_R \big) } } \bigg]    \bigg/   \bigg[ {\tiny V \big( R \big) V \big( \Lambda_R \big)     +   V \big( r \big) V \big( \Lambda_R \big)   }    \bigg]      \bigg\}  \cdot {\tiny \Delta^{\mathrm{AT}} \big(  r \big)   }     . 
    \end{align*}

    }

    \bigskip

    \item[$\bullet$] \textit{Quasimultiplicativity of crossing probabilities for dynamical elliptic percolation under the bootstrap given the Alves-Amir-Baldasso-Teixeira critical window}. The modified OSSS inequality, [1],

        {\small
        
          \begin{align*}
           \mathrm{Var} {\tiny \big( f \big| \mu^{\prime} \big)} \leq \underset{1 \leq i \leq n}{\sum} \delta_i {\tiny \big( \mathcal{A} \big| \mu^{\prime}\big) } \cdot \mathrm{Inf}_i {\tiny \big( f \big| \mu^{\prime} \big) } \leq {\tiny \underset{x \in \textbf{Z}^2 }{\sum}  \mathrm{Inf}_{\rho} \big[ {\tiny x , F \big| \mu^{\prime}}  \big] \cdot \delta_{\rho}  {\tiny \big[  A , x  , \mu^{\prime}  \big]}  + \underset{1 \leq i \leq n }{\sum}    \mathrm{Inf}_{\rho}  \big[ {\tiny i , F \big| \mu^{\prime}}  \big]          } \end{align*}

\begin{align*} \times  \delta_{\rho} {\tiny \big[  A , i , \mu^{\prime}  \big]}      , 
          \end{align*}

        }

\noindent given the graphical representation $\mu^{\prime} \equiv \underset{i \geq 0 }{\sum} \delta_{{\tiny \big( X_i, T_i , R_i  \big) }}  , $ which is obtained from the representation, [1],

        {\small
        
          \begin{align*}
                \mu \equiv \underset{i \geq 0 }{\sum} \delta_{{\tiny \big( X_i, T_i , R_i , D_i  \big) }}         , 
          \end{align*}

        }

\noindent before thinning by setting countably many $D_i$ to zero, test functions,

     {\small
        
          \begin{align*}
             f \equiv  \textbf{1} \bigg\{ {\tiny \big\{\sigma_{\rho,0} \big( x \big)  }        {\tiny \big\}}_{x \in \textbf{Z}^2}, {\tiny \big\{ D_i \big\}_{i \geq 0} } , \mu^{\prime}   \bigg\}   \equiv  \textbf{1} \bigg\{       {\tiny \big\{ \mathcal{L} \cdot \big( f \big( \sigma_{\rho,0}  {\tiny \big( x \big) } \big) \big)  \big\}_{x \in \textbf{Z}^2 } }      , {\tiny \big\{ D_i \big\}_{i \geq 0} } ,       \mu^{\prime}                \bigg\}    
          \end{align*}

          \begin{align*}
    \equiv        \textbf{1}    \bigg\{  \underset{x \in \textbf{Z}^2}{\sum}  \bigg\{    {\tiny \lambda \big( \tau_x \big( \big\{ \mathcal{L} \cdot \big( f \big( \sigma_{\rho,0}  {\tiny \big( x \big) } \big) \big)  \big\}_{x \in \textbf{Z}^2 }     \big) \big) \cdot}  \big\{  {\tiny f \big( \sigma^x_{\rho,0}  \big)  -   f \big( \sigma_{\rho,0}  \big)   } \big\}    \bigg\}        , {\tiny \big\{ D_i \big\}_{i \geq 0} }    ,   \mu^{\prime}                \bigg\}   ,    
          \end{align*}

        }

\noindent the OSSS inequality for crossings of the form,

{\small \begin{align*}  \mathrm{Var} \big[ {\tiny \mathcal{C} \big( n , n \big)}  \big]  \leq                  \underset{1 \leq i \leq n^2}{\sum}    \delta_i  {\tiny \big( \mathcal{A} \big) }  \cdot \mathrm{Inf}_i {\tiny \big( f \big) }   , 
\end{align*} }

{\small

\begin{align*}
 {\tiny \mathcal{C} \big( n , n \big) }  \equiv  \bigg\{     {\tiny \big\{ 0 \big\} \times \big[ 0 , m \big]      \overset{+,      [ 0 , n ] \times [ 0, m ]           }{\longleftrightarrow }            \big\{ n  \big\} \times \big[ 0 , m \big]        }         \bigg\}   , 
\end{align*}

}

{\small

\begin{align*}
 \mathrm{Inf}_t \equiv \big\{ \textit{Influence term from the OSSS inequality given a choice of the thinned graphical repre-} \\ \textit{sentation $\mu^{\prime}$ from the action of $\lambda$ up to time $t$}  \big\}  =  \mathrm{Inf}_i {\tiny \big( f  \big| \lambda , t  \big) } \equiv  \\ \textbf{P}_t   {\tiny  \big[                    {\tiny \big\{ }  {\tiny f \big(   \omega_1 {\tiny \big( } t {\tiny \big) }      , \cdots ,   \omega_i {\tiny \big( } t {\tiny \big) }  , \omega_{i+1}   }    {\tiny \big( } t {\tiny \big) }   , \cdots ,     \omega {\tiny \big( } t {\tiny \big) }      \big)    \neq     f \big(  \omega_1  {\tiny \big( } t {\tiny \big) }      , \cdots ,  -   \omega_i {\tiny \big( } t {\tiny \big) }  , \omega_{i+1}  {\tiny \big( } t {\tiny \big) }    , \cdots ,     \omega   {\tiny \big( } t {\tiny \big) }      \big)   }   {\tiny  \big\}   }            \big]  ,\end{align*}

}

\noindent which are related to the above time-dependent influence terms, which can be expressed in terms of the underlying probability measure $\textbf{P}_t {\tiny \big[ \cdot \big]}$.

\end{itemize}

}

\noindent The manner in which the above formulations of the quasimultiplicativity property of crossing probability models for dependent percolation intract with the Markov property of several models is delicate. From previous remarks, as opposed to a model of interest satisfying the Domain, or Spatial, Markov properties, at the critical points in the phase diagram for other settings, one has:

{\small \[
\left\{\!\begin{array}{ll@{}>{{}}l}
  \textit{RC}:   \phi_{ \{ q>4 \}  } \big[ \omega|_{G} = \cdot \big| \chi \big( \omega\big)    \equiv \xi \big] \neq \phi^{\xi}_{ \{ q>4\}  }   {\tiny \big[ \cdot \big]}   ,  \\ \\  \textit{DP}: \mu^{\tau}_{\mathcal{I}, \{ \sqrt{2-\sqrt{2-n}} \}^{-1} } \big[   \cdot |_{\mathcal{I}} | {\tiny \sigma^{\prime}_{\mathcal{I}} \equiv \sigma^{\prime}_{\mathcal{O}} } \text{ for } {\tiny \mathcal{I} \cap \mathcal{O} }     \big] \neq      \mu^{\tau\cup \tau^{\prime}}_{\mathcal{O},  \{ \sqrt{2-\sqrt{2-n}} \}^{-1}    } {\tiny \big[ \cdot \big]}    , \\ \\  \textit{6V}: \textbf{P}^{\xi}_{\{ a^2+ b^2 = c^2            \}     }  \big[ \text{ }  \cdot \text{ }  | \text{ }  {\tiny  h = \xi } \text{ } \mathrm{ on } \text{ }  {\tiny D^c \cup \partial D   }    ] \neq      \textbf{P}^{\xi_{\partial D}}_{ \{ a^2+ b^2 = c^2     \}    } {\tiny \big[     \cdot     \big]   }                            ,                                                                                            
\end{array}\right.
\]}

\bigskip 

\noindent at the critical points of the number of clusters $q$, the number of loops $n$ such that ${\tiny 0 \leq n < 2}$, and the free-fermion point of the planar Random-Cluster, Dilute Potts, and 6-vertex, models respectively, where,

{\small

\begin{align*}
  \phi_{ \{ q>4 \}  } {\tiny \big[ \cdot \big]} \equiv  \phi \big[ \cdot \text{ } \textit{with $q > 4$} \big]    , \end{align*}

  \begin{align*} \mu_{\{ \sqrt{2-\sqrt{2-n}} \}^{-1} } {\tiny \big[   \cdot \big]}  \equiv  \mu \big[   \cdot \text{ } \textit{with $x_c \big( n \big) =   \big\{ \sqrt{2-\sqrt{2-n}} \big\}^{-1} $} \big]  , \end{align*}

  \begin{align*}    \textbf{P}_{ \{ a^2+ b^2 = c^2     \}    } {\tiny \big[     \cdot   \big] }   \equiv   \textbf{P} \big[  \text{ }   \cdot   \text{ }  \textit{with $c^2 = a^2 + b^2$}  \big]        . \\ 
\end{align*}

}

\subsection{Main Results}

\subsubsection{Motivation}

\noindent Before introducing the primary probabilistic objects of interest that are related not only to previous results of the author, [35], but also to the discussion of macroscopic clouds of the near-critical FK-Ising model provided in [10], we draw the attention of the reader towards the fact that, in the bootstrap percolation setting, the notion of a macroscopic cloud is considered for vertices of a bootstrap percolation configuration as opposed to the edges of FK-Ising percolation configurations. Moreover, for the bootstrap percolation configurations whose vertices and all simultaneously switch together to a $'+1'$ label (hence indicating that a collection of sites within a finite volume become activated together), one can consider the following objects when formulating an answer related to Question 7 in [1] and Question 4 in [13] defined in the next section.

\subsubsection{Probabilistic objects associated with macroscopic clouds of vertices}

\noindent We demonstrate how the previously defined objects are related to the following objects introduced below.

\bigskip

\noindent \textbf{Definition} \textit{31} (\textit{the labels of each one of the vertices within a bootstrap percolation configuration over a finite volume that have not yet been activated to a $'+1'$ label at some strictly positive time}). Introduce,

{\small

\begin{align*}
         \big|  \mathscr{V}^{\prime} \big| \cdot \textbf{1} \big\{  \mathscr{V}^{\prime} \text{ } \textit{has support up to $t>0$}    \big\}                   \equiv     \big|  \mathscr{V}^{\prime} \big| \cdot \textbf{1} \big\{   \textit{there exists countably many vertices belonging to} \\ \textit{ $\mathscr{V}^{\prime}$ which are enclosed within the interior of a bootstrap percolation configuration at some $t>0$} \\ \textit{ $\sim \textbf{P}_t {\tiny \big[ \cdot \big]}$}    \big\}        , 
\end{align*}

}

\noindent corresponding to the set of vertices over $V {\tiny \big(} \textbf{Z}^2 {\tiny \big)}$ which all have a $'+1'$ label at the time $t$.

\bigskip 

\noindent \textbf{Definition} \textit{32} (\textit{the notion of a coupling for the dynamical elliptic percolation model under the bootstrap, as a function over the vertices of a percolation configuration, is not necessarily monotone as is the coupling associated with the macroscopic clouds of the near-critical FK-Ising model}). Introduce,

{\small

\begin{align*}
      \mathscr{C} \equiv   \textbf{P}_t \bigg[  \bigg|  \big| \mathscr{V} \big| \cdot \textbf{1} \big\{   \mathscr{V} \text{ } \textit{has support up to $t^{\prime} > t$}   \big\} -  \big|  \mathscr{V}^{\prime} \big| \cdot \textbf{1} \big\{  \mathscr{V}^{\prime} \text{ } \textit{has support up to $t>0$}    \big\} \bigg|   \big|  \big\{ \mu^{\prime} \big/ \mu  \big\}   \bigg]                                    , 
\end{align*}

}

\noindent for $\textbf{Z}^2 \supset  \mathscr{V} \supsetneq  \mathscr{V}^{\prime} \neq \emptyset$ conditioned on the graphical representation,

{\small

\begin{align*}
        \mu^{\prime} \big/ \mu  \equiv   \underset{i \geq 0 }{\sum} \delta_{{\tiny \big( X_i, T_i , R_i  \big) }}                \bigg/                    \underset{i \geq 0 }{\sum} \delta_{{\tiny \big( X_i, T_i , R_i , D_i  \big) }}                                               , 
\end{align*}

}

\noindent corresponding to the probability, conditionally upon the existence of the $\mu^{\prime} \big/ \mu$ defined above, of the difference between the number of vertices in a bootstrap percolation configuration which have $'+1'$ labels at times $t^{\prime},t$, respectively.

\bigskip

\noindent \textbf{Definition} \textit{33} (\textit{a projection along the vertices of bootstrap percolation configurations, as a surrogate to the projection along edges of percolation configurations for the FK-Ising model}). Recall that $\rho {\tiny \big( t_c \big)}$ is the time-dependent critical parameter corresponding to the density $\rho$ of the dynamical elliptic percolation model under the bootstrap provided in \textbf{Definition} \textit{22}. For $\textbf{P} \sim \textbf{P}_t$ introduce,

{\small

\begin{align*}
        \omega_{\rho {\tiny \big(} t {\tiny \big)}}       {\tiny \big(}  \textbf{P}   {\tiny \big)} {\tiny \big( x  \big)}      \equiv \textbf{1} \big\{            \textbf{P} {\tiny \big( x \big)}   \leq    \rho {\tiny \big(} t {\tiny \big)}      \big\}              , 
\end{align*}

}

\noindent for $x \in V {\tiny \big( } \textbf{Z}^2 {\tiny \big)}$ corresponding to the projection along the vertices of a bootstrap percolation configuration distributed according to $\textbf{P}_t {\tiny \big[ \cdot \big]}$.

\bigskip

\noindent \textbf{Definition} \textit{34} (\textit{near-critical behaviors of the above projection of vertices of bootstrap percolation configurations within the Alves, Amir, Baldasso, Teixeira critical window}). Fix $n \neq c_{10} >0$. From the critical window,

{\small \begin{align*}
   \bigg[  {\mathrm{sup}}   \big\{ t \in \textbf{R}_{+} : \textbf{P}_t \big[ \mathcal{C}^*  {\tiny \big( } 3 n , n {\tiny \big) } \big]     > 1 -   c_{10} \textit{ for some $n \geq 1$}     \big\}       ,            {\mathrm{inf}}   \big\{ t \in \textbf{R}_{+} : \textbf{P}_t \big[ \mathcal{C} {\tiny \big( } 3 n , n {\tiny \big) } \big]     > 1 - c_{10} \end{align*}

   \begin{align*}
\textit{ for some $n \geq 1$}     \big\}      \bigg]  =  {\tiny \big[ }        \mathcal{W}_- {\tiny \big( } t {\tiny \big)}  , \mathcal{W}_+ {\tiny \big( } t {\tiny \big)}    {\tiny \big]}  \equiv   {\tiny \big[ }        \mathcal{W}_-   , \mathcal{W}_+  {\tiny \big]} , 
\end{align*} 

\noindent for crossing events of the form,

{\small

\begin{align*}
 {\tiny \mathcal{C} \big( n , n \big) }  \equiv  \bigg\{     {\tiny \big\{ 0 \big\} \times \big[ 0 , m \big]      \overset{+,      [ 0 , n ] \times [ 0, m ]           }{\longleftrightarrow }            \big\{ n  \big\} \times \big[ 0 , m \big]        }         \bigg\}   \overset{(\textit{Duality})}{\Longleftrightarrow}
 {\tiny \mathcal{C}^{*} \big( n , n \big) } \equiv  \bigg\{     {\tiny    \big\{ 0 \big\} \times \big[ 0 , m \big]                    } \\ {\tiny  \overset{-,  * , [ 0 , n ] \times [ 0, m ]     \{ n \} \times [ 0 , m ]     }{\longleftrightarrow } }           {\tiny  \big\{ n \big\} \times \big[ 0 , m \big]                           }                    \bigg\}   ,  
\end{align*}

}

\noindent the limit of the above projection within ${\tiny \big[ }        \mathcal{W}_-   , \mathcal{W}_+  {\tiny \big]}$ is given as,

{\small

\begin{align*}
      \underset{\rho{\tiny \big( t \big)} \longrightarrow \rho{\tiny \big( t_c  \big)} }{\mathrm{lim}}  \omega_{\rho {\tiny \big(} t {\tiny \big)}}       {\tiny \big(}  \textbf{P}   {\tiny \big)} {\tiny \big( x  \big)}      \equiv  \underset{\rho{\tiny \big( t \big)} \longrightarrow \rho{\tiny \big( t_c  \big)} }{\mathrm{lim}}  \textbf{1} \big\{            \textbf{P} {\tiny \big( x \big)}   \leq    \rho {\tiny \big(} t {\tiny \big)}      \big\}    =   \underset{{\tiny  t } \longrightarrow {\tiny t_c  } }{\mathrm{lim}}  \textbf{1} \big\{            \textbf{P} {\tiny \big( x \big)}   \leq    \rho {\tiny \big(} t {\tiny \big)}      \big\}             . 
\end{align*}

}

\noindent \textbf{Definition} \textit{35} (\textit{given the projection on vertices of bootstrap percolation configurations, in addition to the probability introduced in \textbf{Definition} \textit{32} conditionally upon $\mu^{\prime} \big/ \mu$ a suitably defined stopping time must also be introduced, relative to the independent times at which the update rule is activated}). Introduce,

{\small

\begin{align*}
       T_x {\tiny \big( } \textbf{P} {\tiny \big)}    \equiv {{\mathrm{inf}} } \big\{         t < t_c : \omega_{\rho {\tiny \big( t \big)}} {\tiny \big( x \big)}  \in                   \mathcal{D}_x                          \big\}           , 
\end{align*}

}

\noindent corresponding to the stopping time of $\omega_{\rho {\tiny \big( t \big)}} {\tiny \big( x \big)} $ for which there exists a $+$ path of sites such that,

{\small

\begin{align*}
   \mathcal{D}_x                \equiv   \bigg\{  x^{\prime} \underset{V {\tiny \big(} \textbf{Z}^2 {\tiny \big)} \big/ x }{\overset{+}{\longleftrightarrow}} y       \bigg\}  ,
\end{align*}

}

\noindent where $x^{\prime}, y \in V {\tiny \big( } \textbf{Z}^2 {\tiny \big)}$.

\bigskip

\noindent \textbf{Remark} \textit{3.3.2.1}. In comparison to the macroscopic clouds of edges of the FK-Ising model and its accompanying near-critical regime, [10], one important difference to keep in mind with the macroscopic clouds of sites that will be introduced below for the dynamical elliptic percolation model under the bootstrap is that sites which are flipped to a $'+1'$ label by $\lambda$ never can return to having a $'-1'$ label. Intuitively, if one takes a time that is large enough, 

{\small

\begin{align*}
    \underset{t \longrightarrow + \infty}{\mathrm{lim}}          \textbf{P}_t \big[             \mathscr{D} \subsetneq \textbf{Z}^2 : \textit{none of the sites in $\mathscr{D}$ have a $'-1'$ label at $t$}             \big]       = 1    . 
\end{align*}

}

\noindent We formalize one implication of this key difference between percolation configurations that one encounters for the near-critical FK-Ising model and the dynamical elliptic percolation model under the bootstrap through the defined below. 

\bigskip

\noindent \textbf{Definition} \textit{36} (\textit{given the stopping time associated with bootstrap percolation configurations before the critical time threshold $t_c$, the update random variable for percolation configurations coincides with the times at which $\lambda$ is activated on sites with a $'-1'$ label}). Introduce,

{\small

\begin{align*}
  \mathcal{U}_x \equiv  \textbf{P}_t \big[   \textit{$x$ changes to a $'+1'$ label from a $'-1'$ label}     \text{ }   \big| \textit{$\lambda$ initiates a label changing event at $t$}  \big]          , 
\end{align*}

}

\noindent corresponding to the update random variable of $x$.

\bigskip

\noindent \textbf{Definition} \textit{37} (\textit{in addition to the above definition for the update rule of a site within a bootstrap percolation configuration, the site intensity parameter is also of great use for quantitatively characterizing how self-organized behavior emerges}). Introduce,

{\small

\begin{align*}
  \mathcal{I}_x  {\tiny \big(} \lambda {\tiny \big)}   \equiv           \textbf{P}_t \big[  \textit{$x$ has a site with a $'-1'$ label at the time $t$}     \big| \textit{$\lambda$ up to times $<t$} \big]        ,
\end{align*}

}

\noindent corresponding to the site intensity parameter as well as,

{\small

\begin{align*}
  \mathcal{I}_x  {\tiny \big(} \lambda {\tiny \big)} \big|_{t^{\prime}}   \equiv           \textbf{P}_t \big[  \textit{$x$ has a site with a $'-1'$ label at the time $t$}     \big| \textit{$\lambda$ up to times $ \leq t^{\prime} < t $} \big]        ,
\end{align*}

}

\noindent corresponding to the restriction of the above site intensity parameter up to some $t^{\prime}>0$. 

\bigskip

\noindent \textbf{Definition} \textit{38} (\textit{a formulation of the stopping time up to time $t$ as opposed to the stopping time provided in \textbf{Definition} \textit{35} up to the critical time threshold $t_c$}). Introduce,

{\small

\begin{align*}
       T_x {\tiny \big( } \textbf{P} {\tiny \big)}    \equiv {\underset{t >0}{\mathrm{inf}} } \big\{         t^{\prime} \in {\tiny \big[ 0 , t \big] } : \omega_{\rho {\tiny \big( t^{\prime} \big)}} {\tiny \big( x \big)}  \in                   \mathcal{D}_x  \big|_{t^{\prime}}                        \big\}           , 
\end{align*}

}

\noindent corresponding to the stopping time of $\omega_{\rho {\tiny \big( t \big)}} {\tiny \big( x \big)} $ for which there exists a $+$ path of sites such that,

{\small

\begin{align*}
   \mathcal{D}_x   \big|_{t^{\prime}}              \equiv   \bigg\{  x^{\prime} \underset{V {\tiny \big(} \textbf{Z}^2 {\tiny \big)} \big/ x }{\overset{+}{\longleftrightarrow}} y       \bigg\} \bigg|_{t^{\prime}}  \equiv   \bigg\{  \bigg\{ x^{\prime} \underset{V {\tiny \big(} \textbf{Z}^2 {\tiny \big)} \big/ x }{\overset{+}{\longleftrightarrow}} y   \bigg\} \text{ } \textit{up to $t^{\prime}$}    \bigg\}    ,
\end{align*}

}

\noindent where, as in the definition of $\mathcal{D}_x$, $x^{\prime}, y \in V {\tiny \big( } \textbf{Z}^2 {\tiny \big)}$.

\bigskip

\noindent \textbf{Definition} \textit{39} (\textit{macroscopic clouds of vertices, as a discrete analog to the macroscopic clouds of edges formulated by Duminil-Copin, Garban and Pete for the near-critical FK-Ising model}). Introduce,

{\small

\begin{align*}
      \mathrm{Cloud} {\tiny \big( x \big)}   \equiv \underset{f}{\bigcup}  \text{ }  \big\{   f \in V {\tiny \big(} \textbf{Z}^2 {\tiny \big)} : \textbf{P}_t  {\tiny \big(}   f                    {\tiny \big)} =    \textbf{P}_t  {\tiny \big(}            x       {\tiny \big)}        \big\}                 ,
\end{align*}

}

\noindent corresponding to macroscopic clouds of vertices for the bootstrap percolation setting.

\bigskip

\noindent \textbf{Definition} \textit{40} (\textit{the correlation length across which one expects for self-organization phenomena to occur in the bootstrap percolation setting}). Introduce,

{\small

\begin{align*}
    L_{\textit{Cloud}}     \equiv       \mathrm{inf} \big\{    t  < t_c  :     \textbf{P}_t \big[                   x_1 \underset{ \mathrm{Cloud} {\tiny \big( x \big)} }{\overset{+}{\longleftrightarrow}} x_2                                              \big]   > 0        \big\}             ,
\end{align*}

}

\noindent corresponding to the length for which a connectivity event between $x_1 \neq x_2 \in V {\tiny \big(} \textbf{Z}^2 {\tiny \big)}$ that is contained within $\mathrm{Cloud} {\tiny \big( x \big)}$.

\bigskip

\noindent Lastly, before stating the Main Results in the next section we draw the attention of the reader to the Markov property, and fundamentally how the dynamical elliptic percolation model under the bootstrap does not satisfy this property through its dependency on $\lambda$.

\bigskip 

\noindent \textbf{Definition} \textit{41} (\textit{the lack of a Markov type property for the dynamical elliptic percolation model under the bootstrap, and hence for its associated macroscopic clouds of sites}). Fix a nondecreasing event as introduced from previous results of the author as appearing in \textbf{Corollary} \textit{3.3.1.1}, \textbf{Proposition} \textit{3.3.1.1}, \textbf{Proposition} \textit{3.3.1.2} and \textbf{Corollary} \textit{3.3.2.6} from [35] in \textit{3.1.2}. Introduce, given the bootstrap percolation configurations $\omega_1  \equiv \omega_1 {\tiny \big( t_1 \big)}, \cdots, \omega_n \equiv \omega_n {\tiny \big( t_1  , \cdots , t_n \big)}, \omega_{n+1}  \equiv \omega_{n+1} {\tiny \big( t_1  , \cdots , t_n , t_{n+1} \big)}$, the probabilities,

{\small

\begin{align*}
 \textbf{P}_t          \big[               \omega_{n+1} \in      A     \big|  \omega_1 , \cdots , \omega_n  , \mu^{\prime} \big]          \neq   \textbf{P}_t       \big[                   \omega_{n+1} \in     A         \big| \omega_n   , \mu^{\prime} \big]  , 
\end{align*}

}

\noindent corresponding to the non-Markovian property underlying $\textbf{P}_t$ conditionally upon $\mu^{\prime}$.

\bigskip

\noindent \textbf{Definition} \textit{42} (\textit{the support of the update rule}). Introduce,

{\small

\begin{align*}
   \mathrm{supp} \text{ } \lambda \equiv \underset{t \in \textbf{R}}{\bigcup} \big\{ t : \lambda \text{ } \textit{can flip a site in a bootstrap percolation to a $'+1'$ label from a $'-1'$ label at $t$} \big\}   , 
\end{align*}

}

\noindent corresponding to the support of $\lambda$.

\bigskip

\noindent With the above objects we move to defining the Main Results of interest.

\subsubsection{Statements of the four Main Results}

\noindent We provide the following statements.

\bigskip

\noindent \textbf{Theorem} \textit{3.3.3.1} (\textit{the up to constants estimate for the site-dependent specific heat function in the bootstrap percolation setting is determined by a supremum over influence terms and probabilities, which establishes the existence of macroscopic clouds of vertices}). Fix an update rule $\lambda$, a $t$ taken sufficiently large and a nondecreasing event $A$. One has that,

{\small

\begin{align*}
      \underset{x \in V ( \textbf{Z}^2 )}{\sum}    \bigg\{ \underset{\lambda : \text{ }  \mathrm{supp} \text{ } \lambda \in ( 0 , + \infty ) }{\bigcup}      \mathcal{I}_x  {\tiny \big(} \lambda {\tiny \big)}  \bigg\}    \asymp \underset{t}{\sum}  \bigg\{      \underset{\mathscr{V}^{\prime}_t : \mathscr{V}^{\prime}_t \subsetneq         V ( \textbf{Z}^2 )     }{\underset{x_t \in \mathscr{V}^{\prime}_t}{\sum}}  \big\{   \underset{t}{\mathrm{sup}}    \text{ } \mathrm{Inf}_t  \big[        x_t    , A  \big| \mu^{\prime}   { \big] }               \big\}^{\# \{ t : t \in \mathrm{supp} \text{ } \lambda \} } \\ \times   \underset{t}{\mathrm{sup}}     \big\{               \textbf{P}_t        \big[ x_t ,  A  \big| \mu^{\prime}   \big]                   \big\}^{\# \{ t : t \in \mathrm{supp} \text{ } \lambda, \text{ } \textit{$t$ is pivotal} \} }                               \bigg\}   , 
\end{align*}

}

\noindent corresponding to an up to constants estimate for the summation of the specific heat over $\textbf{Z}^2$.

\bigskip

\noindent \textbf{Theorem} \textit{3.3.3.2} (\textit{the aforementioned up to constants estiamte on the site-dependent specific heat functional in the bootstrap percolation setting can be further leveraged for obtaining estimates on objects related to the probability of clouds of vertices forming within the Alves, Amir, Baldasso, Teixeira critical window}). Recall the critical window ${\tiny \big[ }        \mathcal{W}_-   , \mathcal{W}_+  {\tiny \big]}$. There exists constants $C {\tiny \big( t_1 , A \big)}, \cdots, C {\tiny \big( t_1 , \cdots , t_n , A \big)}, C^{\prime} {\tiny \big( t_1 , A \big)}, \cdots, C^{\prime} {\tiny \big( t_1 , \cdots , t_n , A \big)}$ for which one has that,

{\small

\begin{align*}
 \frac{\mathrm{d}}{\mathrm{d} t  }  \bigg\{   \frac{\mathrm{d}}{\mathrm{d} \rho } \bigg\{    \underset{x \in V ( \textbf{Z}^2 )}{\sum}    \bigg\{ \underset{\lambda : \text{ }  \mathrm{supp} \text{ } \lambda \in ( 0 , + \infty ) }{\bigcup}    \mathcal{I}_x  {\tiny \big(} \lambda {\tiny \big)}  \bigg\}  \bigg\} \bigg\}   \asymp          \underset{\mathscr{V}^{\prime}_{t_n} : \mathscr{V}^{\prime}_{t_n} \subsetneq V ( \textbf{Z}^2 ) }{\underset{ x_{t_n} \in \mathscr{V}^{\prime}_{t_n} }{\underset{\vdots}{\underset{\mathscr{V}^{\prime}_{t_1} : \mathscr{V}^{\prime}_{t_1} \subsetneq                 V ( \textbf{Z}^2 )    }{\underset{x_{t_1} \in \mathscr{V}^{\prime}_{t_1}}{\sum}}}}}         \bigg\{   \frac{ C {\tiny \big( t_1 , A \big)} \times \cdots  }{ C^{\prime} {\tiny \big( t_1 , \mathscr{E} \big)} \times \cdots  }  \\ \\   \frac{ \cdots  \times C   {\tiny \big( t_1 , \cdots , t_n , A \big)}  }{ \cdots  \times C^{\prime}   {\tiny \big( t_1 , \cdots , t_n , \mathscr{E} \big)}  }     \bigg\}   , \\   \end{align*}

}

\noindent corresponding to the up to constants estimate for the second order mixed derivative of the site dependent specific heat functional.

\bigskip

\noindent \textbf{Corollary} \textit{3.3.3.1} (\textit{the up to constants estimates on both the specific heat and the mixed second order derivative of the specific heat provided above raise implications regarding the combinatorial up to constants estimates for $\mathscr{C}$, in addition to the number of macroscopic clouds of vertices when approaching $t_c$ from subcriticality in the Alves, Amir, Baldasso, Teixeira critical window, which establishes properties related to the uniqueness of macroscopic clouds of vertices}). To quantify the number of macroscopic clouds near $t_c$ one has that,

{\small

\begin{align*}
    \mathscr{C} \asymp  \bigg\{     \underset{v \neq f  \in V ( \textbf{Z}^2)}{\bigcup }       \# \big\{ \textbf{P} : {\tiny \big\{   } \textbf{P}  \text{ } \textit{has support over finite volumes of $\textbf{Z}^2$} {\tiny \big\} }  ,    {\tiny \big\{ }   \textbf{P} {\tiny \big(} v {\tiny \big)} = \textbf{P}    {\tiny \big(} f {\tiny \big)}                    {\tiny   \big\}   }                               \big\}  \bigg\} ^{-1}       , 
\end{align*}

}

\noindent corresponding to the up to constants estimate for the conditionally defined probability provided in \textbf{Definition} \textit{32}.

\bigskip

\noindent \textbf{Corollary} \textit{3.3.3.2} (\textit{couplings that are not necessarily monotone in the bootstrap percolation setting are related to the number of new vertices that can appear in a bootstrap percolation configuration given a sequence of times for $\lambda$}). Fix the same $t$ provided in \textbf{Theorem} \textit{1} and a sequence of annuli $\Lambda_t \subsetneq \Lambda \subset \textbf{Z}^2$. Given the collection of bootstrap percolation configurations $\big\{ \omega_t  \big\}_{t \geq 0}$ distributed according to $\textbf{P}_t$ one has that,

{\small

\begin{align*}
        \bigg\{   \bigg|  \frac{\omega_{t+1}}{\omega_t}   \bigg|   \bigg\}_{1 \leq t < t+1 \leq \# \{ t : t \in \mathrm{supp} \text{ } \lambda \}} \asymp                      \frac{\mathrm{d}}{\mathrm{d} t  }  \bigg\{   \frac{\mathrm{d}}{\mathrm{d} \rho } \bigg\{    \underset{x \in V ( \textbf{Z}^2 )}{\sum}    \bigg\{ \underset{\lambda : \text{ }  \mathrm{supp} \text{ } \lambda \in ( 0 , + \infty ) }{\bigcup}    \mathcal{I}_x  {\tiny \big(} \lambda {\tiny \big)}  \bigg\}  \bigg\} \bigg\}           . 
\end{align*}

}

\section{Arguments of Main Results}

\subsection{\textbf{Theorem} \textit{3.3.3.1}}

\noindent \textit{Proof of Theorem 3.3.3.1}. By direct computation observe $(\textbf{1}) \asymp (\textbf{2}) \asymp (\textbf{3}) \asymp (\textbf{4}) \asymp (\textbf{5}) \asymp (\textbf{6}) \asymp (\textbf{7}) \asymp (\textbf{8}) \asymp (\textbf{9}) \asymp 1$ where,

{\small

\begin{align*}
   (\textbf{1}) \equiv   \underset{x \in V ( \textbf{Z}^2 )}{\sum}    \bigg\{ \underset{\lambda : \text{ }  \mathrm{supp} \text{ } \lambda \in ( 0 , + \infty ) }{\bigcup}      \mathcal{I}_x  {\tiny \big(} \lambda {\tiny \big)}  \bigg\}  \bigg/ \bigg( \underset{t}{\sum}  \bigg\{      \underset{\mathscr{V}^{\prime}_t : \mathscr{V}^{\prime}_t \subsetneq            V ( \textbf{Z}^2 )         }{\underset{x_t \in \mathscr{V}^{\prime}_t}{\sum}}  \big\{   \underset{t}{\mathrm{sup}}    \text{ } \mathrm{Inf}_t  \big[        x_t    , A  \big| \mu^{\prime}   { \big] }               \big\}^{\# \{ t : t \in \mathrm{supp} \text{ } \lambda \} } \\ \times  \underset{t}{\mathrm{sup}}     \big\{               \textbf{P}_t        \big[ x_t ,   A  \big| \mu^{\prime}   \big]                   \big\}^{\# \{ t : t \in \mathrm{supp} \text{ } \lambda, \text{ } \textit{$t$ is pivotal} \} }                               \bigg\} \bigg) \\   \asymp  (\textbf{2}) \equiv  \underset{x \in V ( \textbf{Z}^2 )}{\sum}    \bigg\{ \underset{\lambda : \text{ }  \mathrm{supp} \text{ } \lambda \in ( 0 , + \infty ) }{\bigcup}      \mathcal{I}_x  {\tiny \big(} \lambda {\tiny \big)}  \bigg\}  \bigg/   \bigg(             \underset{\mathscr{V}^{\prime}_{t_1} : \mathscr{V}^{\prime}_{t_1} \subsetneq             V ( \textbf{Z}^2 )         }{\underset{x_{t_1} \in \mathscr{V}^{\prime}_{t_1}}{\sum}}  \big\{   \underset{t_1}{\mathrm{sup}}    \text{ } \mathrm{Inf}_{t_1}  \big[        x_{t_1}    , A  \big| \mu^{\prime}   { \big] }               \big\}^{\# \{ t_1 : t_1 \in \mathrm{supp} \text{ } \lambda \} } \end{align*}

     \begin{align*} \\  \times  \underset{t_1 }{\mathrm{sup}}     \big\{               \textbf{P}_{t_1}        \big[ x_{t_1} ,  A  \big| \mu^{\prime}   \big]                   \big\}^{\# \{ t_1 : t_1 \in \mathrm{supp} \text{ } \lambda, \text{ } \textit{$t_1$ is pivotal} \} }      + \underset{\mathscr{V}^{\prime}_{t_2} : \mathscr{V}^{\prime}_{t_2} \subsetneq V ( \textbf{Z}^2 )  }{\underset{x_{t_2} \in \mathscr{V}^{\prime}_{t_2}}{\underset{\mathscr{V}^{\prime}_{t_1} : \mathscr{V}^{\prime}_{t_1} \subsetneq                 V ( \textbf{Z}^2 )    }{\underset{x_{t_1} \in \mathscr{V}^{\prime}_{t_1}}{\sum}}}}  \big\{   \underset{t_2 > t_1 }{\mathrm{sup}}    \text{ } \mathrm{Inf}_{t_2}  \big[        x_{(t_1 , t_2 ) }   ,  \\ \\ A  \big| \mu^{\prime}   { \big] }               \big\}^{\# \{ t_1 < t_2 : t_1 , t_2 \in \mathrm{supp} \text{ } \lambda \} } \cdot   \underset{t_2>t_1 }{\mathrm{sup}}     \big\{               \textbf{P}_{t_2}        \big[ x_{(t_1 , t_2 ) } ,  A  \big| \mu^{\prime}   \big]                   \big\}^{\# \{ t_1 < t_2 : t_1 , t_2 \in \mathrm{supp} \text{ } \lambda, \text{ } \textit{$t_1, t_2$ are pivotal} \} }                                + \end{align*}

     \begin{align*} \cdots      +       \underset{\mathscr{V}^{\prime}_{t_n} : \mathscr{V}^{\prime}_{t_n} \subsetneq V ( \textbf{Z}^2 ) }{\underset{ x_{t_n} \in \mathscr{V}^{\prime}_{t_n} }{\underset{\vdots}{\underset{\mathscr{V}^{\prime}_{t_1} : \mathscr{V}^{\prime}_{t_1} \subsetneq                 V ( \textbf{Z}^2 )    }{\underset{x_{t_1} \in \mathscr{V}^{\prime}_{t_1}}{\sum}}}}}       \big\{   \underset{t_n > \cdots  > t_1 }{\mathrm{sup}}    \text{ } \mathrm{Inf}_{t_n}  \big[        x_{(t_1 , \cdots , t_n )}   ,   A  \big| \mu^{\prime}   { \big] }               \big\}^{\# \{ t_1, t_2 : t_1 , t_2 \in \mathrm{supp} \text{ } \lambda \} } \cdot     \underset{t_n > \cdots  > t_1 }{\mathrm{sup}}     \big\{               \textbf{P}_{t_n}        \big[ x_{(t_1, \cdots } \\ , t_n)  ,  A  \big| \mu^{\prime}   \big]                   \big\}^{\# \{ t_1 < \cdots < t_n : t_1 , \cdots , t_n \in \mathrm{supp} \text{ } \lambda, \text{ } \textit{$t_1, \cdots , t_n$ are pivotal} \} }                                                                  \bigg)       
\end{align*}

\begin{align*}
    \\ \asymp (\textbf{3}) \equiv   \bigg\{           \underset{\mathscr{V}^{\prime}_{t_1} : \mathscr{V}^{\prime}_{t_1} \subsetneq             V ( \textbf{Z}^2 )         }{\underset{x_{t_1} \in \mathscr{V}^{\prime}_{t_1}}{\sum}}  \big\{   \underset{t_1}{\mathrm{sup}}    \text{ } \mathrm{Inf}_{t_1}  \big[        x_{t_1}    , A  \big| \mu^{\prime}   { \big] }               \big\}^{\# \{ t_1 : t_1 \in \mathrm{supp} \text{ } \lambda \} } \cdot  \underset{t_1 }{\mathrm{sup}}     \big\{               \textbf{P}_{t_1}        \big[ x_{t_1} ,  A  \big| \mu^{\prime}   \big]                   \big\}^{\# \{ t_1 : t_1 \in \mathrm{supp} \text{ } \lambda, \text{ } \textit{$\cdots$ } }  \end{align*}
    
    \begin{align*} \cdots \textit{$t_1$ is pivotal} \}  \bigg/ \bigg( \underset{x \in V ( \textbf{Z}^2 )}{\sum}    \bigg\{ \underset{\lambda : \text{ }  \mathrm{supp} \text{ } \lambda \in ( 0 , + \infty ) }{\bigcup}      \mathcal{I}_x  {\tiny \big(} \lambda {\tiny \big)}  \bigg\} \bigg)   \end{align*}

    \begin{align*}  \\   + \underset{\mathscr{V}^{\prime}_{t_2} : \mathscr{V}^{\prime}_{t_2} \subsetneq V ( \textbf{Z}^2 )  }{\underset{x_{t_2} \in \mathscr{V}^{\prime}_{t_2}}{\underset{\mathscr{V}^{\prime}_{t_1} : \mathscr{V}^{\prime}_{t_1} \subsetneq                 V ( \textbf{Z}^2 )    }{\underset{x_{t_1} \in \mathscr{V}^{\prime}_{t_1}}{\sum}}}}  \big\{   \underset{t_2 > t_1 }{\mathrm{sup}}    \text{ } \mathrm{Inf}_{t_2}  \big[        x_{(t_1 , t_2 ) }   ,   A  \big| \mu^{\prime}   { \big] }               \big\}^{\# \{ t_1 < t_2 : t_1 , t_2 \in \mathrm{supp} \text{ } \lambda \} } \cdot   \underset{t_2>t_1 }{\mathrm{sup}}     \big\{               \textbf{P}_{t_2}        \big[ x_{(t_1 , t_2 ) } \\  ,  A  \big| \mu^{\prime}   \big]                   \big\}^{\# \{ t_1 < t_2 : t_1 , t_2 \in \mathrm{supp} \text{ } \lambda, \text{ } \textit{$t_1, t_2$ are pivotal} \} }                         \bigg/ \bigg( \underset{x \in V ( \textbf{Z}^2 )}{\sum}    \bigg\{ \underset{\lambda : \text{ }  \mathrm{supp} \text{ } \lambda \in ( 0 , + \infty ) }{\bigcup}      \mathcal{I}_x  {\tiny \big(} \lambda {\tiny \big)}  \bigg\} \bigg)     \\   \\   + \cdots      +       \underset{\mathscr{V}^{\prime}_{t_n} : \mathscr{V}^{\prime}_{t_n} \subsetneq V ( \textbf{Z}^2 ) }{\underset{ x_{t_n} \in \mathscr{V}^{\prime}_{t_n} }{\underset{\vdots}{\underset{\mathscr{V}^{\prime}_{t_1} : \mathscr{V}^{\prime}_{t_1} \subsetneq                 V ( \textbf{Z}^2 )    }{\underset{x_{t_1} \in \mathscr{V}^{\prime}_{t_1}}{\sum}}}}}       \big\{   \underset{t_n > \cdots  > t_1 }{\mathrm{sup}}    \text{ } \mathrm{Inf}_{t_n}  \big[        x_{(t_1 , \cdots , t_n )}  ,   A  \big| \mu^{\prime}   { \big] }               \big\}^{\# \{ t_1, t_2 : t_1 , t_2 \in \mathrm{supp} \text{ } \lambda \} } \end{align*}

    \begin{align*} \times      \underset{t_n > \cdots  > t_1 }{\mathrm{sup}}     \big\{               \textbf{P}_{t_n}        \big[ x_{(t_1, \cdots , t_n)}   ,  A  \big| \mu^{\prime}   \big]                   \big\}^{\# \{ t_1 < \cdots < t_n : t_1 , \cdots , t_n \in \mathrm{supp} \text{ } \lambda, \text{ } \textit{$t_1, \cdots , t_n$ are pivotal} \} }                    \end{align*}

    \begin{align*} \\  \bigg/   \bigg(                 \underset{x \in V ( \textbf{Z}^2 )}{\sum}    \bigg\{ \underset{\lambda : \text{ }  \mathrm{supp} \text{ } \lambda \in ( 0 , + \infty ) }{\bigcup}      \mathcal{I}_x  {\tiny \big(} \lambda {\tiny \big)}  \bigg\}     \bigg)     \bigg\}^{-1}        
\end{align*}

\begin{align*}
    \\ \underset{\big( \mathscr{E}_{\mathcal{I}} \equiv   \textbf{P}_t \big[  \textit{$x$ has a site with a $'-1'$ label at the time $t$}     \big| \textit{$\lambda$ up to times $<t$} \big]        \big) }{\asymp}  (\textbf{4}) \end{align*}

    \begin{align*} \\ \equiv             \bigg\{                                   \underset{\mathscr{V}^{\prime}_{t_1} : \mathscr{V}^{\prime}_{t_1} \subsetneq             V ( \textbf{Z}^2 )         }{\underset{x_{t_1} \in \mathscr{V}^{\prime}_{t_1}}{\sum}}  \big\{   \underset{t_1}{\mathrm{sup}}    \text{ } \mathrm{Inf}_{t_1}  \big[        x_{t_1}    , A   \big| \mu^{\prime}   { \big] }               \big\}^{\# \{ t_1 : t_1 \in \mathrm{supp} \text{ } \lambda \} } \cdot  \underset{t_1 }{\mathrm{sup}}     \big\{               \textbf{P}_{t_1}        \big[ x_{t_1} ,  A  \big/  \mathscr{E}_{\mathcal{I}}  \big| \mu^{\prime}   \big]                   \big\}^{\# \{ t_1 : t_1  \textit{$\cdots$} }  \end{align*}

    \begin{align*} \cdots \textit{ $ \in \mathrm{supp} \text{ } \lambda, \text{ } t_1$ is pivotal} \}   +   \underset{\mathscr{V}^{\prime}_{t_2} : \mathscr{V}^{\prime}_{t_2} \subsetneq V ( \textbf{Z}^2 )  }{\underset{x_{t_2} \in \mathscr{V}^{\prime}_{t_2}}{\underset{\mathscr{V}^{\prime}_{t_1} : \mathscr{V}^{\prime}_{t_1} \subsetneq                 V ( \textbf{Z}^2 )    }{\underset{x_{t_1} \in \mathscr{V}^{\prime}_{t_1}}{\sum}}}}  \big\{   \underset{t_2 > t_1 }{\mathrm{sup}}    \text{ } \mathrm{Inf}_{t_2}  \big[        x_{(t_1 , t_2 ) }   ,   A   \big| \mu^{\prime}   { \big] }               \big\}^{\# \{ t_1 < t_2 : t_1 , t_2 \in \mathrm{supp} \text{ } \lambda \} } \end{align*}

    \begin{align*} \\ \times  \underset{t_2>t_1 }{\mathrm{sup}}     \big\{               \textbf{P}_{t_2}        \big[ x_{(t_1 , t_2 ) }  ,  A  \big/ \mathscr{E}_{\mathcal{I}}  \big| \mu^{\prime}   \big]                   \big\}^{\# \{ t_1 < t_2 : t_1 , t_2 \in \mathrm{supp} \text{ } \lambda, \text{ } \textit{$t_1, t_2$ are pivotal} \} }      \end{align*}

    \begin{align*} + \cdots      +      \underset{\mathscr{V}^{\prime}_{t_n} : \mathscr{V}^{\prime}_{t_n} \subsetneq V ( \textbf{Z}^2 ) }{\underset{ x_{t_n} \in \mathscr{V}^{\prime}_{t_n} }{\underset{\vdots}{\underset{\mathscr{V}^{\prime}_{t_1} : \mathscr{V}^{\prime}_{t_1} \subsetneq                 V ( \textbf{Z}^2 )    }{\underset{x_{t_1} \in \mathscr{V}^{\prime}_{t_1}}{\sum}}}}}       \big\{   \underset{t_n > \cdots  > t_1 }{\mathrm{sup}}    \text{ } \mathrm{Inf}_{t_n}  \big[        x_{(t_1 , \cdots , t_n ) }  ,   A  \big| \mu^{\prime}   { \big] }               \big\}^{\# \{ t_1, t_2 : t_1 , t_2 \in \mathrm{supp} \text{ } \lambda \} } \end{align*}
    
    \begin{align*} \times      \underset{t_n > \cdots  > t_1 }{\mathrm{sup}}     \big\{               \textbf{P}_{t_n}        \big[ x_{(t_1, \cdots , t_n)}   ,  A \big/ \mathscr{E}_{\mathcal{I}}  \big| \mu^{\prime}   \big]                   \big\}^{\# \{ t_1 < \cdots < t_n : t_1 , \cdots , t_n \in \mathrm{supp} \text{ } \lambda, \text{ } \textit{$t_1, \cdots$}} \\ \textit{$, t_n$ are pivotal} \}                           \bigg\}^{-1}                                                                              
\end{align*}

\begin{align*}
    \\      \underset{\big(     \textbf{P}_{t_n}        [ x_{(t_1, \cdots, t_n)} ,  A  /  \mathscr{E}_{\mathcal{I}}  | \mu^{\prime}   ]               \asymp  \delta_{t_n}  [  A  /  \mathscr{E}_{\mathcal{I}}    ,   | \mu^{\prime}  ]     \big)}{\underset{\vdots }{\underset{\big(       \textbf{P}_{t_2}      [ x_{(t_1, t_2)} ,  A  /  \mathscr{E}_{\mathcal{I}}  | \mu^{\prime}  ]              \asymp  \delta_{t_2}  [  A  /  \mathscr{E}_{\mathcal{I}}    ,   | \mu^{\prime}  ]    \big)}{\underset{\big(   \textbf{P}_{t_1}       [ x_{t_1} ,  A  /  \mathscr{E}_{\mathcal{I}}  | \mu^{\prime}  ]        \asymp    \delta_{t_1} [   A  /  \mathscr{E}_{\mathcal{I}}    ,   | \mu^{\prime}  ]   \big)}{\asymp}}}}  (\textbf{5}) \end{align*}

    \begin{align*}  \equiv   \bigg\{                                   \underset{\mathscr{V}^{\prime}_{t_1} : \mathscr{V}^{\prime}_{t_1} \subsetneq             V ( \textbf{Z}^2 )         }{\underset{x_{t_1} \in \mathscr{V}^{\prime}_{t_1}}{\sum}}  \big\{   \underset{t_1}{\mathrm{sup}}    \text{ } \mathrm{Inf}_{t_1}  \big[        x_{t_1}    , A   \big| \mu^{\prime}   { \big] }               \big\}^{\# \{ t_1 : t_1 \in \mathrm{supp} \text{ } \lambda \} } \cdot  \underset{t_1 }{\mathrm{sup}}     \big\{               \textbf{P}_{t_1}        \big[ x_{t_1} ,  A  \big/  \mathscr{E}_{\mathcal{I}}  \big| \mu^{\prime}   \big]                   \big\}^{\# \{ t_1 : t_1  \textit{$\cdots$} }  \end{align*}

    \begin{align*} \\ \cdots \textit{$ \in \mathrm{supp} \text{ } \lambda, \text{ } t_1$ is pivotal} \}   +   \underset{\mathscr{V}^{\prime}_{t_2} : \mathscr{V}^{\prime}_{t_2} \subsetneq V ( \textbf{Z}^2 )  }{\underset{x_{t_2} \in \mathscr{V}^{\prime}_{t_2}}{\underset{\mathscr{V}^{\prime}_{t_1} : \mathscr{V}^{\prime}_{t_1} \subsetneq                 V ( \textbf{Z}^2 )    }{\underset{x_{t_1} \in \mathscr{V}^{\prime}_{t_1}}{\sum}}}}  \big\{   \underset{t_2 > t_1 }{\mathrm{sup}}    \text{ } \mathrm{Inf}_{t_2}  \big[        x_{(t_1 , t_2 ) }   ,   A   \big| \mu^{\prime}   { \big] }               \big\}^{\# \{ t_1 < t_2 : t_1 ,  \cdots } \end{align*}

    \begin{align*} \\ \cdots  t_2 \in \mathrm{supp} \text{ } \lambda \} \cdot   \underset{t_2>t_1 }{\mathrm{sup}}     \big\{               \textbf{P}_{t_2}        \big[ x_{(t_1 , t_2 ) }  ,  A  \big/ \mathscr{E}_{\mathcal{I}}  \big| \mu^{\prime}   \big]                   \big\}^{\# \{ t_1 < t_2 : t_1 , t_2 \in \mathrm{supp} \text{ } \lambda, \text{ } \textit{$t_1, t_2$ are pivotal} \} }      \end{align*}

    \begin{align*} \\ + \cdots      +      \underset{\mathscr{V}^{\prime}_{t_n} : \mathscr{V}^{\prime}_{t_n} \subsetneq V ( \textbf{Z}^2 ) }{\underset{ x_{t_n} \in \mathscr{V}^{\prime}_{t_n} }{\underset{\vdots}{\underset{\mathscr{V}^{\prime}_{t_1} : \mathscr{V}^{\prime}_{t_1} \subsetneq                 V ( \textbf{Z}^2 )    }{\underset{x_{t_1} \in \mathscr{V}^{\prime}_{t_1}}{\sum}}}}}       \big\{   \underset{t_n > \cdots  > t_1 }{\mathrm{sup}}    \text{ } \mathrm{Inf}_{t_n}  \big[        x_{(t_1 , \cdots , t_n ) }  ,   A  \big| \mu^{\prime}   { \big] }               \big\}^{\# \{ t_1, t_2 : t_1 , t_2 \in \mathrm{supp} \text{ } \lambda \} } \end{align*}
    
    \begin{align*} \times      \underset{t_n > \cdots  > t_1 }{\mathrm{sup}}     \big\{              \delta_{t_n}  \big[   A  /  \mathscr{E}_{\mathcal{I}}    ,   | \mu^{\prime}  \big]                    \big\}^{\# \{ t_1 < \cdots < t_n : t_1 , \cdots , t_n \in \mathrm{supp} \text{ } \lambda, \text{ } \textit{$t_1, \cdots$}} \\ \\  \textit{, $t_n$ are pivotal} \}                           \bigg\}^{-1}                                                                              
\end{align*}

\begin{align*}
    \\ \overset{(\textbf{Definition} \text{ } \textit{25})}{\asymp}  (\textbf{6}) \equiv   \bigg\{    \underset{\mathscr{V}^{\prime}_{t_1} : \mathscr{V}^{\prime}_{t_1} \subsetneq             V ( \textbf{Z}^2 )         }{\underset{x_{t_1} \in \mathscr{V}^{\prime}_{t_1}}{\sum}}    \big\{   \underset{t_1}{\mathrm{sup}}                       \mathrm{Var}_{t_1}  \big[      A  /  \mathscr{E}_{\mathcal{I}}      \big| \mu^{\prime}  \big]                                  \big\}             +   \underset{\mathscr{V}^{\prime}_{t_2} : \mathscr{V}^{\prime}_{t_2} \subsetneq V ( \textbf{Z}^2 )  }{\underset{x_{t_2} \in \mathscr{V}^{\prime}_{t_2}}{\underset{\mathscr{V}^{\prime}_{t_1} : \mathscr{V}^{\prime}_{t_1} \subsetneq                 V ( \textbf{Z}^2 )    }{\underset{x_{t_1} \in \mathscr{V}^{\prime}_{t_1}}{\sum}}}}  \big\{  \underset{t_2 > t_1}{\mathrm{sup}}         \mathrm{Var}_{t_2}  \big[      A  /     \end{align*}

    \begin{align*}  \mathscr{E}_{\mathcal{I}}    \big| \mu^{\prime}  \big]           \big\}       + \cdots  +                                                             \underset{\mathscr{V}^{\prime}_{t_n} : \mathscr{V}^{\prime}_{t_n} \subsetneq V ( \textbf{Z}^2 ) }{\underset{ x_{t_n} \in \mathscr{V}^{\prime}_{t_n} }{\underset{\vdots}{\underset{\mathscr{V}^{\prime}_{t_1} : \mathscr{V}^{\prime}_{t_1} \subsetneq                 V ( \textbf{Z}^2 )    }{\underset{x_{t_1} \in \mathscr{V}^{\prime}_{t_1}}{\sum}}}}}   \big\{                                                               \underset{t_n >  \cdots > t_1}{\mathrm{sup}}       \mathrm{Var}_{t_n}  \big[     A  /  \mathscr{E}_{\mathcal{I}}        \big| \mu^{\prime}  \big]                      \big\}        \bigg\}^{-1}                     
\end{align*}

\begin{align*}
    \\  \asymp (\textbf{7})                      \equiv    \bigg\{    \underset{\mathscr{V}^{\prime}_{t_1} : \mathscr{V}^{\prime}_{t_1} \subsetneq             V ( \textbf{Z}^2 )         }{\underset{x_{t_1} \in \mathscr{V}^{\prime}_{t_1}}{\sum}}    \bigg\{   \underset{t_1}{\mathrm{sup}}                       \mathrm{Var}_{t_1}  \big[      A   \big| \mu^{\prime}  \big]                      \bigg/     \mathrm{Var}_{t_1}  \big[     \mathscr{E}_{\mathcal{I}}      \big| \mu^{\prime}  \big]                                         \bigg\}             +   \underset{\mathscr{V}^{\prime}_{t_2} : \mathscr{V}^{\prime}_{t_2} \subsetneq V ( \textbf{Z}^2 )  }{\underset{x_{t_2} \in \mathscr{V}^{\prime}_{t_2}}{\underset{\mathscr{V}^{\prime}_{t_1} : \mathscr{V}^{\prime}_{t_1} \subsetneq                 V ( \textbf{Z}^2 )    }{\underset{x_{t_1} \in \mathscr{V}^{\prime}_{t_1}}{\sum}}}}  \bigg\{  \underset{t_2 > t_1}{\mathrm{sup}}         \mathrm{Var}_{t_2}  \big[      A    \end{align*}

    \begin{align*}      \big| \mu^{\prime}  \big]      \bigg/     \mathrm{Var}_{t_2}  \big[       \mathscr{E}_{\mathcal{I}}      \big| \mu^{\prime} \big]    \bigg\}       + \cdots  +                                                             \underset{\mathscr{V}^{\prime}_{t_n} : \mathscr{V}^{\prime}_{t_n} \subsetneq V ( \textbf{Z}^2 ) }{\underset{ x_{t_n} \in \mathscr{V}^{\prime}_{t_n} }{\underset{\vdots}{\underset{\mathscr{V}^{\prime}_{t_1} : \mathscr{V}^{\prime}_{t_1} \subsetneq                 V ( \textbf{Z}^2 )    }{\underset{x_{t_1} \in \mathscr{V}^{\prime}_{t_1}}{\sum}}}}}   \bigg\{                                                               \underset{t_n >  \cdots > t_1}{\mathrm{sup}}       \mathrm{Var}_{t_n}  \big[     A     \big| \mu^{\prime}  \big] \bigg/    \mathrm{Var}_{t_n}  \big[   \mathscr{E}_{\mathcal{I}}        \big| \mu^{\prime}  \big]                      \bigg\}        \bigg\}^{-1}                                               
\end{align*}

\begin{align*}
    \\  \asymp (\textbf{8}) \equiv              \bigg\{    \underset{1 \leq t_1 < t_2 < \cdots < t_n \leq n}{\prod}        \mathrm{sup} \bigg\{           \mathrm{Var}_{t_1}  \big[     A     \big| \mu^{\prime}  \big] \bigg/    \mathrm{Var}_{t_1}  \big[   \mathscr{E}_{\mathcal{I}}        \big| \mu^{\prime}  \big]    , \cdots ,        \mathrm{Var}_{t_n}  \big[     A     \\ \big| \mu^{\prime}  \big] \bigg/    \mathrm{Var}_{t_n}  \big[   \mathscr{E}_{\mathcal{I}}        \big| \mu^{\prime}  \big]                                                \bigg\}^n              \bigg\}^{-1}    \end{align*}

    \begin{align*} \\ \asymp (\textbf{9}) \equiv      \bigg\{  \underset{1 \leq t_1 < t_2 < \cdots < t_n \leq n}{\prod}        \mathrm{sup}    \bigg\{        \mathrm{Var}_{t_1}  \big[     A     \big| \mu^{\prime}  \big] \bigg/    \mathrm{Var}_{t_1}  \big[   \mathscr{E}_{\mathcal{I}}        \big| \mu^{\prime}  \big]  \bigg\}^{-1}  , \cdots ,  \bigg\{       \mathrm{Var}_{t_n}  \big[     A     \\ \big| \mu^{\prime}  \big] \bigg/    \mathrm{Var}_{t_n}  \big[   \mathscr{E}_{\mathcal{I}}        \big| \mu^{\prime}  \big]   \bigg\}^{-1}                                             \bigg\}^n                                                                                                                      
\end{align*}

\begin{align*}
    \asymp 1 , 
\end{align*}

}

\noindent from which we conclude the argument. \boxed{}

\subsection{\textbf{Theorem} \textit{3.3.3.2}}

\noindent \textit{Proof of Theorem 3.3.3.2}. By direct computation observe, $ (\textbf{0})  \asymp (\textbf{1}) \asymp (\textbf{2}) \asymp (\textbf{3}) \asymp (\textbf{4}) \asymp (\textbf{5}) \asymp (\textbf{6}) \asymp (\textbf{7}) \asymp (\textbf{8}) \asymp (\textbf{9}) \asymp (\textbf{10}) \asymp (\textbf{11})  \asymp (\textbf{12})  \asymp (\textbf{13})     \asymp 1$ where,

{\small

\begin{align*}
   (\textbf{0})     \equiv      \frac{\mathrm{d}}{\mathrm{d} t  }  \bigg\{   \frac{\mathrm{d}}{\mathrm{d} \rho } \bigg\{    \underset{x \in V ( \textbf{Z}^2 )}{\sum}    \bigg\{ \underset{\lambda : \text{ }  \mathrm{supp} \text{ } \lambda \in ( 0 , + \infty ) }{\bigcup}    \mathcal{I}_x  {\tiny \big(} \lambda {\tiny \big)}  \bigg\}  \bigg\} \bigg\}                          \end{align*}

\begin{align*}  \\ \overset{\big( \textbf{Theorem} \text{ } \textit{3.3.3.1}\big)}{\asymp}   \frac{\mathrm{d}}{\mathrm{d} t  }  \bigg\{   \frac{\mathrm{d}}{\mathrm{d} \rho }   
\bigg[     \underset{\mathscr{V}^{\prime}_{t_1} : \mathscr{V}^{\prime}_{t_1} \subsetneq             V ( \textbf{Z}^2 )         }{\underset{x_{t_1} \in \mathscr{V}^{\prime}_{t_1}}{\sum}}    \bigg\{   \underset{t_1}{\mathrm{sup}}          \text{ }              \mathrm{Var}_{t_1}  \big[      A      \big| \mu^{\prime}  \big]   \bigg/     \mathrm{Var}_{t_1}  \big[     \mathscr{E}_{\mathcal{I}}      \big| \mu^{\prime}  \big]                                         \bigg\}       \end{align*}

   \begin{align*} \\         +   \underset{\mathscr{V}^{\prime}_{t_2} : \mathscr{V}^{\prime}_{t_2} \subsetneq V ( \textbf{Z}^2 )  }{\underset{x_{t_2} \in \mathscr{V}^{\prime}_{t_2}}{\underset{\mathscr{V}^{\prime}_{t_1} : \mathscr{V}^{\prime}_{t_1} \subsetneq                 V ( \textbf{Z}^2 )    }{\underset{x_{t_1} \in \mathscr{V}^{\prime}_{t_1}}{\sum}}}}  \bigg\{  \underset{t_2 > t_1}{\mathrm{sup}}         \mathrm{Var}_{t_2}  \big[      A        \big| \mu^{\prime}  \big]   \bigg/     \mathrm{Var}_{t_2}  \big[       \mathscr{E}_{\mathcal{I}}      \big| \mu^{\prime} \big]    \bigg\}       + \cdots    +        \underset{\mathscr{V}^{\prime}_{t_n} : \mathscr{V}^{\prime}_{t_n} \subsetneq V ( \textbf{Z}^2 ) }{\underset{ x_{t_n} \in \mathscr{V}^{\prime}_{t_n} }{\underset{\vdots}{\underset{\mathscr{V}^{\prime}_{t_1} : \mathscr{V}^{\prime}_{t_1} \subsetneq                 V ( \textbf{Z}^2 )    }{\underset{x_{t_1} \in \mathscr{V}^{\prime}_{t_1}}{\sum}}}}}   \bigg\{                                                               \underset{t_n >  \cdots > t_1}{\mathrm{sup}}       \mathrm{Var}_{t_n}  \big[     A     \big| \mu^{\prime}  \big] \end{align*}

    \begin{align*}  \\  \bigg/    \mathrm{Var}_{t_n}  \big[   \mathscr{E}_{\mathcal{I}}        \big| \mu^{\prime}  \big]                      \bigg\}        \bigg\}^{-1}                      \bigg]              \bigg\}    \equiv (\textbf{1}) 
\end{align*}

\begin{align*}
    \\ \asymp (\textbf{2})  \equiv \frac{\mathrm{d}}{\mathrm{d} t }  \frac{\mathrm{d}}{\mathrm{d} \rho }   \text{ }    \bigg\{  \underset{\mathscr{V}^{\prime}_{t_1} : \mathscr{V}^{\prime}_{t_1} \subsetneq             V ( \textbf{Z}^2 )         }{\underset{x_{t_1} \in \mathscr{V}^{\prime}_{t_1}}{\sum}}    \bigg\{   \underset{t_1}{\mathrm{sup}}          \text{ }              \mathrm{Var}_{t_1}  \big[      A   \big| \mu^{\prime}  \big]    \bigg/     \mathrm{Var}_{t_1}  \big[     \mathscr{E}_{\mathcal{I}}      \big| \mu^{\prime}  \big]                                 \bigg\}^{-1}          \bigg\}         +    \frac{\mathrm{d}}{\mathrm{d} t }  \end{align*}

\begin{align*} \times  \frac{\mathrm{d}}{\mathrm{d} \rho }    \text{ } \bigg\{  \underset{\mathscr{V}^{\prime}_{t_2} : \mathscr{V}^{\prime}_{t_2} \subsetneq V ( \textbf{Z}^2 )  }{\underset{x_{t_2} \in \mathscr{V}^{\prime}_{t_2}}{\underset{\mathscr{V}^{\prime}_{t_1} : \mathscr{V}^{\prime}_{t_1} \subsetneq                 V ( \textbf{Z}^2 )    }{\underset{x_{t_1} \in \mathscr{V}^{\prime}_{t_1}}{\sum}}}}  \bigg\{  \underset{t_2 > t_1}{\mathrm{sup}}         \mathrm{Var}_{t_2}  \big[      A               \big| \mu^{\prime}  \big]      \bigg/     \mathrm{Var}_{t_2}  \big[       \mathscr{E}_{\mathcal{I}}      \big| \mu^{\prime} \big]    \bigg\}^{-1}   \bigg\}     + \cdots     +     \bigg\{    \frac{\mathrm{d}}{\mathrm{d} t }  \end{align*}

\begin{align*}   \times \frac{\mathrm{d}}{\mathrm{d} \rho }    \text{ } \bigg\{   \underset{\mathscr{V}^{\prime}_{t_n} : \mathscr{V}^{\prime}_{t_n} \subsetneq V ( \textbf{Z}^2 ) }{\underset{ x_{t_n} \in \mathscr{V}^{\prime}_{t_n} }{\underset{\vdots}{\underset{\mathscr{V}^{\prime}_{t_1} : \mathscr{V}^{\prime}_{t_1} \subsetneq                 V ( \textbf{Z}^2 )    }{\underset{x_{t_1} \in \mathscr{V}^{\prime}_{t_1}}{\sum}}}}}   \bigg\{                                                               \underset{t_n >  \cdots > t_1}{\mathrm{sup}}       \mathrm{Var}_{t_n}  \big[     A     \big| \mu^{\prime}  \big]    \bigg/    \mathrm{Var}_{t_n}  \big[   \mathscr{E}_{\mathcal{I}}        \big| \mu^{\prime}  \big]                      \bigg\}^{-1}         \bigg\}                  
\end{align*}

\begin{align*}
    \\ \asymp   (\textbf{3})    
  \ \equiv   \bigg[   \frac{\mathrm{d}}{\mathrm{d} t }  \frac{\mathrm{d}}{\mathrm{d} \rho }   \text{ }    \bigg\{  \underset{\mathscr{V}^{\prime}_{t_1} : \mathscr{V}^{\prime}_{t_1} \subsetneq             V ( \textbf{Z}^2 )         }{\underset{x_{t_1} \in \mathscr{V}^{\prime}_{t_1}}{\sum}}    \bigg\{   \underset{t_1}{\mathrm{sup}}          \text{ }              \mathrm{Var}_{t_1}  \big[      A   \big| \mu^{\prime}  \big]     \bigg/     \mathrm{Var}_{t_1}  \big[     \mathscr{E}_{\mathcal{I}}      \big| \mu^{\prime}  \big]                                 \bigg\}          \bigg\}             +    \frac{\mathrm{d}}{\mathrm{d} t }       \end{align*}

\begin{align*}    \times \frac{\mathrm{d}}{\mathrm{d} \rho }    \text{ } \bigg\{  \underset{\mathscr{V}^{\prime}_{t_2} : \mathscr{V}^{\prime}_{t_2} \subsetneq V ( \textbf{Z}^2 )  }{\underset{x_{t_2} \in \mathscr{V}^{\prime}_{t_2}}{\underset{\mathscr{V}^{\prime}_{t_1} : \mathscr{V}^{\prime}_{t_1} \subsetneq                 V ( \textbf{Z}^2 )    }{\underset{x_{t_1} \in \mathscr{V}^{\prime}_{t_1}}{\sum}}}}  \bigg\{  \underset{t_2 > t_1}{\mathrm{sup}}         \mathrm{Var}_{t_2}  \big[      A       \big| \mu^{\prime}  \big]     \bigg/     \mathrm{Var}_{t_2}  \big[       \mathscr{E}_{\mathcal{I}}      \big| \mu^{\prime} \big]    \bigg\}   \bigg\}     + \cdots    +     \bigg\{    \frac{\mathrm{d}}{\mathrm{d} t }  \end{align*}

\begin{align*}  \\   \times \frac{\mathrm{d}}{\mathrm{d} \rho }    \text{ } \bigg\{   \underset{\mathscr{V}^{\prime}_{t_n} : \mathscr{V}^{\prime}_{t_n} \subsetneq V ( \textbf{Z}^2 ) }{\underset{ x_{t_n} \in \mathscr{V}^{\prime}_{t_n} }{\underset{\vdots}{\underset{\mathscr{V}^{\prime}_{t_1} : \mathscr{V}^{\prime}_{t_1} \subsetneq                 V ( \textbf{Z}^2 )    }{\underset{x_{t_1} \in \mathscr{V}^{\prime}_{t_1}}{\sum}}}}}   \bigg\{                                                               \underset{t_n >  \cdots > t_1}{\mathrm{sup}}       \mathrm{Var}_{t_n}  \big[     A       \big| \mu^{\prime}  \big] \bigg/    \mathrm{Var}_{t_n}  \big[   \mathscr{E}_{\mathcal{I}}        \big| \mu^{\prime}  \big]                      \bigg\}        \bigg\}                     \bigg]^{-1}    \asymp (\textbf{4}) \end{align*}

    \begin{align*} \\ \equiv     \bigg[   \frac{\mathrm{d}}{\mathrm{d} t }  \frac{\mathrm{d}}{\mathrm{d} \rho }   \text{ }    \bigg\{  \underset{\mathscr{V}^{\prime}_{t_1} : \mathscr{V}^{\prime}_{t_1} \subsetneq             V ( \textbf{Z}^2 )         }{\underset{x_{t_1} \in \mathscr{V}^{\prime}_{t_1}}{\sum}}   \text{ }    \underset{t_1}{\mathrm{sup}}         \bigg\{                \textbf{P}_{t_1} \big[      A   \big| \mu^{\prime}  \big] \cdot \big( 1  -   \textbf{P}_{t_1} \big[      A   \big| \mu^{\prime}  \big]       \big)     \bigg/     \textbf{P}_{t_1} \big[     \mathscr{E}_{\mathcal{I}}      \big| \mu^{\prime}  \big] \cdot  \big( 1    \end{align*}

    \begin{align*}  \\   - \textbf{P}_{t_1} \big[     \mathscr{E}_{\mathcal{I}}      \big| \mu^{\prime}  \big]   \big)                                 \bigg\}          \bigg\}             +    \frac{\mathrm{d}}{\mathrm{d} t }   \frac{\mathrm{d}}{\mathrm{d} \rho }    \text{ } \bigg\{  \underset{\mathscr{V}^{\prime}_{t_2} : \mathscr{V}^{\prime}_{t_2} \subsetneq V ( \textbf{Z}^2 )  }{\underset{x_{t_2} \in \mathscr{V}^{\prime}_{t_2}}{\underset{\mathscr{V}^{\prime}_{t_1} : \mathscr{V}^{\prime}_{t_1} \subsetneq                 V ( \textbf{Z}^2 )    }{\underset{x_{t_1} \in \mathscr{V}^{\prime}_{t_1}}{\sum}}}}   \underset{t_2 > t_1}{\mathrm{sup}}      \bigg\{   \textbf{P}_{t_2}  \big[      A    \big| \mu^{\prime}  \big] \cdot \big( 1         - \textbf{P}_{t_2}  \big[      A    \big| \mu^{\prime}  \big]  \big)     \bigg/  \end{align*}

    \begin{align*}    \textbf{P}_{t_2}  \big[       \mathscr{E}_{\mathcal{I}}      \big| \mu^{\prime} \big]   \cdot \big( 1 - \textbf{P}_{t_2}  \big[       \mathscr{E}_{\mathcal{I}}      \big| \mu^{\prime} \big]   \big)   \bigg\}   \bigg\}     + \cdots     +     \bigg\{    \frac{\mathrm{d}}{\mathrm{d} t }  \frac{\mathrm{d}}{\mathrm{d} \rho }    \text{ } \bigg\{   \underset{\mathscr{V}^{\prime}_{t_n} : \mathscr{V}^{\prime}_{t_n} \subsetneq V ( \textbf{Z}^2 ) }{\underset{ x_{t_n} \in \mathscr{V}^{\prime}_{t_n} }{\underset{\vdots}{\underset{\mathscr{V}^{\prime}_{t_1} : \mathscr{V}^{\prime}_{t_1} \subsetneq                 V ( \textbf{Z}^2 )    }{\underset{x_{t_1} \in \mathscr{V}^{\prime}_{t_1}}{\sum}}}}}                                                             \underset{t_n >  \cdots > t_1}{\mathrm{sup}}   \bigg\{          \textbf{P}_{t_n}  \big[     A    \end{align*}

    \begin{align*}   \big| \mu^{\prime}  \big] \cdot \big( 1    -  \textbf{P}_{t_n}  \big[     A     \big| \mu^{\prime}  \big]     \big)  \bigg/           \textbf{P}_{t_n}  \big[   \mathscr{E}_{\mathcal{I}}        \big| \mu^{\prime}  \big]    \cdot \big( 1 - \textbf{P}_{t_n}  \big[   \mathscr{E}_{\mathcal{I}}        \big| \mu^{\prime}  \big]             \big)                   \bigg\}        \bigg\}                     \bigg]^{-1}                   \asymp   (\textbf{5}) \end{align*}

     \begin{align*} \\ \equiv  \bigg[   \frac{\mathrm{d}}{\mathrm{d} t }  \bigg[       \bigg\{  \underset{\mathscr{V}^{\prime}_{t_1} : \mathscr{V}^{\prime}_{t_1} \subsetneq             V ( \textbf{Z}^2 )         }{\underset{x_{t_1} \in \mathscr{V}^{\prime}_{t_1}}{\sum}}   \text{ }    \underset{t_1}{\mathrm{sup}}  \text{ }   \frac{\mathrm{d}}{\mathrm{d} \rho }       \bigg\{                \textbf{P}_{t_1} \big[      A   \big| \mu^{\prime}  \big] \cdot \big( 1  -   \textbf{P}_{t_1} \big[      A   \big| \mu^{\prime}  \big]       \big)     \bigg/     \textbf{P}_{t_1} \big[     \mathscr{E}_{\mathcal{I}}      \big| \mu^{\prime}  \big] \cdot  \big( 1    \end{align*}

    \begin{align*} \\    - \textbf{P}_{t_1} \big[     \mathscr{E}_{\mathcal{I}}      \big| \mu^{\prime}  \big]   \big)                                 \bigg\}          \bigg\}             +     \bigg\{  \underset{\mathscr{V}^{\prime}_{t_2} : \mathscr{V}^{\prime}_{t_2} \subsetneq V ( \textbf{Z}^2 )  }{\underset{x_{t_2} \in \mathscr{V}^{\prime}_{t_2}}{\underset{\mathscr{V}^{\prime}_{t_1} : \mathscr{V}^{\prime}_{t_1} \subsetneq                 V ( \textbf{Z}^2 )    }{\underset{x_{t_1} \in \mathscr{V}^{\prime}_{t_1}}{\sum}}}}   \underset{t_2 > t_1}{\mathrm{sup}}   \text{ } \frac{\mathrm{d}}{\mathrm{d} \rho }     \bigg\{   \textbf{P}_{t_2}  \big[      A    \big| \mu^{\prime}  \big] \cdot \big( 1         - \textbf{P}_{t_2}  \big[      A    \big| \mu^{\prime}  \big]  \big) \end{align*}

    \begin{align*}      \bigg/     \textbf{P}_{t_2}  \big[       \mathscr{E}_{\mathcal{I}}      \big| \mu^{\prime} \big]  \cdot  \big( 1 - \textbf{P}_{t_2}  \big[       \mathscr{E}_{\mathcal{I}}      \big| \mu^{\prime} \big]   \big)   \bigg\}   \bigg\}     + \cdots     +     \bigg\{   \bigg\{   \underset{\mathscr{V}^{\prime}_{t_n} : \mathscr{V}^{\prime}_{t_n} \subsetneq V ( \textbf{Z}^2 ) }{\underset{ x_{t_n} \in \mathscr{V}^{\prime}_{t_n} }{\underset{\vdots}{\underset{\mathscr{V}^{\prime}_{t_1} : \mathscr{V}^{\prime}_{t_1} \subsetneq                 V ( \textbf{Z}^2 )    }{\underset{x_{t_1} \in \mathscr{V}^{\prime}_{t_1}}{\sum}}}}}                                                             \underset{t_n >  \cdots > t_1}{\mathrm{sup}} \text{ }   \frac{\mathrm{d}}{\mathrm{d} \rho }   \bigg\{          \textbf{P}_{t_n}  \big[     A    \end{align*}

    \begin{align*}   \big| \mu^{\prime}  \big] \cdot \big( 1    -  \textbf{P}_{t_n}  \big[     A     \big| \mu^{\prime}  \big]     \big)  \bigg/           \textbf{P}_{t_n}  \big[   \mathscr{E}_{\mathcal{I}}        \big| \mu^{\prime}  \big]    \cdot \big( 1 - \textbf{P}_{t_n}  \big[   \mathscr{E}_{\mathcal{I}}        \big| \mu^{\prime}  \big]             \big)                   \bigg\}        \bigg\}         \bigg]    \bigg]^{-1}     
    \asymp (\textbf{6}) \end{align*}

     \begin{align*} \\ \equiv  \bigg[   \frac{\mathrm{d}}{\mathrm{d} t }  \bigg[      \underset{\mathscr{V}^{\prime}_{t_1} : \mathscr{V}^{\prime}_{t_1} \subsetneq             V ( \textbf{Z}^2 )         }{\underset{x_{t_1} \in \mathscr{V}^{\prime}_{t_1}}{\sum}}   \text{ }    \underset{t_1}{\mathrm{sup}}  \text{ }        \bigg\{              \frac{\mathrm{d}}{\mathrm{d} \rho }   \big\{   \textbf{P}_{t_1} \big[      A   \big| \mu^{\prime}  \big] \cdot \big( 1  -   \textbf{P}_{t_1} \big[      A   \big| \mu^{\prime}  \big]       \big)  \big\}    \bigg/   \frac{\mathrm{d}}{\mathrm{d} \rho }   \big\{   \textbf{P}_{t_1} \big[     \mathscr{E}_{\mathcal{I}}      \big| \mu^{\prime}  \big] \cdot  \big( 1    \end{align*}

    \begin{align*}   \\  - \textbf{P}_{t_1} \big[     \mathscr{E}_{\mathcal{I}}      \big| \mu^{\prime}  \big]   \big)          \big\}                        \bigg\}              +   \underset{\mathscr{V}^{\prime}_{t_2} : \mathscr{V}^{\prime}_{t_2} \subsetneq V ( \textbf{Z}^2 )  }{\underset{x_{t_2} \in \mathscr{V}^{\prime}_{t_2}}{\underset{\mathscr{V}^{\prime}_{t_1} : \mathscr{V}^{\prime}_{t_1} \subsetneq                 V ( \textbf{Z}^2 )    }{\underset{x_{t_1} \in \mathscr{V}^{\prime}_{t_1}}{\sum}}}}   \underset{t_2 > t_1}{\mathrm{sup}}   \text{ }    \bigg\{   \frac{\mathrm{d}}{\mathrm{d} \rho }   \big\{ \textbf{P}_{t_2}  \big[      A    \big| \mu^{\prime}  \big] \cdot \big( 1         - \textbf{P}_{t_2}  \big[      A    \big| \mu^{\prime}  \big]  \big)   \big\} \end{align*}

    \begin{align*}   \bigg/  \frac{\mathrm{d}}{\mathrm{d} \rho }   \big\{    \textbf{P}_{t_2}  \big[       \mathscr{E}_{\mathcal{I}}      \big| \mu^{\prime} \big]   \cdot   \big( 1 - \textbf{P}_{t_2}  \big[       \mathscr{E}_{\mathcal{I}}      \big| \mu^{\prime} \big]   \big)  \big\}  \bigg\}      + \cdots     +        \bigg\{   \underset{\mathscr{V}^{\prime}_{t_n} : \mathscr{V}^{\prime}_{t_n} \subsetneq V ( \textbf{Z}^2 ) }{\underset{ x_{t_n} \in \mathscr{V}^{\prime}_{t_n} }{\underset{\vdots}{\underset{\mathscr{V}^{\prime}_{t_1} : \mathscr{V}^{\prime}_{t_1} \subsetneq                 V ( \textbf{Z}^2 )    }{\underset{x_{t_1} \in \mathscr{V}^{\prime}_{t_1}}{\sum}}}}}                                                             \underset{t_n >  \cdots > t_1}{\mathrm{sup}} \text{ }    \bigg\{    \frac{\mathrm{d}}{\mathrm{d} \rho }   \big\{       \textbf{P}_{t_n}  \big[     A    \end{align*}

    \begin{align*}   \big| \mu^{\prime}  \big] \cdot \big( 1    -  \textbf{P}_{t_n}  \big[     A     \big| \mu^{\prime}  \big]     \big) \big\}  \bigg/       \frac{\mathrm{d}}{\mathrm{d} \rho }   \big\{     \textbf{P}_{t_n}  \big[   \mathscr{E}_{\mathcal{I}}        \big| \mu^{\prime}  \big]    \cdot \big( 1 - \textbf{P}_{t_n}  \big[   \mathscr{E}_{\mathcal{I}}        \big| \mu^{\prime}  \big]             \big)              \big\}      \bigg\}           \bigg]    \bigg]^{-1}    \asymp (\textbf{7})
    \end{align*}

     \begin{align*} \\ \equiv  \bigg[   \frac{\mathrm{d}}{\mathrm{d} t }  \bigg[      \underset{\mathscr{V}^{\prime}_{t_1} : \mathscr{V}^{\prime}_{t_1} \subsetneq             V ( \textbf{Z}^2 )         }{\underset{x_{t_1} \in \mathscr{V}^{\prime}_{t_1}}{\sum}}   \text{ }    \underset{t_1}{\mathrm{sup}}  \text{ }        \bigg\{              \frac{\mathrm{d}}{\mathrm{d} \rho }   \big\{     \mathrm{Cov}_{t_1} \big[ A , \mu^{\prime} \big]   \big\}    \bigg/   \frac{\mathrm{d}}{\mathrm{d} \rho }   \big\{    \mathrm{Cov}_{t_1} \big[ \mathscr{E}_{\mathcal{I}}  , \mu^{\prime} \big]   \big\}                        \bigg\}          \end{align*}

    \begin{align*}         +   \underset{\mathscr{V}^{\prime}_{t_2} : \mathscr{V}^{\prime}_{t_2} \subsetneq V ( \textbf{Z}^2 )  }{\underset{x_{t_2} \in \mathscr{V}^{\prime}_{t_2}}{\underset{\mathscr{V}^{\prime}_{t_1} : \mathscr{V}^{\prime}_{t_1} \subsetneq                 V ( \textbf{Z}^2 )    }{\underset{x_{t_1} \in \mathscr{V}^{\prime}_{t_1}}{\sum}}}}   \underset{t_2 > t_1}{\mathrm{sup}}   \text{ }    \bigg\{   \frac{\mathrm{d}}{\mathrm{d} \rho }   \big\{                  \mathrm{Cov}_{t_2} \big[ A  , \mu^{\prime} \big]      \big\}   \bigg/  \frac{\mathrm{d}}{\mathrm{d} \rho }   \big\{    \mathrm{Cov}_{t_2} \big[ \mathscr{E}_{\mathcal{I}}  , \mu^{\prime} \big]      \big\}  \bigg\}      + \cdots    \end{align*}

    \begin{align*}    +         \underset{\mathscr{V}^{\prime}_{t_n} : \mathscr{V}^{\prime}_{t_n} \subsetneq V ( \textbf{Z}^2 ) }{\underset{ x_{t_n} \in \mathscr{V}^{\prime}_{t_n} }{\underset{\vdots}{\underset{\mathscr{V}^{\prime}_{t_1} : \mathscr{V}^{\prime}_{t_1} \subsetneq                 V ( \textbf{Z}^2 )    }{\underset{x_{t_1} \in \mathscr{V}^{\prime}_{t_1}}{\sum}}}}}                                                             \underset{t_n >  \cdots > t_1}{\mathrm{sup}} \text{ }    \bigg\{    \frac{\mathrm{d}}{\mathrm{d} \rho }   \big\{    \mathrm{Cov}_{t_n} \big[ A, \mu^{\prime} \big]           \big\} \bigg/       \frac{\mathrm{d}}{\mathrm{d} \rho }   \big\{    \mathrm{Cov}_{t_n} \big[ \mathscr{E}_{\mathcal{I}} , \mu^{\prime} \big]           \big\}               \bigg]    \bigg]^{-1}  \end{align*}

    \begin{align*}
     \\    \asymp (\textbf{8})  \equiv  \frac{\mathrm{d}}{\mathrm{d} t }  \bigg[        \underset{\mathscr{V}^{\prime}_{t_n} : \mathscr{V}^{\prime}_{t_n} \subsetneq V ( \textbf{Z}^2 ) }{\underset{ x_{t_n} \in \mathscr{V}^{\prime}_{t_n} }{\underset{\vdots}{\underset{\mathscr{V}^{\prime}_{t_1} : \mathscr{V}^{\prime}_{t_1} \subsetneq                 V ( \textbf{Z}^2 )    }{\underset{x_{t_1} \in \mathscr{V}^{\prime}_{t_1}}{\sum}}}}}                             \bigg\{     \underset{1 \leq i \leq n}{\prod}     \binom{\big| \mathscr{V}_i \big|}{ \big| x_{t_i} \big| }               \bigg\}             \cdot                            \underset{t_n >  \cdots > t_1}{\mathrm{sup}} \text{ }    \bigg\{       \frac{\mathrm{d}}{\mathrm{d} \rho} \text{ } \big\{        \mathrm{Cov}_{t_1} \big[            A , \mu^{\prime}        \big]                  \big\}  \times \cdots \end{align*}

     \begin{align*}   \\  \times     \frac{\mathrm{d}}{\mathrm{d} \rho} \text{ } \big\{                 \mathrm{Cov}_{t_n} \big[              A   , \mu^{\prime}   \big]                   \big\}  \bigg/       \frac{\mathrm{d}}{\mathrm{d} \rho} \text{ } \big\{                    \mathrm{Cov}_{t_1} \big[         \mathscr{E}_{\mathcal{I}} , \mu^{\prime}          \big]    \big\}   \times \cdots \times    \frac{\mathrm{d}}{\mathrm{d} \rho} \text{ } \big\{                    \mathrm{Cov}_{t_n} \big[        \mathscr{E}_{\mathcal{I}} , \mu^{\prime}            \big]         \big\}                                   \bigg\}       \bigg]^{-1}                  \end{align*}

     \begin{align*}    \\    \asymp     \frac{\mathrm{d}}{\mathrm{d} t }   \bigg[        \underset{\mathscr{V}^{\prime}_{t_n} : \mathscr{V}^{\prime}_{t_n} \subsetneq V ( \textbf{Z}^2 ) }{\underset{ x_{t_n} \in \mathscr{V}^{\prime}_{t_n} }{\underset{\vdots}{\underset{\mathscr{V}^{\prime}_{t_1} : \mathscr{V}^{\prime}_{t_1} \subsetneq                 V ( \textbf{Z}^2 )    }{\underset{x_{t_1} \in \mathscr{V}^{\prime}_{t_1}}{\sum}}}}}                     \bigg\{     \underset{1 \leq i \leq n}{\prod}   \frac{\big| \mathscr{V}_i \big| !}{\big( \big|  x_{t_i} \big| \big)! \big( \big| \mathscr{V}_i \big|  - \big|  x_{t_i} \big| \big) ! }    \bigg\}              \cdot                            \underset{t_n >  \cdots > t_1}{\mathrm{sup}} \text{ }    \bigg\{       \frac{\mathrm{d}}{\mathrm{d} \rho} \text{ } \big\{        \mathrm{Cov}_{t_1} \big[            A , \mu^{\prime}        \big]                  \big\}  \times \cdots \end{align*}

     \begin{align*}   \times     \frac{\mathrm{d}}{\mathrm{d} \rho} \text{ } \big\{                 \mathrm{Cov}_{t_n} \big[              A    , \mu^{\prime}   \big]                   \big\}  \bigg/       \frac{\mathrm{d}}{\mathrm{d} \rho} \text{ } \big\{                    \mathrm{Cov}_{t_1} \big[         \mathscr{E}_{\mathcal{I}} , \mu^{\prime}          \big]    \big\}   \times \cdots \times    \frac{\mathrm{d}}{\mathrm{d} \rho} \text{ } \big\{                    \mathrm{Cov}_{t_n} \big[        \mathscr{E}_{\mathcal{I}} , \mu^{\prime}            \big]         \big\}                                   \bigg\}       \bigg]^{-1}    \equiv  (\textbf{9})
    \end{align*}

    \begin{align*}
     \\    \asymp     \frac{\mathrm{d}}{\mathrm{d} t }    \bigg[        \underset{\mathscr{V}^{\prime}_{t_n} : \mathscr{V}^{\prime}_{t_n} \subsetneq V ( \textbf{Z}^2 ) }{\underset{ x_{t_n} \in \mathscr{V}^{\prime}_{t_n} }{\underset{\vdots}{\underset{\mathscr{V}^{\prime}_{t_1} : \mathscr{V}^{\prime}_{t_1} \subsetneq                 V ( \textbf{Z}^2 )    }{\underset{x_{t_1} \in \mathscr{V}^{\prime}_{t_1}}{\sum}}}}}                    \bigg\{     \underset{1 \leq i \leq n}{\prod}   \big| \mathscr{V}_i \big| ! \cdot {\big( \big|  x_{t_i} \big| \big)! \cdot \big( \big| \mathscr{V}_i \big|  - \big|  x_{t_i} \big| \big) ! }    \bigg\}              \cdot                            \underset{t_n >  \cdots > t_1}{\mathrm{sup}} \text{ }    \bigg\{       \frac{\mathrm{d}}{\mathrm{d} \rho} \text{ } \big\{        \mathrm{Cov}_{t_1} \big[            A , \mu^{\prime}        \big]                  \big\}  \times \cdots \end{align*}

     \begin{align*}   \times     \frac{\mathrm{d}}{\mathrm{d} \rho} \text{ } \big\{                 \mathrm{Cov}_{t_n} \big[              A    , \mu^{\prime}   \big]                   \big\}  \bigg/       \frac{\mathrm{d}}{\mathrm{d} \rho} \text{ } \big\{                    \mathrm{Cov}_{t_1} \big[         \mathscr{E}_{\mathcal{I}} , \mu^{\prime}          \big]    \big\}   \times \cdots \times    \frac{\mathrm{d}}{\mathrm{d} \rho} \text{ } \big\{                    \mathrm{Cov}_{t_n} \big[        \mathscr{E}_{\mathcal{I}} , \mu^{\prime}            \big]         \big\}                                   \bigg\}       \bigg]^{-1}        \equiv  (\textbf{10})
    \end{align*}

    \begin{align*}
     \\    \asymp     \bigg[        \underset{\mathscr{V}^{\prime}_{t_n} : \mathscr{V}^{\prime}_{t_n} \subsetneq V ( \textbf{Z}^2 ) }{\underset{ x_{t_n} \in \mathscr{V}^{\prime}_{t_n} }{\underset{\vdots}{\underset{\mathscr{V}^{\prime}_{t_1} : \mathscr{V}^{\prime}_{t_1} \subsetneq                 V ( \textbf{Z}^2 )    }{\underset{x_{t_1} \in \mathscr{V}^{\prime}_{t_1}}{\sum}}}}}                    \bigg\{     \underset{1 \leq i \leq n}{\prod}   \big| \mathscr{V}_i \big| ! \cdot {\big( \big|  x_{t_i} \big| \big)! \cdot \big( \big| \mathscr{V}_i \big|  - \big|  x_{t_i} \big| \big) ! }    \bigg\}              \cdot                            \underset{t_n >  \cdots > t_1}{\mathrm{sup}} \text{ }  \frac{\mathrm{d}}{\mathrm{d} t }        \bigg\{       \frac{\mathrm{d}}{\mathrm{d} \rho} \text{ } \big\{        \mathrm{Cov}_{t_1} \big[            A , \mu^{\prime}        \big]                  \big\}  \times \cdots \end{align*}

     \begin{align*}   \times     \frac{\mathrm{d}}{\mathrm{d} \rho} \text{ } \big\{                 \mathrm{Cov}_{t_n} \big[              A    , \mu^{\prime}   \big]                   \big\}  \bigg/       \frac{\mathrm{d}}{\mathrm{d} \rho} \text{ } \big\{                    \mathrm{Cov}_{t_1} \big[         \mathscr{E}_{\mathcal{I}} , \mu^{\prime}          \big]    \big\}   \times \cdots \times    \frac{\mathrm{d}}{\mathrm{d} \rho} \text{ } \big\{                    \mathrm{Cov}_{t_n} \big[        \mathscr{E}_{\mathcal{I}} , \mu^{\prime}            \big]         \big\}                                   \bigg\}       \bigg]^{-1}      \equiv  (\textbf{11})
    \end{align*}

    \begin{align*}
     \\    \asymp     \bigg[        \underset{\mathscr{V}^{\prime}_{t_n} : \mathscr{V}^{\prime}_{t_n} \subsetneq V ( \textbf{Z}^2 ) }{\underset{ x_{t_n} \in \mathscr{V}^{\prime}_{t_n} }{\underset{\vdots}{\underset{\mathscr{V}^{\prime}_{t_1} : \mathscr{V}^{\prime}_{t_1} \subsetneq                 V ( \textbf{Z}^2 )    }{\underset{x_{t_1} \in \mathscr{V}^{\prime}_{t_1}}{\sum}}}}}                    \bigg\{     \underset{1 \leq i \leq n}{\prod}   \big| \mathscr{V}_i \big| ! \cdot {\big( \big|  x_{t_i} \big| \big)! \cdot \big( \big| \mathscr{V}_i \big|  - \big|  x_{t_i} \big| \big) ! }    \bigg\}              \cdot                            \underset{t_n >  \cdots > t_1}{\mathrm{sup}} \text{ }  \frac{\mathrm{d}}{\mathrm{d} t }        \bigg\{       \frac{\mathrm{d}}{\mathrm{d} \rho} \text{ } \big\{        \mathrm{Cov}_{t_1} \big[            A , \mu^{\prime}        \big]                  \big\}  \times \cdots \end{align*}

     \begin{align*}   \times     \frac{\mathrm{d}}{\mathrm{d} \rho} \text{ } \big\{                 \mathrm{Cov}_{t_n} \big[              A    , \mu^{\prime}   \big]                   \big\}  \bigg/       \frac{\mathrm{d}}{\mathrm{d} \rho} \text{ } \big\{                    \mathrm{Cov}_{t_1} \big[         \mathscr{E}_{\mathcal{I}} , \mu^{\prime}          \big]    \big\}   \times \cdots \times    \frac{\mathrm{d}}{\mathrm{d} \rho} \text{ } \big\{                    \mathrm{Cov}_{t_n} \big[        \mathscr{E}_{\mathcal{I}} , \mu^{\prime}            \big]         \big\}                                   \bigg\}       \bigg]^{-1}   \equiv  (\textbf{12})                              \end{align*}

\begin{align*}
    \\ \asymp          \underset{\mathscr{V}^{\prime}_{t_n} : \mathscr{V}^{\prime}_{t_n} \subsetneq V ( \textbf{Z}^2 ) }{\underset{ x_{t_n} \in \mathscr{V}^{\prime}_{t_n} }{\underset{\vdots}{\underset{\mathscr{V}^{\prime}_{t_1} : \mathscr{V}^{\prime}_{t_1} \subsetneq                 V ( \textbf{Z}^2 )    }{\underset{x_{t_1} \in \mathscr{V}^{\prime}_{t_1}}{\sum}}}}}   \bigg[                  \bigg\{     \underset{1 \leq i \leq n}{\prod}   \big| \mathscr{V}_i \big| ! \cdot {\big( \big|  x_{t_i} \big| \big)! \cdot \big( \big| \mathscr{V}_i \big|  - \big|  x_{t_i} \big| \big) ! }    \bigg\}^{-1}              \cdot                            \underset{t_n >  \cdots > t_1}{\mathrm{sup}} \text{ } \bigg(  \frac{\mathrm{d}}{\mathrm{d} t }        \bigg\{   \bigg\{     \frac{\mathrm{d}}{\mathrm{d} \rho} \text{ } \big\{        \mathrm{Cov}_{t_1} \big[            A  \end{align*}

     \begin{align*}   , \mu^{\prime}        \big]                  \big\} \bigg\}^{-1}   \times \cdots  \times  \bigg\{    \frac{\mathrm{d}}{\mathrm{d} \rho} \text{ } \big\{                 \mathrm{Cov}_{t_n} \big[              A    , \mu^{\prime}   \big]                   \big\} \bigg\}^{-1} \bigg/   \bigg\{     \frac{\mathrm{d}}{\mathrm{d} \rho} \text{ } \big\{                    \mathrm{Cov}_{t_1} \big[         \mathscr{E}_{\mathcal{I}} , \mu^{\prime}          \big]    \big\}  \bigg\}^{-1} \times \cdots \end{align*}

     \begin{align*}  \\  \times   \bigg\{  \frac{\mathrm{d}}{\mathrm{d} \rho} \text{ } \big\{                    \mathrm{Cov}_{t_n} \big[        \mathscr{E}_{\mathcal{I}}    , \mu^{\prime}            \big]   \big\}  \bigg\}^{-1}                                     \bigg\}  \bigg)   \bigg]                      
\end{align*}

    \begin{align*}
       \\  \asymp          \underset{\mathscr{V}^{\prime}_{t_n} : \mathscr{V}^{\prime}_{t_n} \subsetneq V ( \textbf{Z}^2 ) }{\underset{ x_{t_n} \in \mathscr{V}^{\prime}_{t_n} }{\underset{\vdots}{\underset{\mathscr{V}^{\prime}_{t_1} : \mathscr{V}^{\prime}_{t_1} \subsetneq                 V ( \textbf{Z}^2 )    }{\underset{x_{t_1} \in \mathscr{V}^{\prime}_{t_1}}{\sum}}}}}                                         \underset{t_n >  \cdots > t_1}{\mathrm{sup}} \text{ }  \frac{\mathrm{d}}{\mathrm{d} t }    \bigg(     \bigg\{   \bigg\{     \frac{\mathrm{d}}{\mathrm{d} \rho} \text{ } \big\{        \mathrm{Cov}_{t_1} \big[            A    , \mu^{\prime}        \big]                  \big\} \bigg\}^{-1}   \times \cdots  \times  \bigg\{    \frac{\mathrm{d}}{\mathrm{d} \rho} \text{ } \big\{                 \mathrm{Cov}_{t_n} \big[              A    , \mu^{\prime}   \big]                   \big\} \bigg\}^{-1} \end{align*}

     \begin{align*}  \\  \bigg/   \bigg\{     \frac{\mathrm{d}}{\mathrm{d} \rho} \text{ } \big\{                    \mathrm{Cov}_{t_1} \big[         \mathscr{E}_{\mathcal{I}} , \mu^{\prime}          \big]    \big\}  \bigg\}^{-1} \times \cdots  \times   \bigg\{  \frac{\mathrm{d}}{\mathrm{d} \rho} \text{ } \big\{                    \mathrm{Cov}_{t_n} \big[        \mathscr{E}_{\mathcal{I}}    , \mu^{\prime}            \big]   \big\}  \bigg\}^{-1}                                     \bigg\}  \bigg)                                          \end{align*}

\begin{align*}
    \\ \asymp  (\textbf{13}) \equiv                         \underset{\mathscr{V}^{\prime}_{t_n} : \mathscr{V}^{\prime}_{t_n} \subsetneq V ( \textbf{Z}^2 ) }{\underset{ x_{t_n} \in \mathscr{V}^{\prime}_{t_n} }{\underset{\vdots}{\underset{\mathscr{V}^{\prime}_{t_1} : \mathscr{V}^{\prime}_{t_1} \subsetneq                 V ( \textbf{Z}^2 )    }{\underset{x_{t_1} \in \mathscr{V}^{\prime}_{t_1}}{\sum}}}}}                                      \underset{t_1}{\mathrm{sup}} \text{ }  \frac{\mathrm{d}}{\mathrm{d} t }       \bigg\{     \frac{\mathrm{d}}{\mathrm{d} \rho} \text{ } \big\{        \mathrm{Cov}_{t_1} \big[            A    , \mu^{\prime}        \big]                  \big\} \bigg\}^{-1}   \times \cdots  \times    \underset{t_n >  \cdots > t_1}{\mathrm{sup}} \text{ }   \frac{\mathrm{d}}{\mathrm{d} t }     \bigg\{    \frac{\mathrm{d}}{\mathrm{d} \rho} \text{ } \big\{                 \mathrm{Cov}_{t_n} \big[              A    , \end{align*}

 \begin{align*} \\ \mu^{\prime}   \big]                   \big\} \bigg\}^{-1}   \bigg/       \underset{t_1}{\mathrm{sup}} \text{ }  \frac{\mathrm{d}}{\mathrm{d} t }      \bigg\{     \frac{\mathrm{d}}{\mathrm{d} \rho} \text{ } \big\{                    \mathrm{Cov}_{t_1} \big[         \mathscr{E}_{\mathcal{I}} , \mu^{\prime}          \big]    \big\}  \bigg\}^{-1} \times \cdots  \times     \underset{t_n >  \cdots > t_1}{\mathrm{sup}} \text{ }   \frac{\mathrm{d}}{\mathrm{d} t }   \bigg\{  \frac{\mathrm{d}}{\mathrm{d} \rho} \text{ } \big\{                    \mathrm{Cov}_{t_n} \big[        \mathscr{E}_{\mathcal{I}}   \end{align*}

 \begin{align*} \\ , \mu^{\prime}            \big]   \big\}  \bigg\}^{-1}                                     \bigg\}  \bigg)    \asymp  \underset{\mathscr{V}^{\prime}_{t_n} : \mathscr{V}^{\prime}_{t_n} \subsetneq V ( \textbf{Z}^2 ) }{\underset{ x_{t_n} \in \mathscr{V}^{\prime}_{t_n} }{\underset{\vdots}{\underset{\mathscr{V}^{\prime}_{t_1} : \mathscr{V}^{\prime}_{t_1} \subsetneq                 V ( \textbf{Z}^2 )    }{\underset{x_{t_1} \in \mathscr{V}^{\prime}_{t_1}}{\sum}}}}}         \bigg\{   \frac{ C {\tiny \big( t_1 , A \big)} \times \cdots \times C   {\tiny \big( t_1 , \cdots , t_n , A \big)}  }{ C^{\prime} {\tiny \big( t_1 , \mathscr{E} \big)} \times \cdots \times C^{\prime}   {\tiny \big( t_1 , \cdots , t_n , \mathscr{E} \big)}  }                                    \bigg\}  , 
\end{align*}

}
 
\noindent for the constants $C,C^{\prime}$ above, each of which can taken to be strictly positive, from which we conclude the argument. \boxed{}

\subsection{\textbf{Corollary} \textit{3.3.3.1}}

\noindent \textit{Proof of Corollary 3.3.3.1}. By direct computation observe $(\textbf{1}) \asymp (\textbf{2}) \asymp (\textbf{3}) \asymp (\textbf{4}) \asymp (\textbf{5})  \asymp 1$, where,

{\small \begin{align*}
   (\textbf{1}) \equiv  \mathscr{C} \bigg/  \bigg\{     \underset{v \neq f  \in V ( \textbf{Z}^2)}{\bigcup }       \# \big\{ \textbf{P} : {\tiny \big\{   } \textbf{P}  \text{ } \textit{has support over finite volumes of $\textbf{Z}^2$} {\tiny \big\} }  ,    {\tiny \big\{ }   \textbf{P} {\tiny \big(} v {\tiny \big)} = \textbf{P}    {\tiny \big(} f {\tiny \big)}                    {\tiny   \big\}   }                               \big\}  \bigg\} ^{-1}    
\end{align*}

\begin{align*}
\\ \overset{\big( \textbf{Definition} \text{ } \textit{32}\big)}{\asymp}                              \textbf{P}_t \bigg[  \bigg|  \big| \mathscr{V} \big| \cdot \textbf{1} \big\{   \mathscr{V} \text{ } \textit{has support up to $t^{\prime} > t$}   \big\} -  \big|  \mathscr{V}^{\prime} \big| \cdot \textbf{1} \big\{  \mathscr{V}^{\prime} \text{ } \textit{has support up to $t>0$}    \big\}  \\   \bigg|   \big|  \big\{ \mu^{\prime} \big/ \mu  \big\}   \bigg]  \bigg/  \bigg\{     \underset{v \neq f  \in V ( \textbf{Z}^2)}{\bigcup }       \# \big\{ \textbf{P} : {\tiny \big\{   } \textbf{P}  \text{ } \textit{has support over finite volumes of $\textbf{Z}^2$} {\tiny \big\} }  ,  \\    {\tiny \big\{ }   \textbf{P} {\tiny \big(} v {\tiny \big)} = \textbf{P}    {\tiny \big(} f {\tiny \big)}                    {\tiny   \big\}   }                               \big\}  \bigg\} ^{-1}   \equiv (\textbf{2})
\end{align*}

\begin{align*}
\\ \asymp  (\textbf{3}) \equiv       \textbf{P}_t \bigg[  \bigg|  \big| \mathscr{V} \big| \cdot \textbf{1} \big\{   \mathscr{V} \text{ } \textit{has support up to $t^{\prime} > t$}   \big\} -  \big|  \mathscr{V}^{\prime} \big| \cdot \textbf{1} \big\{  \mathscr{V}^{\prime} \text{ } \textit{has support up}    \big\}  \end{align*}

  \begin{align*}  \textit{to $t>0$}  \bigg|   \big|  \big\{ \mu^{\prime} \big/ \mu  \big\} ,  {\tiny \big\{   } \textbf{P}  \text{ } \textit{has support over finite volumes of $\textbf{Z}^2$} {\tiny \big\} }  ,    {\tiny \big\{ }   \textbf{P} {\tiny \big(} v {\tiny \big)} = \textbf{P}    {\tiny \big(} f {\tiny \big)}                    {\tiny   \big\}   }    \bigg]       
\end{align*} 

\begin{align*}
\\ \asymp (\textbf{4}) \equiv    \underset{1 \leq t^{\prime} \leq T}{\sum}    \textbf{P}_{t^{\prime}} \bigg[  \bigg|  \big| \mathscr{V} \big| \cdot \textbf{1} \big\{   \mathscr{V} \text{ } \textit{has support up to $t^{\prime\prime} > t^{\prime}$}   \big\} -  \big|  \mathscr{V}^{\prime} \big| \cdot \textbf{1} \big\{  \mathscr{V}^{\prime} \text{ } \textit{has support up to} \end{align*}

  \begin{align*}   \textit{$t^{\prime}>0$}    \big\}  \bigg|   \big|  \big\{ \mu^{\prime} \big/ \mu  \big\} ,  {\tiny \big\{   } \textbf{P}  \text{ } \textit{has support over finite volumes of $\textbf{Z}^2$} {\tiny \big\} }  ,    {\tiny \big\{ }   \textbf{P} {\tiny \big(} v {\tiny \big)} = \textbf{P}    {\tiny \big(} f {\tiny \big)}                    {\tiny   \big\}   }    \bigg]               
\end{align*}

\begin{align*}
\\ \asymp     (\textbf{5}) \equiv    1 ,         
\end{align*}

}

\noindent from which we conclude the argument. \boxed{}

\subsection{\textbf{Corollary} \textit{3.3.3.2}}

\noindent \textit{Proof of Corollary 3.3.3.2}. By direct computation observe $(\textbf{1}) \asymp (\textbf{2}) \asymp (\textbf{3}) \asymp (\textbf{4}) \asymp 1$, where,

{\small \begin{align*}
 (\textbf{1}) \equiv     \bigg\{   \bigg|  \frac{\omega_{t+1}}{\omega_t}   \bigg|   \bigg\}_{1 \leq t < t+1 \leq \# \{ t : t \in \mathrm{supp} \text{ } \lambda \}} \bigg/                       \frac{\mathrm{d}}{\mathrm{d} t  }  \bigg\{   \frac{\mathrm{d}}{\mathrm{d} \rho } \bigg\{    \underset{x \in V ( \textbf{Z}^2 )}{\sum}    \bigg\{ \underset{\lambda : \text{ }  \mathrm{supp} \text{ } \lambda \in ( 0 , + \infty ) }{\bigcup}    \mathcal{I}_x  {\tiny \big(} \lambda {\tiny \big)}  \bigg\}  \bigg\} \bigg\}    
\end{align*}

\begin{align*}
\\      \overset{\big( \textbf{Theorem} \text{ } \textit{3.3.3.2}\big)}{\asymp}   (\textbf{2})  \end{align*}
      
 \begin{align*} \\    \equiv      \bigg\{   \bigg|  \frac{\omega_{t+1}}{\omega_t}   \bigg|   \bigg\}_{1 \leq t < t+1 \leq \# \{ t : t \in \mathrm{supp} \text{ } \lambda \}} \bigg/  \underset{\mathscr{V}^{\prime}_{t_n} : \mathscr{V}^{\prime}_{t_n} \subsetneq V ( \textbf{Z}^2 ) }{\underset{ x_{t_n} \in \mathscr{V}^{\prime}_{t_n} }{\underset{\vdots}{\underset{\mathscr{V}^{\prime}_{t_1} : \mathscr{V}^{\prime}_{t_1} \subsetneq                 V ( \textbf{Z}^2 )    }{\underset{x_{t_1} \in \mathscr{V}^{\prime}_{t_1}}{\sum}}}}}         \bigg\{   \frac{ C {\tiny \big( t_1 , A \big)} \times \cdots \times C   {\tiny \big( t_1 , \cdots , t_n , A \big)}  }{ C^{\prime} {\tiny \big( t_1 , \mathscr{E} \big)} \times \cdots \times C^{\prime}   {\tiny \big( t_1 , \cdots , t_n , \mathscr{E} \big)}  }                                    \bigg\}     
\end{align*}

\begin{align*}
\\    \asymp (\textbf{3}) \equiv                            \underset{\mathscr{V}^{\prime}_{t_n} : \mathscr{V}^{\prime}_{t_n} \subsetneq V ( \textbf{Z}^2 ) }{\underset{ x_{t_n} \in \mathscr{V}^{\prime}_{t_n} }{\underset{\vdots}{\underset{\mathscr{V}^{\prime}_{t_1} : \mathscr{V}^{\prime}_{t_1} \subsetneq                 V ( \textbf{Z}^2 )    }{\underset{x_{t_1} \in \mathscr{V}^{\prime}_{t_1}}{\sum}}}}}   \bigg\{   \frac{C^{\prime} {\tiny \big( t_1 , \mathscr{E} \big)} \times \cdots \times C^{\prime}   {\tiny \big( t_1 , \cdots , t_n , \mathscr{E} \big)} }{C {\tiny \big( t_1 , A \big)} \times \cdots \times C   {\tiny \big( t_1 , \cdots , t_n , A \big)} }  \bigg\}  \cdot     \bigg\{   \bigg|  \frac{\omega_{t+1}}{\omega_t}   \bigg|   \bigg\}_{1 \leq t < t+1 \leq \# \{ t : t \in \mathrm{supp} \text{ } \lambda \}}                                               
\end{align*}

\begin{align*}
\\ \asymp (\textbf{4}) \equiv  \underset{\mathscr{V}^{\prime}_{t_n} : \mathscr{V}^{\prime}_{t_n} \subsetneq V ( \textbf{Z}^2 ) }{\underset{ x_{t_n} \in \mathscr{V}^{\prime}_{t_n} }{\underset{\vdots}{\underset{\mathscr{V}^{\prime}_{t_1} : \mathscr{V}^{\prime}_{t_1} \subsetneq                 V ( \textbf{Z}^2 )    }{\underset{x_{t_1} \in \mathscr{V}^{\prime}_{t_1}}{\sum}}}}}   \bigg\{   \frac{\mathrm{sup} \big\{ C^{\prime} {\tiny \big( t_1 , \mathscr{E} \big)} \times \cdots \times C^{\prime}   {\tiny \big( t_1 , \cdots , t_n , \mathscr{E} \big)} \big\}^n }{ \mathrm{inf} \big\{ C {\tiny \big( t_1 , A \big)} \times \cdots \times C   {\tiny \big( t_1 , \cdots , t_n , A \big)} \big\}^n }  \bigg\}  \cdot     \bigg\{   \bigg|  \frac{\omega_{t+1}}{\omega_t}   \bigg|   \bigg\}_{1 \leq t < t+1 \leq \# \{ t : t \in \mathrm{supp} \text{ } \lambda \}}  
 \end{align*} 

\begin{align*}
\\ \asymp 1 ,
\end{align*} 

}

\noindent from which we conclude the argument. \boxed{}

\section{Conclusion}

In this paper we demonstrated how analogous objects to the near-critical FK-Ising model discussed in [10] by Duminil-Copin, Garban and Pete can be leveraged for analyzing near-critical behaviors of the dynamical elliptic percolation model under the bootstrap. While previous work recently due to the author, [35], obtained scaling relations for both the bootstrap percolation model considered in this work and also for Glauber dynamics of the Ising model, analyzing self-organization mechanisms when approaching the time-dependent critical threshold was not considered. To further analyze how the distance to the critical threshold within the Alves, Amir, Baldasso and Teixeira critical window is related to the notion of time ($t$) pivotality, in addition to the derivative of nondecreasing events conditioned upon $\mu^{\prime}$, we demonstrated how one can argue that the four desired up to constants estimates provided in the statement of the Main Results hold through a variety of manipulations (ranging from using the modified OSSS inequality, as well as various ratios of influence and variance terms). Altogether the arguments provided in this work demonstrate how it is possible to obtain additional relations which determine how defects can impact connectivity events that one can formulate in the bootstrap percolation setting.

\section{Acknowledgments}

The author began reading the Alves, Amir, Baldasso and Teixeira reference, [1], earlier this year. After spending considerable time to further understand how scaling relations are formulated for the planar Random-Cluster model obtained by Duminil-Copin and Manolescu in [13], the author revisited the notion of clouds and self-organization mechanisms described by Duminil-Copin, Garban and Pete in [10]. Initially, while the author did not completely understand how groups of edges in percolation configurations can simultaneously appear for the FK-Ising model near criticality, he looked towards the time-dependent dynamics of the bootstrap percolation model described by Alves, Amir, Baldasso and Teixeira for further clarification on how Statistical Physics models dependent upon update rules could be used to characterize macroscopic clouds of vertices from the notion of thinned influence terms and $t$-pivotality. Having the notion of up to constants estimates for nondecreasing events in the bootstrap percolation setting, which was previously leveraged by the author to obtain several up to constants statements for scaling relations, [35], was useful to have in mind.

\section{References}

\noindent [1] Alves, A., Amir, G., Baldasso, R., Teixeira, A. Percolation phase transition on planar spin systems. Ann. Inst. H. Poincare Probab. Statist. \textbf{60}(4): 2549-2580 (2024). DOI: 10.1214/23-AIHP1410.

\bigskip

\noindent [2] Aoun, Y., Dober, M., Glazman, A. Phase Diagram of the Ashkin–Teller Model. Commun. Math. Phys. 405, 37 (2024). https://doi.org/10.1007/s00220-023-04925-0. 

\bigskip

\noindent [3] Beffara, V., Duminil-Copin, H. Smirnov's Fermionic Observable Away from Criticality. \textit{Annals of Probability} \textbf{40}:6, 2667-2689 (2012). \textit{doi}: 10.1214/11-A0P689

\bigskip

\noindent [4] Belov, P.A. The limit shape of the height function in the six-vertex model with
domain-wall boundary conditions. IOP Publishing Ltd, Journal of Physics 1697,
012086 (2020) https://doi.org/10.1088/1742-6596/1697/1/012086.

\bigskip

\noindent [5] Bogoliubov, N., Malyshev, C. The partition function of the four-vertex model in
inhomogeneous external field and trace statistics. J. Phys. A: Math. Theor. \textbf{52},
495002 (2020) https://doi.org/10.1088/1751-8121/ab526e.

\bigskip

\noindent [6] Di Francesco, P. Twenty vertex model and domino tilings of the aztec triangle.
The Electronic Journal of Combinatorics \textbf{28}, 4 (2021) https://doi.org/10.37236/
10227.

\bigskip

\noindent [7] Duminil-Copin, H. Parafermionic observables and their applications to planar statistical physics models. \textit{Ensaois Matematicos} \textbf{25}: 1-371 (2013). https://www.unige.ch/~duminil/publi/parafermion.pdf. 

\bigskip

\noindent [8] Duminil-Copin, H. Parafermionic observables and their applications. \textit{AMP Bulletin} (2015). https://www.unige.ch/~duminil/publi/2015IAMPbulletin.pdf.

\bigskip

\noindent [9] Duminil-Copin, H. Sharp threshold phenomena in statistical physics. \textit{Japanese Journal of Mathematics} \textbf{14}: 1-25 (2019). https://www.unige.ch/~duminil/publi/2018Takagi.pdf.

\bigskip

\noindent [10] Duminil-Copin, H., Garban, C., Pete, G. The Near-Critical Planar FK-Ising Model. Commun. Math. Phys. 326, 1–35 (2014). https://doi.org/10.1007/s00220-013-1857-0

\bigskip

\noindent [11] Duminil-Copin, H., Hongler, C. \& Nolin, P. Connection probabilities and RSW-type bounds for the FK Ising Model. \textit{Communications on Pure and Applied Mathematics} \textbf{64}(9): 1165-1198 (2011). https://www.unige.ch/~duminil/publi/RussoSeymourWelsh.pdf.

\bigskip

\noindent [12] Duminil-Copin, H., Karrila, A., Manolescu, I., Oulamara, M. Delocalization of
the height function of the six-vertex model. Journal of the European Mathematical Society 26, 11 (2024) https://doi.org/10.4171/JEMS/1436.
 
\bigskip

\noindent [13] Duminil-Copin, H., Manolescu, I. Planar Random-Cluster model: scaling relations. \textit{Forum of Mathematics, Pi}. \textbf{10}: 1-83 (2022). https://doi.org/fmp.2022.16.

\bigskip

\noindent [14] Duminil-Copin, H., Manolescu, I. \& Tassion, V. Planar Random-Cluster model: fractal properties of the critical phase. \textit{Probability Theory and Related Fields} \textbf{181}: 401-449 (2020).  https://www.unige.ch/~duminil/publi/2020criticalFK.pdf.

\bigskip

\noindent [15] Duminil-Copin, H. \& Smirnov, S. Conformal invariance of lattice models. \textit{Lecture Notes} (2012). https://www.unige.ch/~smirnov/papers/clay-j.pdf.

\bigskip

\noindent [16] Duminil-Copin, H. \& Smirnov, S. The connective constant of the honeycomb lattice equals $\sqrt{2+\sqrt{2}}$. \textit{Annals of Mathematics} \textbf{175}(3): 1653-1665 (2012). https://www.unige.ch/~smirnov/papers/saw-j.pdf.

\bigskip

\noindent [17] Duminil-Copin, H., Sidoravicius, V. \& Tassion, V. Continuity of the phase transition for planar Random-Cluster and Potts models for $1 \leq q \leq 4$. \textit{Communications in Mathematical Physics} \textbf{349}: 47-107 (2017). https://www.unige.ch/~duminil/publi/pottsPhaseTransition.pdf.

\bigskip

\noindent [18] Duminil-Copin, H. \& Tassion, V. Renormalization of crossing probabilities in the planar Random-Cluster model. \textit{Moscow Mathematical Journal} \textit{20} (4): 711-740. https://www.unige.ch/~duminil/publi/2019renormalizationCrossings.pdf.

\bigskip

\noindent [19] Duminil-Copin, H., Krachun, D., Kozlowski, K., Manolescu, I., Tikhonovskaya,
T. On the free energy of the six-vetex model. Communications in Mathematical
Physics 395, 1383–1430 (2022) https://doi.org/10.1007/s00220-022-04459-x.

\bigskip

\noindent [20] Duminil-Copin, H., Sixty years of percolation. Proc. Int. Cong. Math. (ICM 2018): 2829-2856 (2019). $\mathrm{https://doi.org/10.1142/9789813272880_0162}$. 

\bigskip

\noindent [21] Duminil-Copin, H., Tassion, V. Renormalization of crossing probabilities in the
planar Random-Cluster model. Moscow Mathematical Journal 20, 711–740 (2020)
https://doi.org/10.17323/1609-4514-2020-20-4-711-740.

\bigskip

\noindent [22] Duminil-Copin, H., 100 years of the (critical) Ising model on the hypercubic lattice. Proc. Int. Cong. Math., EMS Press: 164-210 (2022). https://doi.org/10.4171/ICM2022/204.

\bigskip

\noindent [23] Hongler, C., Kytola, K., Zahabi, A. Discrete Holomorphicity and Ising Model Operator Formalism. \textit{AMS, Contemporary Mathematics} \textbf{644}: 79-116 (2013).

\bigskip

\noindent [24] Kesten, H. and Zhang, Y. Strict inequalities for some critical exponents in two-dimensional percolation. \textit{Journal of Statistical Physics} \textbf{46}(5–6): 1031–1055 (1987). https://doi.org/10.1007/BF01011155.

\bigskip

\noindent [25] Lieb, E. The residual entropy of square ice. Phys. Rev. 162, 162–172 (1967)
https://doi.org/10.1103/PhysRev.162.162.

\bigskip

\noindent [26] Pauling, L. The structure and entropy of ice and of other crystals with some
randomness of atomic arrangement. J. Am. Chem. Soc. 57, 2680 (1935) https:
//doi.org/10.1021/ja01315a102.

\bigskip

\noindent [27] Pfister, C., Velenik, Y. Random-Cluster representation of the ashkin-teller model.
Journal of Statistical Physics 88, 1295–1331 (1997) https://doi.org/10.1007/
BF02732435.

\bigskip

\noindent [28] Rigas, P. Renormalization of crossing probabilities in the dilute Potts model. arXiv: 2111.10979 (2021). Submitted. https://doi.org/10.48550/arXiv.2111.10979. 

\bigskip

\noindent [29] Rigas, P. Correlation length lower bound for the random-field Potts model with the greedy lattice animal. Math. Notes \textbf{120}: 150-156 (2026). https://doi.org/10.1134/S0001434625602461. 

\bigskip

\noindent [30] Rigas, P. A computation of the covariance between two linear statistics for the Jellium model. To appear in Mathematical Notes (2026).

\bigskip

\noindent [31] Rigas, P. Intertwining vectors, and Boltzmann weight matrices, of a Solid-on-Solid model from the 20-vertex model. Int. J. Mod. Phys. B. \textbf{40}(25): 2650241 (2026). https://doi.org/10.1142/S0217979226502413.

\bigskip

\noindent [32] Rigas, P. Operator formalism for discretely holomorphic parafermions of the two-color Ashkin-Teller, loop O(1), staggered eight-vertex, odd eight-vertex, and abelian sandpile models. arXiv:2310.08212, Submitted. 
https://doi.org/10.48550/arXiv.2310.08212.

\bigskip

\noindent [33] Rigas, P. From logarithmic delocalization of the six-vertex height function under sloped boundary conditions to weakened crossing probability estimates for the Ashkin-Teller, generalized Random-Cluster, and $\big(q_{\sigma},q_{\tau}\big)$-cubic models (2024). Submitted. 
https://doi.org/10.48550/arXiv.2211.14934.

\bigskip

\noindent [34] Rigas, P. Phase transition for the long-range Ising model in lower dimensions, for $d < \alpha \leq d +1$, with a Peierls argument. Int. J. Mod. Phys. B. \textbf{40}(19): 2630005 (2026). https://doi.org/10.1142/S0217979226300057.

\bigskip

\noindent [35] Rigas, P.  Scaling relations of dynamical elliptic percolation under the bootstrap and of Glauber dynamics of the Ising model, arXiv: 2612.30500 (2026). Submitted. https://doi.org/10.48550/arXiv.2612.30500.

\bigskip

\noindent [36] Russo, L.: A note on percolation. Zeitschrift fur Wahrscheinlichkeitstheorie und
Verwandte Gebiete 43, 39–48 (1978) https://doi.org/10.1007/BF00535274.

\bigskip

\noindent [37] Seymour, P., Welsh, D.: Percolation probabilities on the square lattice.
Annals Discrete Math 3, 227–245 (1978) https://doi.org/10.1016/S0167-5060(08)
70509-0.

% \bibliography{sn-bibliography}% common bib file

\end{document}